\documentclass[11pt]{article}
\usepackage{setspace}
\usepackage{amsmath} 
\usepackage{amssymb}
\usepackage{latexsym}
\usepackage{xcolor}
\usepackage{fancyhdr}
\allowdisplaybreaks 

 \usepackage{comment}

\def\XXint#1#2#3{{\setbox0=\hbox{$#1{#2#3}{\int}$} 
\vcenter{\hbox{$#2#3$}}\kern-.5\wd0}}   

 \numberwithin{equation}{section}
\newtheorem{theorem}[equation]{Theorem}
\newtheorem{proposition}[equation]{Proposition}
\newtheorem{definition}[equation]{Definition}
\newtheorem{remark}[equation]{Remark}
\newtheorem{lemma}[equation]{Lemma}
\newtheorem{corollary}[equation]{Corollary}

\title{Isomorphism theorems for the space of  H\"{o}lder continuous harmonic vector fields
 } 
 
\author{  
Massimo Lanza de Cristoforis
\\
Dipartimento di Matematica `Tullio Levi-Civita', 
\\
Universit\`a degli Studi di Padova, 
\\
Via Trieste 63, Padova 35121, 
Italy. 
\\
E-mail: mldc@math.unipd.it   }

\date{\ }

\begin{document}
 \maketitle


\noindent
{\bf Abstract:}  Let $\Omega$ be a possibly multiply connected bounded  open subset   of ${\mathbb{R}}^3$ of class $C^{1,\alpha}$ for some $\alpha\in]0,1[$. We plan to prove  a generalization of some isomorphism theorems  from the space
of $\alpha$-H\"{o}lder continuous harmonic vector fields in $\Omega$  with vanishing  either normal or tangential components on the boundary to   kernels of   boundary integral operators  on $\partial\Omega$ that are relevant for the treatment of problems of the electromagnetism by means of the integral equation method. Here the point is that $\Omega$ is not of class $C^2$ as in previous works on the topic but of class $C^{1,\alpha}$ and that  the components of the harmonic vector fields may have infinite Dirichlet integral.

\vspace{\baselineskip}



 \section{Introduction}   This paper concerns the analysis of $\alpha$-H\"{o}lder continuous solutions of 
  the   equations of the electromagnetism in a possibly multiply connected subset $\Omega$ of ${\mathbb{R}}^3$ of class $C^{1,\alpha}$ for some $\alpha\in]0,1[$.
  
  In particular, it concerns  results of Werner \cite{We66}, later developed by Kress \cite{Kr69}
  and   von Wahl \cite{vo89}  relating the dimension of the space
of $\alpha$-H\"{o}lder continuous harmonic vector fields in $\Omega$  with vanishing  either normal or tangential components on the boundary and the kernels 
 of   boundary integral operators  on $\partial\Omega$ that are relevant for the treatment of problems of the electromagnetism by means of the integral equation method.  A harmonic vector field is a field with vanishing divergence and curl.

The  result of Werner \cite[Thm.~2]{We66}, the results of  Kress \cite[Satzes 4.3, 4.4]{Kr69} and 
  of von Wahl \cite[Defn.~I.1.1, p.~22, Hilfsatz I.3.5 p.~124, I.3.6,  p.~150]{vo89}     have been proved in the context of domains of class $C^2$ with properties  that have been stated in Werner 
  \cite[footnote p.~349]{We63}, \cite[\S 2]{We62}, in Kress \cite[\S 2]{Kr69} and in 
   von Wahl \cite[pp.~22, 31, 93, 94]{vo89}.

Here we propose a different proof that enables to generalize Werner's, Kress's and von Wahl's work to domains of class $C^{1,\alpha}$ for some $\alpha\in]0,1[$. Our proof below does not make use of any domain approximation properties and is based
on methods to analyze boundary value problems with $\alpha$-H\"{o}lder continuous solutions that we 
summarize below in  the preliminary sections \ref{sec:prelnot}--\ref{sec:acvolpot} and on the  form of the Fundamental Theorem \ref{thm:fuveceh} of vector calculus for $\alpha$-H\"{o}lder continuous functions in exterior domains that we prove in section \ref{sec:futvean}. By means of such methods one can handle solutions of boundary value problems that do not have finite Dirichlet integral.\par  

More  precisely,   we consider  the space $H_{{\mathrm{tan}}}^{0,\alpha} (\overline{\Omega})$ of those $\alpha$-H\"{o}lder continuous harmonic vector fields $u$ in $\Omega$ with vanishing normal component  $\nu_\Omega\cdot u_{|\partial\Omega}$   on the boundary $\partial \Omega$ (cf.~(\ref{thm:tavefio1}) below) and we prove that the map $\tau_{{\mathrm{tan}}}$ that takes $u\in 
H_{{\mathrm{tan}}}^{0,\alpha}(\overline{\Omega})$ to the vector product  $\nu_\Omega\bar{\wedge} u_{|\partial\Omega}$ is an isomorphism onto a space of vector fields on the boundary that appears in the analysis of the equations of the electromagnetism. Namely, the kernel of an integral operator (see Theorem \ref{thm:tavefio}). Then we prove a related statement in the exterior of $\Omega$ (see Theorem \ref{thm:etavefio}).\par

Next we consider the space $H_{{\mathrm{\nu}}}^{0,\alpha}(\overline{\Omega})$ of those $\alpha$-H\"{o}lder continuous harmonic vector fields $u$ in $\Omega$ with vanishing tangential component  $\nu_\Omega\bar{\wedge} u_{|\partial\Omega}$   on the boundary $\partial \Omega$ (cf.~(\ref{thm:novefio1}) below) and we prove that the map $\tau_{{\mathrm{\nu}}}$ that takes $u\in 
H_{{\mathrm{\nu}}}^{0,\alpha}(\overline{\Omega})$ to the  product  $\nu_\Omega\cdot u_{|\partial\Omega}$ is an isomorphism onto a space of vector fields on the boundary that appears in the analysis of the equations of the electromagnetism. Namely, the kernel of an integral operator (see Theorem \ref{thm:novefio}). Then we prove a related statement in the exterior of $\Omega$ (see Theorem \ref{thm:enovefio}).\par

From all results above,  we also deduce the validity of  the corresponding results for harmonic vector fields of class $C^{m,\alpha}$ for some $m\in {\mathbb{N}}$ with $m\geq 1$  from case $m=0$, but with the stronger assumption that 
$\Omega$ is of class $C^{m+1,\alpha}$.

 \section{Preliminaries and notation}\label{sec:prelnot} Unless otherwise specified,  we assume  throughout the paper that
\[
n\in {\mathbb{N}}\setminus\{0,1\}\,,
\]
where ${\mathbb{N}}$ denotes the set of natural numbers including $0$. If $X$, $Y$ and $Z$ are normed spaces, then ${\mathcal{L}}(X,Y)$ denotes the space of linear and continuous maps from $X$ to $Y$ and ${\mathcal{L}}^{(2)}(X\times Y, Z)$ 
denotes the space of bilinear and continuous maps from $X\times Y$ to $Z$ with their usual operator norm (cf.~\textit{e.g.}, \cite[pp.~16, 621]{DaLaMu21}). $I$ denotes the identity map. ${\mathrm{Im}}$  and ${\mathrm{Ker}}$ denote  the image (or range) and the kernel (or null space) of an operator, respectively. As customary in the literature of electromagnetism, we  set
\begin{eqnarray}\label{eq:scvepr}
 \lefteqn{a\cdot b\equiv \sum_{j=1}^na_jb_j\qquad\forall a\equiv (a_1,\dots,a_n), b\equiv (b_1,\dots,b_n)\in      {\mathbb{C}}^n\,,
 }
 \\ \nonumber
 \lefteqn{a\bar{\wedge} b\equiv 
 \left(a_2b_3-a_3b_2,a_3b_1-a_1b_3,a_1b_2-a_2b_1\right)
 }
 \\ \nonumber
&&\qquad\qquad\qquad\qquad\qquad\qquad 
  \qquad\forall a\equiv (a_1,a_2,a_3), b\equiv (b_1,b_2,b_3)\in      {\mathbb{C}}^3\,,
\end{eqnarray}
thus not only for real components.  For all $r\in]0,+\infty[$, $ x\in{\mathbb{R}}^{n}$, 
$x_{j}$ denotes the $j$-th coordinate of $x$, 
$|x|$ denotes the Euclidean modulus of $ x$ in
${\mathbb{R}}^{n}$, and ${\mathbb{B}}_{n}( x,r)$ denotes the ball $\{
y\in{\mathbb{R}}^{n}:\, | x- y|<R\}$. Let $\Omega$ be an open subset of ${\mathbb{R}}^n$. $C^{1}(\Omega)$ denotes the set of continuously differentiable functions from $\Omega$ to ${\mathbb{C}}$. 
 If $s\in {\mathbb{N}}\setminus\{0\}$, $f\in \left(C^{1}(\Omega)\right)^{s} $, then   $Df$ denotes the Jacobian matrix of $f$.   
 Instead, we denote the gradient of a function  by  $\nabla$. 
For us the gradient is always a column vector, which may have complex components.  
Let  $\eta\equiv
(\eta_{1},\dots ,\eta_{n})$ be in ${\mathbb{N}}^{n}$, $|\eta |\equiv
\eta_{1}+\dots +\eta_{n}  $. Then $D^{\eta} f$ denotes
$\frac{\partial^{|\beta|}f}{\partial
x_{1}^{\eta_{1}}\dots\partial x_{n}^{\eta_{n}}}$, and we also use standard abbreviations as $\partial_{x_l}\equiv \frac{\partial}{\partial x_l}$.\par

For the (classical) definition of   open Lipschitz subset of ${\mathbb{R}}^n$ and of   open subset of ${\mathbb{R}}^n$ 
   of class $C^{m}$ or of class $C^{m,\alpha}$
  and of the H\"{o}lder and Schauder spaces $C^{m,\alpha}(\overline{\Omega})$
  on the closure $\overline{\Omega}$ of  an open set $\Omega$ and 
  of the H\"{o}lder and Schauder spaces
   $C^{m,\alpha}(\partial\Omega)$ 
on the boundary $\partial\Omega$ of an open set $\Omega$ for some $m\in{\mathbb{N}}$, $\alpha\in ]0,1]$, we refer for example to
    Dalla Riva, the author and Musolino  \cite[\S 2.3, \S 2.6, \S 2.7, \S 2.9, \S 2.11, \S 2.13,   \S 2.20]{DaLaMu21}.  $C^{m}_b(\overline{\Omega})$ denotes the space of $m$-times continuously differentiable functions from $\Omega$ to ${\mathbb{R}}$ such that all 
the partial derivatives up to order $m$ have a bounded continuous extension to    $\overline{\Omega}$ and we set
\[
\|f\|_{   C^{m}_{b}(
\overline{\Omega} )   }\equiv
\sum_{|\beta|\leq m}\, \sup_{x\in \overline{\Omega}}|D^{\beta}f(x)|
\qquad\forall f\in C^{m}_{b}(
\overline{\Omega} )\,.
\]
$C^{m,\alpha}_b(\overline{\Omega})$ denotes the space of functions of $C^{m}_{b}(
\overline{\Omega}) $  such that the  partial derivatives of order $m$ are $\alpha$-H\"{o}lder continuous in $\Omega$. Then we equip $C^{m,\alpha}_{b}(\overline{\Omega})$ with the norm
\[
\|f\|_{  C^{m,\alpha}_{b}(\overline{\Omega})  }\equiv 
\|f\|_{  C^{m }_{b}(\overline{\Omega})  }
+\sum_{|\eta|=m}|D^{\eta}f|_{\alpha}\qquad\forall f\in C^{m,\alpha}_{b}(\overline{\Omega})\,,
\]
where $|D^{\eta}f|_{\alpha}$ denotes the $\alpha$-H\"{o}lder constant of the partial derivative $D^{\eta}f$ of order $\eta$ of $f$ in $\Omega$. 
If $\Omega$ is bounded, we obviously have $C^{m }_{b}(\overline{\Omega})=C^{m } (\overline{\Omega})$ and $C^{m,\alpha}_{b}(\overline{\Omega})=C^{m,\alpha} (\overline{\Omega})$. 
   Then $C^{m,\alpha}_{{\mathrm{loc}}}(\overline{\Omega }) $  denotes 
the space  of those functions $f\in C^{m}(\overline{\Omega} ) $ such that $f_{|\overline{\Omega'}} $ belongs to $
C^{m,\alpha}(   \overline{ \Omega' }   )$ for all bounded open subsets $\Omega'$ of ${\mathbb{R}}^n$ such that $\overline{\Omega'}\subseteq\overline{\Omega}$. 
The space of complex valued functions of class $C^m$ with compact support in an open set $\Omega$ of ${\mathbb{R}}^n$ is denoted $C^m_c(\Omega)$ and similarly for $C^\infty_c(\Omega)$. We also set ${\mathcal{D}}(\Omega)\equiv C^\infty_c(\Omega)$. Then the dual ${\mathcal{D}}'(\Omega)$ is known to be the space of distributions in $\Omega$. The support either of a function or of a distribution is denoted by the abbreviation `${\mathrm{supp}}$'.  We also set
\begin{equation}\label{eq:exto}
\Omega^-\equiv {\mathbb{R}}^n\setminus\overline{\Omega}\,,
\end{equation} 
for the exterior of $\Omega$. If $\Omega$ is a bounded open Lipschitz subset of ${\mathbb{R}}^n$, then $\Omega$  is known to have has at most a finite number of pairwise disjoint  connected components, which we denote by $\Omega_{1}$,\dots, $\Omega_{\varkappa^{+}}$ and which are open and $\Omega^-$ is known to have  at most a finite number of  pairwise disjoint  connected components, which we denote by $(\Omega^{-})_{0}$,
$(\Omega^{-})_{1}$, \dots, $(\Omega^{-})_{\varkappa^{-}}$ and which are open.   One and only one of such connected components is unbounded. We denote it by $(\Omega^{-})_{0}$  (cf.~\textit{e.g.}, \cite[Lemma~2.38]{DaLaMu21}).   We denote by $\nu_\Omega$ or simply by $\nu$ the outward unit normal of $\Omega$ on $\partial\Omega$. Then $\nu_{\Omega^-}=-\nu_\Omega$ is the outward unit normal of $\Omega^-$ on $\partial\Omega=\partial\Omega^-$.

Morever, we retain the standard notation for the Lebesgue spaces $L^p$ for $p\in [1,+\infty]$ (cf.~\textit{e.g.}, Folland \cite[Chapter~6]{Fo99}, \cite[\S 2.1]{DaLaMu21}) and
$m_n$ denotes the
$n$ dimensional Lebesgue measure.  
\begin{definition} 
\label{defn:sch-1} 
 Let $\alpha\in]0,1]$. Let $\Omega$ be a bounded open subset of ${\mathbb{R}}^{n}$. We denote by $C^{-1,\alpha}(\overline{\Omega})$ the subspace 
 \[
 \left\{
 f_{0}+\sum_{j=1}^{n}\frac{\partial}{\partial x_{j}}f_{j}:\,f_{j}\in 
 C^{0,\alpha}(\overline{\Omega})\ \forall j\in\{0,\dots,n\}
 \right\}\,,
 \]
 of the space of distributions ${\mathcal{D}}'(\Omega)$  in $\Omega$ and we set
 \begin{eqnarray}
\label{defn:sch-2}
\lefteqn{
\|f\|_{  C^{-1,\alpha}(\overline{\Omega})  }
\equiv\inf\biggl\{\biggr.
\sum_{j=0}^{n}\|f_{j}\|_{ C^{0,\alpha}(\overline{\Omega})  }
:\,
}
\\ \nonumber
&&\qquad\qquad\qquad\quad
f=f_{0}+\sum_{j=1}^{n}\frac{\partial}{\partial x_{j}}f_{j}\,,\ 
f_{j}\in C^{0,\alpha}(\overline{\Omega})\ \forall j\in \{0,\dots,n\}
\biggl.\biggr\}\,.
\end{eqnarray}
\end{definition}
$(C^{-1,\alpha}(\overline{\Omega}), \|\cdot\|_{  C^{-1,\alpha}(\overline{\Omega})  })$ is known to be a Banach space and  is continuously embedded into ${\mathcal{D}}'(\Omega)$. Also, $C^{0,\alpha}(\overline{\Omega})$ is continuously embedded into $C^{-1,\alpha}(\overline{\Omega})$ and  the partial differentiation $\frac{\partial}{\partial x_{j}}$ is continuous from 
$C^{0,\alpha}(\overline{\Omega})$ to $C^{-1,\alpha}(\overline{\Omega})$ for all $j\in\{1,\dots,n\}$ (see Dalla Riva, the author and Musolino \cite[\S 2.22]{DaLaMu21}). Then we have the following statement of \cite[Prop.~3.1]{La24c} that shows that the elements of $C^{-1,\alpha}(\overline{\Omega}) $  can be extended to elements of the dual of $C^{1,\alpha}(\overline{\Omega})$.  Here we emphasize that   the elements of $C^{-1,\alpha}(\overline{\Omega}) $ belong   to the dual of ${\mathcal{D}}(\Omega)$ by definition.
\begin{proposition}\label{prop:nschext}
 Let $\alpha\in]0,1[$. Let $\Omega$ be a bounded open Lipschitz subset of ${\mathbb{R}}^{n}$.  There exists one and only one  linear and continuous extension operator $E^\sharp_\Omega $ from $C^{-1,\alpha}(\overline{\Omega})$ to $\left(C^{1,\alpha}(\overline{\Omega})\right)'$ such that
 \begin{eqnarray}\label{prop:nschext2}
\lefteqn{
\langle E^\sharp_\Omega[f],v\rangle 
}
\\ \nonumber
&&\ \
 =
\int_{\Omega}f_{0}v\,dx+\int_{\partial\Omega}\sum_{j=1}^{n} (\nu_{\Omega})_{j}f_{j}v\,d\sigma
 -\sum_{j=1}^{n}\int_{\Omega}f_{j}\frac{\partial v}{\partial x_j}\,dx
\quad \forall v\in C^{1,\alpha}(\overline{\Omega}) 
\end{eqnarray}
for all $f=  f_{0}+\sum_{j=1}^{n}\frac{\partial}{\partial x_{j}}f_{j}\in C^{-1,\alpha}(\overline{\Omega}) $. Moreover, 
\begin{equation}\label{prop:nschext1}
E^\sharp_\Omega[f]_{|\Omega}=f\,, \ i.e.,\ 
\langle E^\sharp_\Omega[f],v\rangle =\langle f,v\rangle \qquad\forall v\in {\mathcal{D}}(\Omega)
\end{equation}
for all $f\in C^{-1,\alpha}(\overline{\Omega})$ and
\begin{equation}\label{prop:nschext3}
\langle E^\sharp_\Omega[f],v\rangle =\langle f,v\rangle =\int_\Omega fv\,dx
\qquad\forall v\in C^{1,\alpha}(\overline{\Omega})
\end{equation}
for all $f\in C^{0,\alpha}(\overline{\Omega})$.
\end{proposition}
In case $f\equiv (f_1,\dots,f_n)\in C^{-1,\alpha}(\overline{\Omega}, {\mathbb{C}}^n)$, we set
\[
E^\sharp_\Omega[f]\equiv (E^\sharp_\Omega[f_1],\dots,E^\sharp_\Omega[f_n])\,.
\]
Next we introduce the following subspace of those $\alpha$-H\"{o}lder continuous functions for which we can define the normal derivative on the boundary.

\begin{definition}\label{defn:c0ade}
 Let   $\alpha\in ]0,1]$. Let $\Omega$ be a bounded open  subset of ${\mathbb{R}}^{n}$. Let
 \begin{eqnarray}\label{defn:c0ade1}
C^{0,\alpha}(\overline{\Omega})_\Delta
&\equiv&\biggl\{u\in C^{0,\alpha}(\overline{\Omega}):\,\Delta u\in C^{-1,\alpha}(\overline{\Omega})\biggr\}\,,
\\ \nonumber
\|u\|_{ C^{0,\alpha}(\overline{\Omega})_\Delta }
&\equiv& \|u\|_{ C^{0,\alpha}(\overline{\Omega})}
+\|\Delta u\|_{C^{-1,\alpha}(\overline{\Omega})}
\qquad\forall u\in C^{0,\alpha}(\overline{\Omega})_\Delta\,.
\end{eqnarray}
\end{definition}
Since $C^{0,\alpha}(\overline{\Omega})$ and $C^{-1,\alpha}(\overline{\Omega})$ are Banach spaces,   $\left(\|u\|_{ C^{0,\alpha}(\overline{\Omega})_\Delta }, \|\cdot \|_{ C^{0,\alpha}(\overline{\Omega})_\Delta }\right)$ is a Banach space. For subsets $\Omega$ that are not necessarily bounded, we introduce the following   statement of 
\cite[Lem.~2.5]{La25}.
\begin{lemma}\label{lem:c1alcof}
 Let   $\alpha\in ]0,1]	$. Let $\Omega$ be an open  subset of ${\mathbb{R}}^{n}$. Then the space
\begin{eqnarray}\label{lem:c1alcof1}
\lefteqn{
 C^{0,\alpha}_{	{\mathrm{loc}}	}(\overline{\Omega})_\Delta\equiv\biggl\{
 f\in C^{0}(\overline{\Omega}):\, f_{|\overline{\Omega'}}\in C^{0,\alpha}(\overline{\Omega'})_\Delta\ \text{for\ all\  } 
 }
\\ \nonumber
&&\qquad\qquad\qquad\qquad 
 \text{bounded\ open\ subsets}\ \Omega'\ \text{of}\ {\mathbb{R}}^n\ \text{such\ that} \  \overline{\Omega'}\subseteq\overline{\Omega}  \biggr\}\,,
\end{eqnarray}
 with the family of seminorms
\begin{eqnarray}\label{lem:c1alcof2}
\lefteqn{
{\mathcal{P}}_{C^{0,\alpha}_{	{\mathrm{loc}}	}(\overline{\Omega})_\Delta}\equiv
\biggl\{
\|\cdot\|_{C^{0,\alpha}(\overline{\Omega'})_\Delta}:\,  
}
\\ \nonumber
&& \qquad\qquad\qquad\quad 
 \Omega'\ \text{is\ a\ bounded\ open  subset\ of\ }  {\mathbb{R}}^n \ \text{such\ that} \  \overline{\Omega'}\subseteq\overline{\Omega}
\biggr\}
\end{eqnarray}
is a Fr\'{e}chet space.
\end{lemma}
 Next we   introduce a subspace of  $C^{1,\alpha}(\overline{\Omega})$ that we need in the sequel as in \cite[Defn.~2.9]{La25}.  
\begin{definition}\label{defn:c1ade}
 Let   $\alpha\in ]0,1]		$. Let $\Omega$ be a bounded open  subset of ${\mathbb{R}}^{n}$. Let
 \begin{eqnarray}\label{defn:c1ade1}
C^{1,\alpha}(\overline{\Omega})_\Delta
&\equiv&\biggl\{u\in C^{1,\alpha}(\overline{\Omega}):\,\Delta u\in C^{0,\alpha}(\overline{\Omega})\biggr\}\,,
\\ \nonumber
\|u\|_{ C^{1,\alpha}(\overline{\Omega})_\Delta }
&\equiv& \|u\|_{ C^{1,\alpha}(\overline{\Omega})}
+\|\Delta u\|_{C^{0,\alpha}(\overline{\Omega})}
\qquad\forall u\in C^{1,\alpha}(\overline{\Omega})_\Delta\,.
\end{eqnarray}
\end{definition}
 If $\Omega$ is not necessarily bounded, then $C^{1,\alpha}_{	{\mathrm{loc}}	}(\overline{\Omega})_\Delta$ denotes the set of $f\in C^{0}(\overline{\Omega})$ such that $ f_{|\overline{\Omega'}}\in C^{1,\alpha}(\overline{\Omega'})_\Delta $ for all 
 bounded  open  subsets $\Omega'$ of ${\mathbb{R}}^n$ such that $\overline{\Omega'}\subseteq\overline{\Omega}$.
 
By \cite{La24c}, one can define a linear map $\partial_{\nu_{\Omega}}$ from 
$C^{0,\alpha}(\overline{\Omega})_\Delta$ to the dual space $\left(C^{1,\alpha}(\partial\Omega)\right)'$ that coincides with the classical $\partial_{\nu_{\Omega}}$-normal derivative on the subspace $C^{1,\alpha}(\overline{\Omega})$ of $C^{0,\alpha}(\overline{\Omega})_\Delta$ and the  image of $\partial_{\nu_{\Omega}}$ coincides with the  Banach space
$V^{-1,\alpha}(\partial\Omega)$ that has been introduced and characterized in \cite[Defn.~13.2, 15.10, Thm.~18.1]{La24b}. Moreover, we have the following statement  of \cite[Prop.~6.6]{La24c}  on the continuity of  $\partial_{\nu_{\Omega}}$ on $C^{0,\alpha}(\overline{\Omega})_\Delta$. 
\begin{proposition}\label{prop:ricodnu}
 Let   $\alpha\in ]0,1[$. Let $\Omega$ be a bounded open  subset of 
 ${\mathbb{R}}^{n}$ of class $C^{1,\alpha}$. Then the distributional normal derivative   $\partial_{\nu_\Omega}$ is a continuous surjection of $C^{0,\alpha}(\overline{\Omega})_\Delta$ onto $V^{-1,\alpha}(\partial\Omega)$ and there exists a linear and continuos map $Z$ from $  V^{-1,\alpha}(\partial\Omega)$ to $ C^{0,\alpha}(\overline{\Omega})_\Delta $ such that
 \begin{equation}\label{prop:ricodnu1}
\partial_\nu Z[g]=g\qquad\forall g\in V^{-1,\alpha}(\partial\Omega)\,,
\end{equation}
\textit{i.e.}, $Z$ is a right inverse of  $\partial_{\nu_\Omega}$.  
\end{proposition}
Similarly, as in    \cite[\S 3]{La25}, one can define a linear map $\partial_{\nu_{\Omega^-}}$ from 
$C^{0,\alpha}_{ {\mathrm{loc}} }(\overline{\Omega^-})_\Delta$ to the dual space $\left(C^{1,\alpha}(\partial\Omega)\right)'$ that coincides with the classical   $\partial_{\nu_{\Omega^-}}$-normal derivative on the subspace $C^{1,\alpha}_{ {\mathrm{loc}} }(\overline{\Omega^-})$ of $C^{0,\alpha}_{ {\mathrm{loc}} }(\overline{\Omega^-})_\Delta$ and the  image of $\partial_{\nu_{\Omega^-}}$ coincides with the  Banach space
$V^{-1,\alpha}(\partial\Omega)$. Moreover, we have the following statement  of \cite[Thm.~1.1]{La25}  on the continuity of $\partial_{\nu_{\Omega^-}}$ on $C^{0,\alpha}_{ {\mathrm{loc}} }(\overline{\Omega^-})_\Delta$. 
\begin{proposition}\label{prop:recodnu}
 Let   $\alpha\in ]0,1[$. Let $\Omega$ be a bounded open  subset of 
 ${\mathbb{R}}^{n}$ of class $C^{1,\alpha}$.  Then the distributional normal derivative   $\partial_{\nu_{\Omega^-}}$ is a continuous surjection of $C^{0,\alpha}_{
{\mathrm{loc}}	}(\overline{\Omega^-})_\Delta$ onto $V^{-1,\alpha}(\partial\Omega)$ and there exists a linear and continuous  operator   $Z_-$ from  $ V^{-1,\alpha}(\partial\Omega)$ to $C^{0,\alpha}_{
{\mathrm{loc}}	}(\overline{\Omega^-})_\Delta $ such that
 \begin{equation}\label{prop:recodnu1}
\partial_{\nu_{\Omega^-}} Z_-[g]=g\qquad\forall g\in V^{-1,\alpha}(\partial\Omega)\,,
\end{equation}
\textit{i.e.}, $Z_-$ is a right inverse of  the operator $\partial_{\nu_{\Omega^-}}$. (See Lemma \ref{lem:c1alcof} for the topology of $C^{0,\alpha}_{
{\mathrm{loc}}	}(\overline{\Omega^-})_\Delta $).	 
\end{proposition}

If $\Omega$ is an open subset of ${\mathbb{R}}^n$ of class $C^1$ and  $j,l\in\{1,\dots,n\}$,  then $M_{jl}$ denotes the tangential derivative 
 operator from $C^{1}(\partial\Omega)$ to $C^0(\partial\Omega)$ that takes $f$ to  
 \begin{equation}
\label{mlr}
M_{jl}[f]\equiv (\nu_\Omega)_{j}\frac{\partial\tilde{f}}{\partial x_{l}}-
(\nu_\Omega)_{l}\frac{\partial\tilde{f}}{\partial x_{j}}\qquad {\text{on}}\ \partial\Omega\,,
\end{equation}
where  $\tilde{f}$ is any   extension of class $C^1$ of $f$  to an open neighborhood of $\partial\Omega$. We note that $M_{jl}[f]$ is independent of the specific choice of $\tilde{f}$ (cf.~\textit{e.g.}, Dalla Riva, the author and Musolino
 \cite[\S 2.21]{DaLaMu21}). Then the tangential gradient of $f$ is delivered by the fomula
 \begin{eqnarray}\label{defn:tangrad} 
\lefteqn{
{\mathrm{grad}}_{\partial\Omega}f(x)=\nabla\tilde{f}(x)-\left(\nabla\tilde{f}(x)\cdot\nu_\Omega(x)\right)\nu_\Omega(x)
}
\\ \nonumber
&&\qquad 
=\sum_{l,r=1}^n M_{lr}[f](x)(\nu_\Omega)_l(x)e_r
\qquad\forall x\in\partial\Omega\,,\  \forall f\in C^1(\partial\Omega  )	\,,
\end{eqnarray}
where  $\{e_1,\cdots,e_n\}$ is the canonical basis of ${\mathbb{R}}^n$ (cf.~Kirsch and Hettlich \cite[A.5]{KiHe15},  reference \cite[\S 2.21]{DaLaMu21} of Dalla Riva, the author and Musolino).
Then we  have the following known definition.
 \begin{definition}\label{defn:tanderdis}
  Let $\alpha\in]0,1]$. Let $\Omega$ be a bounded open   subset of ${\mathbb{R}}^{n}$ of class $C^{1,\alpha}$.  If $\tau\in (C^{0,\alpha}(\partial\Omega))'$, then we set
\begin{equation}\label{defn:tanderdis1}
\langle M_{lr}[\tau],\varphi \rangle \equiv-\langle \tau,M_{lr}[\varphi]\rangle \qquad\forall \varphi\in C^{1,\alpha}(\partial\Omega)\,.
\end{equation}
for all $l,r\in \{1,\dots,n\}$.
\end{definition}
By \cite[Prop.~5.13]{La26b}, $  M_{lr}[\cdot]$ is linear and continuous from
$C^{0,\alpha}(\partial\Omega)$ to $V^{-1,\alpha}(\partial\Omega)$ for all $l,r\in \{1,\dots,n\}$. We now turn to introduce the tangential divergence of a distributional tangential vector field.
\begin{definition}\label{defn:tandiv}
 Let $\Omega$ be a bounded open   subset of ${\mathbb{R}}^{3}$ of class $C^{1}$. 
 Let $a\in C^0(\partial\Omega,  {\mathbb{C}}^3)$.   Let
 \[
 a (x)\cdot\nu_\Omega(x)=0\qquad \forall x\in \partial\Omega\,.
 \]
Then the weak tangential divergence ${\mathrm{div}}_{\partial\Omega}a$ of $a$ is the (distribution) of $\left(C^1(\partial\Omega  ) \right)'$ that is defined by the equality
\begin{equation}\label{defn:tandiv1}
\langle {\mathrm{div}}_{\partial\Omega}a,\varphi\rangle=
-\int_{\partial\Omega}{\mathrm{grad}}_{\partial\Omega}\varphi(x)\cdot a(x)\,d\sigma_x\qquad\forall \varphi\in C^1(\partial\Omega  )	\,,
\end{equation}
(see (\ref{defn:tangrad}) for the definition of tangential gradient.)
\end{definition}
By \cite[Prop.~5.25]{La26b}, $ {\mathrm{div}}_{\partial\Omega}$ defines a linear and continuous map from 
\begin{equation}\label{eq:tanhol}
 C^{0,\alpha}_t(\partial\Omega,{\mathbb{C}}^n)\equiv\left\{
 a\in C^{0,\alpha}(\partial\Omega,  {\mathbb{C}}^n):\,  a(x)\cdot\nu_\Omega(x)=0\,,\ 
   \forall x\in \partial\Omega
 \right\}
\end{equation}
 to $V^{-1,\alpha}(\Omega)$.

\section{Preliminaries on layer potentials}\label{sec:acsilah-1a}

Let  $\alpha\in]0,1]$. Let  $\Omega$ be a bounded open subset of ${\mathbb{R}}^{n}$ of class $C^{1,\alpha}$. Let  $r_{|\partial\Omega}$  be the restriction map  from ${\mathcal{D}}({\mathbb{R}}^n)$ to $C^{1,\alpha}(\partial\Omega)$. Then the transpose map $r_{|\partial\Omega}^t$ is linear and continuous from $(C^{1,\alpha}(\partial\Omega))'$ to ${\mathcal{D}}'({\mathbb{R}}^n)$. Let $\lambda\in {\mathbb{C}}$. If $S_{n,\lambda} $ is a fundamental solution 
of the operator $\Delta+\lambda$ and $\mu\in (C^{1,\alpha}(\partial\Omega))'$, then the  (distributional) single layer  potential relative to $S_{n,\lambda} $ and $\mu$ is the distribution
\[
v_\Omega[S_{n,\lambda} ,\mu]=(r_{|\partial\Omega}^t\mu)\ast S_{n,\lambda}  \in {\mathcal{D}}'({\mathbb{R}}^n) 
\]
 and we  set
\begin{eqnarray}\label{eq:dsila}
v_\Omega^+[S_{n,\lambda} ,\mu]&\equiv&\left((r_{|\partial\Omega}^t\mu)\ast S_{n,\lambda}  \right)_{|\Omega}
\qquad\text{in}\ \Omega\,,
\\ \nonumber
v_\Omega^-[S_{n,\lambda} ,\mu] &\equiv&
\left((r_{|\partial\Omega}^t\mu)\ast S_{n,\lambda}  \right)_{|\Omega^-}
\qquad\text{in}\ \Omega^-\,.
\end{eqnarray}
It is also known that the restriction of $v_\Omega[S_{n,\lambda} ,\mu]$ to ${\mathbb{R}}^n\setminus\partial\Omega$ equals the (distribution that is associated to) the function
\[
 \langle (r_{|\partial\Omega}^t\mu)(y),S_{n,\lambda} (\cdot-y)\rangle \,.
\]
In the cases in which both $v_\Omega^+[S_{n,\lambda} ,\mu]$ and $v_\Omega^-[S_{n,\lambda} ,\mu]$ admit a continuous extension to $\overline{\Omega}$ and to $\overline{\Omega^-}$, respectively, we still use the symbols $v_\Omega^+[S_{n,\lambda} ,\mu]$ and $v_\Omega^-[S_{n,\lambda} ,\mu]$ for the continuous extensions and if the values of $v_\Omega^\pm[S_{n,\lambda} ,\mu](x)$ coincide for each $x\in\partial\Omega$, then we set
\[
V_\Omega[S_{n,\lambda} ,\mu](x)\equiv v_\Omega^+[S_{n,\lambda} ,\mu](x)=v_\Omega^-[S_{n,\lambda} ,\mu]^-(x)\qquad\forall x\in\partial\Omega\,.
\]
If $\mu$ is continuous, then it is known that $v_\Omega[S_{n,\lambda} ,\mu ]$ is continuous in ${\mathbb{R}}^n$ (cf.~\textit{e.g.}, \cite[Lem.~4.2 (i), Lem.~6.2]{DoLa17}).   For the classical  properties of the acoustic single layer potential, we refer for example to  the paper \cite{DoLa17} of the author and Dondi and to \cite[\S 5]{La25a}. If $\lambda=0$, \textit{i.e.} if $\Delta+\lambda $ is the Laplace operator, then we usually  consider the fundamental solution $S_n$ of $\Delta$ that is delivered by the formula
 \[
S_{n}(\xi)\equiv
\left\{
\begin{array}{lll}
\frac{1}{s_{n}}\ln  |\xi| \qquad &   \forall \xi\in 
{\mathbb{R}}^{n}\setminus\{0\},\quad & {\mathrm{if}}\ n=2\,,
\\
\frac{1}{(2-n)s_{n}}|\xi|^{2-n}\qquad &   \forall \xi\in 
{\mathbb{R}}^{n}\setminus\{0\},\quad & {\mathrm{if}}\ n>2\,,
\end{array}
\right.
\]
where $s_{n}$ denotes the $(n-1)$ dimensional measure of 
$\partial{\mathbb{B}}_{n}(0,1)$.  Next we introduce the following (classical) technical statement on the  double layer potential (cf.~\textit{e.g.}, \cite[Thm.~5.1]{La25a}).
\begin{theorem}\label{thm:dlay}
 Let  $\alpha\in]0,1[$. Let $\Omega$ be a bounded open subset of  ${\mathbb{R}}^n$ of class $C^{1,\alpha}$. Let $\lambda\in {\mathbb{C}}$.  Let $S_{n,\lambda} $ be a fundamental solution 
of the operator $\Delta+\lambda$. If $\mu\in C^{0,\alpha}(\partial\Omega)$, and
\begin{equation}\label{thm:dlay1}
w_\Omega[S_{n,\lambda} ,\mu](x)\equiv\int_{\partial\Omega}\frac{\partial}{\partial\nu_{\Omega,y}}\left(S_{n,\lambda} (x-y)\right)\mu(y)\,d\sigma_y\qquad\forall x\in {\mathbb{R}}^n\,,
\end{equation}
where
\[
\frac{\partial}{\partial \nu_{\Omega,y} }
\left(S_{n,\lambda}(x-y)\right)\equiv
  -DS_{n,\lambda}(x-y) \nu_{\Omega}(y) \qquad\forall (x,y)\in\mathbb{R}^n\times\partial\Omega\,, x\neq y\,,
 \]
then the restriction 
$w_\Omega[S_{n,\lambda} ,\mu]_{|\Omega}$ can be extended uniquely to a function  
$w^{+}_\Omega [S_{n,\lambda} ,\mu]$ of class $ C^{0,\alpha}(\overline{\Omega})$ and $w_\Omega[S_{n,\lambda} ,\mu]_{|{\mathbb{R}}^n\setminus\overline{\Omega}}$ can be extended uniquely to a function  
$w^{-}_\Omega [S_{n,\lambda} ,\mu]$ of class  $
C^{0,\alpha}_{ {\mathrm{loc}} }(\overline{\Omega^{-}})$. Moreover,   the following jump relation holds
\begin{equation}\label{thm:dlay1a}
w^{\pm}_\Omega [S_{n,\lambda},\mu](x)
=\pm\frac{1}{2}\mu(x)+w_\Omega[S_{n,\lambda},\mu](x)
\qquad\forall x\in\partial\Omega\,.
\end{equation}
 \end{theorem}
For the classical  properties of the acoustic double layer potential, we refer for example to  the paper \cite[\S 7]{DoLa17} of the author and Dondi and to \cite[\S 5]{La25a}. We also set
\begin{equation}\label{thm:dlaybdry}
W_\Omega[S_{n,\lambda} ,\mu](x)\equiv w_\Omega[S_{n,\lambda} ,\mu](x)\qquad\forall x\in\partial\Omega\,.
\end{equation}
By Dondi and and the author  \cite[Thm.~9.1]{DoLa17}, $W_\Omega[S_{n,\lambda} ,\cdot]$ is linear and compact  from $C^{1,\alpha}(\partial\Omega)$ to itself and we can consider the transpose operator
 $W_\Omega^t[S_{n,\lambda},\cdot]$  of 
$W_\Omega[S_{n,\lambda},\cdot]$   with respect to the duality pair
\begin{equation}\label{thm:dlaybdry1}
\left(C^{0,\alpha}(\partial\Omega),C^{1,\alpha}(\partial\Omega)\right)
\end{equation}
 (cf.~Kress~\cite[Defn.~4.5]{Kr14} for the definition of transpose with respect to a duality pair).  
By Dondi and and the author \cite[Cor.~10.1]{DoLa17}, $W_\Omega^t[S_{n,\lambda} ,\cdot]$ is linear and compact from $C^{0,\alpha}(\partial\Omega)$ to itself.

Next, we introduce the following formula for the first order partial derivatives of the acoustic single layer potential, which improves the classical one in the sense that we formulate no assumption on the regularity of the tangential derivatives of the H\"{o}lder continuous density.
\begin{proposition}\label{prop:padersl}
 Let $\alpha\in]0,1[$. Let $\Omega$ be a bounded open   subset of ${\mathbb{R}}^{n}$ of class $C^{1,\alpha}$. Let $\lambda\in {\mathbb{C}}$. Let $S_{n,\lambda}$ be a fundamental solution of $\Delta+\lambda$. Let $\mu\in  C^{0,\alpha}(\partial\Omega,{\mathbb{C}})$. Then
 \begin{eqnarray}\label{prop:padersl1}
 \lefteqn{
\frac{\partial}{\partial x_j}  v_\Omega[S_{n,\lambda} ,\mu](x)
}
\\ \nonumber
&& 
= \sum_{l=1}^n v_\Omega[S_{n,\lambda} ,M_{lj}[\mu(\nu_\Omega)_l]](x) 
-w_\Omega[S_{n,\lambda},\mu(\nu_\Omega)_j](x)\qquad\forall x\in {\mathbb{R}}^n\setminus\partial \Omega\,,
\end{eqnarray}
for all $j\in\{1,\dots,n\}$ (cf.~(\ref{defn:tanderdis}) for the definition of $M_{lj}$).
\end{proposition}
{\bf Proof.} By the classical differentiation theorem  for integrals depending on a parameter and 
by the definition of tangential derivative, we have
 \begin{eqnarray}\label{prop:padersl2}
\lefteqn{
\frac{\partial}{\partial x_j}  v_\Omega[S_{n,\lambda} ,\mu](x)=
-\int_{\partial\Omega}\frac{\partial}{\partial y_j} \left(
S_{n,\lambda}(x-y)\right)\mu(y)
\,d\sigma_y
}
\\ \nonumber
&&\quad 
=-\int_{\partial\Omega}
\sum_{l=1}^n(\nu_\Omega)_l^2(y)
\frac{\partial}{\partial y_j} \left(
S_{n,\lambda}(x-y)\right)\mu(y)
\,d\sigma_y
\\ \nonumber
&&\quad 
=-\int_{\partial\Omega}
\sum_{l=1}^n(\nu_\Omega)_l(y)M_{lj,y}
  \left[
S_{n,\lambda}(x-y)\right]\mu(y)
\,d\sigma_y
\\ \nonumber
&&\quad\quad
-\int_{\partial\Omega}
\sum_{l=1}^n(\nu_\Omega)_l(y)(\nu_\Omega)_j(y)\frac{\partial}{\partial y_l} \left(
S_{n,\lambda}(x-y)\right)\mu(y)
\,d\sigma_y
\\ \nonumber
&&\quad 
=\sum_{l=1}^n v_\Omega[S_{n,\lambda} ,M_{lj}[\mu(\nu_\Omega)_l]](x)
\\ \nonumber
&&\quad\quad
-
\int_{\partial\Omega}
\sum_{l=1}^n(\nu_\Omega)_l(y) \frac{\partial}{\partial y_l} \left(
S_{n,\lambda}(x-y)\right)\mu(y)(\nu_\Omega)_j(y)
\,d\sigma_y
\,,
\end{eqnarray}
for all $x\in {\mathbb{R}}^n\setminus\partial \Omega$ and thus formula (\ref{prop:padersl1}) holds true.\hfill  $\Box$ 

\vspace{\baselineskip}

Next, we introduce the following formula for the divergence of a vector acoustic   single layer potential, which improves the classical one in the sense that we formulate no assumption on the regularity of the  
tangential divergence of the H\"{o}lder continuous vector valued density of the H\"{o}lder continuous density.
\begin{proposition}\label{prop:tgdivslh}
 Let $\alpha\in]0,1[$. Let $\Omega$ be a bounded open   subset of ${\mathbb{R}}^{n}$ of class $C^{1,\alpha}$. Let $\lambda\in {\mathbb{C}}$. Let $S_{n,\lambda}$ be a fundamental solution of $\Delta+\lambda$. Let $a\in  C^{0,\alpha}(\partial\Omega,{\mathbb{C}}^n)$, 
 \begin{equation}\label{prop:tgdivslh1}
 a_\perp(x)\equiv \nu_\Omega(x)\sum_{j=1}^na_j(x)(\nu_\Omega)_j(x)\,,\quad
 a_{\|}(x)\equiv a(x)-a_\perp(x)\qquad
 \qquad\forall x\in\partial\Omega\,.
 \end{equation}
 Then
 \begin{eqnarray}\label{prop:tgdivslh2}
 \lefteqn{
{\mathrm{div}} \, v_\Omega[S_{n,\lambda} ,a](x)
}
\\ \nonumber
&& 
= v_\Omega[S_{n,\lambda} ,{\mathrm{div}}_{\partial\Omega}a_{\|}](x)
-w_\Omega[S_{n,\lambda},a\cdot\nu_\Omega](x)\qquad\forall x\in {\mathbb{R}}^n\setminus\partial \Omega\,.
\end{eqnarray}
\end{proposition}
{\bf Proof.} By the classical differentiation theorem  for integrals depending on a parameter and 
by the Definition \ref{defn:tandiv} of tangential divergence, we have
\begin{eqnarray*}
\lefteqn{
{\mathrm{div}} \int_{\partial\Omega}S_{n,\lambda}(x-y)a(y)\,d\sigma_y
}
\\ \nonumber
&& 
=\sum_{j=1}^n\int_{\partial\Omega}\frac{\partial}{\partial x_j}S_{n,\lambda}(x-y)a_j(y)\,d\sigma_y
\\ \nonumber
&& 
=-\sum_{j=1}^n\int_{\partial\Omega}\frac{\partial}{\partial y_j}\left(S_{n,\lambda}(x-y)\right)a_j(y)\,d\sigma_y
\\ \nonumber
&& 
=-\int_{\partial\Omega}\left[
{\mathrm{grad}}_{\partial\Omega,y}\left(S_{n,\lambda}(x-y)\right)
+\nu_\Omega(y) \left(\nu_\Omega(y)\cdot D_y\left(S_{n,\lambda}(x-y)\right)\right)
\right]
\\ \nonumber
&&\quad
 \cdot
\left[
 a_{\|}(y)+\nu_\Omega(y)(a(y)\cdot\nu_\Omega(y))
\right]\,d\sigma_y
\\ \nonumber
&& 
=-\int_{\partial\Omega} 
{\mathrm{grad}}_{\partial\Omega,y}\left(S_{n,\lambda}(x-y)\right)a_{\|}(y)\,d\sigma_y
\\ \nonumber
&&\quad
-\int_{\partial\Omega} \nu_\Omega(y) \left(\nu_\Omega(y)\cdot D_y\left(S_{n,\lambda}(x-y)\right)\right)
\cdot \nu_\Omega(y)(a(y)\cdot\nu_\Omega(y))\,d\sigma_y
\\ \nonumber
&&
=\langle{\mathrm{div}}_{\partial\Omega}a_{\|}(y),S_{n,\lambda}(x-y)\rangle
\\ \nonumber
&&\quad
-\int_{\partial\Omega}  \left(\nu_\Omega(y)\cdot D_y\left(S_{n,\lambda}(x-y)\right)\right)
 (a(y)\cdot\nu_\Omega(y))\,d\sigma_y\qquad\forall x\in {\mathbb{R}}^n\setminus\partial \Omega\,,
\end{eqnarray*}
and thus formula (\ref{prop:tgdivslh2}) holds true.\hfill  $\Box$ 

\vspace{\baselineskip}

Then we introduce the following classical formula for the curl of a vector acoustic  single layer potential. Solely for the convenience of the reader we include a proof.
\begin{proposition}\label{prop:curlsl}
Let $\alpha\in]0,1[$. Let $\Omega$ be a bounded open   subset of ${\mathbb{R}}^{n}$ of class $C^{1,\alpha}$. Let $\lambda\in {\mathbb{C}}$. Let $S_{3,\lambda}$ be a fundamental solution of $\Delta+\lambda$. Let $a\equiv(a_j)_{j=1,2,3}\in C^0(\partial\Omega,{\mathbb{C}}^3)$. Then
 \begin{eqnarray}\label{prop:curlsl2}
 \lefteqn{
{\mathrm{curl}} \int_{\partial\Omega}S_{3,\lambda}(x-y)a(y)\,d\sigma_y
= \int_{\partial\Omega}\nabla_xS_{3,\lambda}(x-y)\bar{\wedge} a(y) \,d\sigma_y
}
\\ \nonumber
&&\qquad\qquad
=-\int_{\partial\Omega}
a(y)\bar{\wedge}\nabla_xS_{3,\lambda}(x-y) \,d\sigma_y
\qquad\forall x\in {\mathbb{R}}^3\setminus(\partial\Omega)\,.
\end{eqnarray}
\end{proposition}
{\bf Proof.} By the classical differentiation theorem for integrals depending on a parameter and by the formula for the curl of a product of a scalar function and of a vector valued function (cf.~\textit{e.g.}, Kirsch and Hettlich \cite[(A.7) p.~314]{KiHe15}, we have
\begin{eqnarray*} 
\lefteqn{
{\mathrm{curl}}_x \int_{\partial\Omega}S_{3,\lambda}(x-y)a(y)\,d\sigma_y
}
\\ \nonumber
&&\quad 
=\int_{\partial\Omega}{\mathrm{curl}}_x\left(S_{3,\lambda}(x-y)a(y)\right)\,d\sigma_y
=\int_{\partial\Omega}\nabla_xS_{3,\lambda}(x-y)\bar{\wedge}a(y)\,d\sigma_y\,,
\end{eqnarray*}
for all $x\in {\mathbb{R}}^3\setminus(\partial\Omega)$ and thus the proof is complete.\hfill  $\Box$ 

\vspace{\baselineskip}

Next, we introduce the following formula for the first order partial derivatives of the acoustic double layer potential, which improves the classical one in the sense that we formulate no assumption on the regularity of the  
tangential derivatives of the H\"{o}lder continuous  density. In the proof we exploit an argument of Cialdea \cite{Ci88}.
\begin{proposition}\label{prop:paderdl}
 Let $\alpha\in]0,1[$. Let $\Omega$ be a bounded open   subset of ${\mathbb{R}}^{n}$ of class $C^{1,\alpha}$. Let $\lambda\in {\mathbb{C}}$. Let $S_{n,\lambda}$ be a fundamental solution of $\Delta+\lambda$. Let $\mu\in  C^{0,\alpha}(\partial\Omega,{\mathbb{C}})$. Then
 \begin{eqnarray}\label{prop:paderdl1}
 \lefteqn{
\frac{\partial}{\partial x_j}  w_\Omega[S_{n,\lambda} ,\mu](x)
}
\\ \nonumber
&& 
= 
\sum_{l=1}^n \frac{\partial}{\partial x_l}v_\Omega[S_{n,\lambda} ,M_{jl}[\mu]](x) 
+\lambda v_\Omega[S_{n,\lambda},\mu(\nu_\Omega)_j](x)\qquad\forall x\in {\mathbb{R}}^n\setminus\partial \Omega\,,
\end{eqnarray}
for all $j\in\{1,\dots,n\}$.
\end{proposition}
{\bf Proof.} Let $x\in {\mathbb{R}}^n\setminus\partial \Omega$, $j\in\{1,\dots,n\}$. Since $S_{n,\lambda}(x-\cdot)$ satisfies the Helmholtz equation in ${\mathbb{R}}^n\setminus\{x\}$, the classical differentiation theorem  for integrals depending on a parameter and the Definition \ref{defn:tanderdis} of tangential derivative imply that
\begin{eqnarray}\label{prop:paderdl2}
\lefteqn{
\frac{\partial}{\partial x_j}  w_\Omega[S_{n,\lambda} ,\mu](x)
=\int_{\partial\Omega}\sum_{l=1}^n
  (\nu_\Omega)_l(y)\frac{\partial}{\partial y_l} 
\frac{\partial}{\partial x_j}\left(S_{n,\lambda}(x-y)\right)\mu(y)\,d\sigma_y
}
\\ \nonumber
&&
= \sum_{l=1}^n\int_{\partial\Omega} 
\left(  (\nu_\Omega)_l(y)\frac{\partial}{\partial y_j} -(\nu_\Omega)_j(y)\frac{\partial}{\partial y_l}
\right)\left(\frac{\partial}{\partial x_l}\left(S_{n,\lambda}(x-y)\right)\right)\mu(y)\,d\sigma_y
\\ \nonumber
&&\qquad
\quad
+\lambda\int_{\partial\Omega} S_{n,\lambda}(x-y)(\nu_\Omega)_j(y)\mu(y)\,d\sigma_y
\\ \nonumber
&&  
= \sum_{l=1}^n  \frac{\partial}{\partial x_l}
\left\langle \mu,M_{lj,y}\left[ S_{n,\lambda}(x-y) \right]\right\rangle
\\ \nonumber
&&\qquad
\quad
+\lambda\int_{\partial\Omega} S_{n,\lambda}(x-y)(\nu_\Omega)_j(y)\mu(y)\,d\sigma_y
\\ \nonumber
&&  
= -\sum_{l=1}^n  \frac{\partial}{\partial x_l}
\left\langle M_{lj}[\mu](y), S_{n,\lambda}(x-y)  \right\rangle
\\ \nonumber
&&\qquad
\quad
+\lambda\int_{\partial\Omega} S_{n,\lambda}(x-y)(\nu_\Omega)_j(y)\mu(y)\,d\sigma_y\,.
\end{eqnarray}

\hfill  $\Box$ 

\vspace{\baselineskip}

By Proposition \ref{prop:paderdl}, we can deduce the following formula for the divergence of a vector acoustic   double layer potential, which improves the classical one in the sense that we formulate no assumption on the regularity of the  
tangential derivatives of the H\"{o}lder continuous  vector valued density. 
\begin{proposition}\label{prop:divdlh}
 Let $\alpha\in]0,1[$. Let $\Omega$ be a bounded open   subset of ${\mathbb{R}}^{n}$ of class $C^{1,\alpha}$. Let $\lambda\in {\mathbb{C}}$. Let $S_{n,\lambda}$ be a fundamental solution of $\Delta+\lambda$. Let $a\in  C^{0,\alpha}(\partial\Omega,{\mathbb{C}}^n)$. 
Then
 \begin{eqnarray}\label{prop:divdlh2}
 \lefteqn{
{\mathrm{div}} \, w_\Omega[S_{n,\lambda} ,a](x)
}
\\ \nonumber
&&
=\sum_{j,l=1}^n \frac{\partial}{\partial x_l}v_\Omega[S_{n,\lambda} ,M_{jl}[a_j]](x)
+\lambda v_\Omega[S_{n,\lambda},a\cdot(\nu_\Omega)](x)\quad\forall x\in {\mathbb{R}}^n\setminus\partial \Omega\,.
\end{eqnarray}
\end{proposition}
Then we prove the following elementary statement on the decay at infinity of the partial derivatives of the harmonic layer potentials.
\begin{proposition}\label{prop:sidohalade}
 Let $\alpha\in]0,1[$. Let $\Omega$ be a bounded open subset of ${\mathbb{R}}^n$ of class $C^{1,\alpha}$. Let  $ r\in]0,+\infty[$ be such that $\overline{\Omega}\subseteq   {\mathbb{B}}_n(0,r)$. Then the following statements hold.
 \begin{enumerate}
\item[(i)] There exist $c$, $c_1\in[0,,+\infty[$ such that
\begin{equation}\label{prop:sidohalade1}
\sup_{x\in {\mathbb{R}}^n\setminus
 {\mathbb{B}}_n(0,r)
}|x|^{|\zeta|+(n-2)}|D^\zeta_xv_\Omega^-[S_n,\mu](x)|
\leq cc_1^{|\zeta|}|\zeta|!
\|\mu\|_{\left(C^{1,\alpha}(\partial\Omega,{\mathbb{C}})\right)'}
\,,
\end{equation}
 for all  $\mu\in  \left(C^{1,\alpha}(\partial\Omega)\right)'$ and $\zeta\in {\mathbb{N}}^n\setminus\{0\}$.
\item[(ii)] There exist $d$, $d_1\in[0,+\infty[$ such that
\begin{equation}\label{prop:sidohalade2}
\sup_{x\in {\mathbb{R}}^n\setminus
 {\mathbb{B}}_n(0,r)
}|x|^{|\zeta|+(n-1)}|D^\zeta_xw_\Omega^-[S_n,\mu](x)|
\leq d d_1^{|\zeta|}|\zeta|!
\|\mu\|_{L^1(\partial\Omega)}
\,,
\end{equation}
for all  $\mu\in  L^1(\partial\Omega)$ and $\zeta\in {\mathbb{N}}^n\setminus\{0\}$.
\end{enumerate}
\end{proposition}
{\bf Proof.} (i) Let $r_1\in ]\sup_{y\in\overline{\Omega}}|y|,r[$. By the definition of single layer potential and by a classical differentiation theorem, we have
\begin{eqnarray}\label{prop:sidohalade3}
\lefteqn{
|x|^{|\zeta|+(n-2)} |D^\zeta_x v_\Omega^-[S_n,\mu](x)|
}
\\ \nonumber
&&\ \
=|x|^{|\zeta|+(n-2)} \left| D^\zeta_x
\langle (r_{|\partial\Omega}^t\mu)(y),S_n (x-y)\rangle 
 \right|
\\ \nonumber
&&\ \
=|x|^{|\zeta|+(n-2)}
\left|
\langle (r_{|\partial\Omega}^t\mu)(y),D^\zeta_xS_n (x-y)\rangle 
\right|
\\ \nonumber
&&\ \ 
\leq |x|^{|\zeta|+(n-2)}
 \|\mu\|_{\left(C^{1,\alpha}(\partial\Omega,{\mathbb{C}})\right)'}
\left\|D^\zeta_xS_n(x-\cdot)\right\|_{C^{1,\alpha}(\partial\Omega )} 
\\ \nonumber
&&\ \ 
\leq |x|^{|\zeta|+(n-2)}\|\mu\|_{\left(C^{1,\alpha}(\partial\Omega)\right)'}
\iota
\left\|D^\zeta_xS_n(x-\cdot)\right\|_{
C^2(\overline{
{\mathbb{B}}_n(0,r_1)})
} 
\end{eqnarray}
for all $x\in {\mathbb{R}}^n
\setminus 
{\mathbb{B}}_n (0,r) $ and $ \zeta\in {\mathbb{N}}^n\setminus\{0\}$, where $\iota$ is the norm of the restriction operator from $C^2(\overline{
{\mathbb{B}}_n(0,r_1)})$ to $C^{1,\alpha}(\partial\Omega)$. It is known that there exists $\varsigma\in] 1,+\infty[$ such that
\begin{equation}\label{thm:slayh2a}
\sup_{\xi\in {\mathbb{R}}^{n}\setminus\{0\} }|\xi|^{|\eta|+(n-2)}|D^{\eta}S_{n}(\xi)|\leq \varsigma^{|\eta|}|\eta|!\qquad\forall\eta\in{\mathbb{N}}^{n}\setminus\{0\}\,,
\end{equation}
 (cf. reference \cite[Lem.~A.6]{LaMu18} of the author and Musolino). Hence, we have
 \[
 |D^{\gamma+\zeta}_xS_n(x-y)|\leq \varsigma^{|\gamma|+|\zeta|}(|\gamma|+\zeta|)!
 |x-y|^{-|\gamma|-|\zeta|-(n-2)}
 \]
 for all $x\in   {\mathbb{R}}^n\setminus
 {\mathbb{B}}_n(0,r)$, $y\in  \overline{{\mathbb{B}}_n(0,r_1)}$
 $\zeta\in {\mathbb{N}}^n\setminus\{0\}$ and $\gamma\in {\mathbb{N}}^n$.
By the triangular inequality, we have
 \[
 \sup_{y\in \overline{{\mathbb{B}}_n(0,r_1)}}\frac{|x|}{|x-y|}\leq 1+\frac{ r_1}{r-r_1} 
 \qquad\forall  x\in   {\mathbb{R}}^n\setminus
 {\mathbb{B}}_n(0,r)\,.
 \]
 Moreover, the Newton binomial formula implies that
 \begin{equation}\label{prop:sidohalade4} 
 (m_1+m_2)!\leq 2^{m_1+m_2}m_1!m_2!\qquad\forall  m_1, m_2\in {\mathbb{N}}\,.
 \end{equation}
 Hence,
\begin{eqnarray}\label{prop:sidohalade5} 
\lefteqn{
 \left\|D^\zeta_xS_n(x-\cdot)\right\|_{
C^2(\overline{
{\mathbb{B}}_n(0,r_1)})
}
}
\\ \nonumber
&&\qquad 
\leq  
\sum_{|\gamma|\leq 2}
\varsigma^{|\gamma|+|\zeta|}
2^{|\gamma|+|\zeta|}|\gamma|! |\zeta|! 
 \\ \nonumber
&&\qquad\quad\times  
 \sup_{y\in\overline{{\mathbb{B}}_n(0,r_1)}}  |x-y|^{-|\gamma|}|x|^{-|\zeta|-(n-2)}
 \left(1+\frac{ r_1}{r-r_1} \right)^{|\zeta|+(n-2)}
 \\ \nonumber
&&\qquad 
\leq 
\sum_{|\gamma|\leq 2}|\gamma|!(2\varsigma)^{|\gamma| }
(2\varsigma)^{|\zeta|} |\zeta|!  
\\ \nonumber
&&\qquad\quad\times 
 (r-r_1)^{-|\gamma|}|x|^{-|\zeta|-(n-2)}\left(1+\frac{ r_1}{r-r_1} \right)^{|\zeta|+(n-2)}
 \\ \nonumber
&&\qquad  
= \left[\left(1+\frac{ r_1}{r-r_1} \right)^{(n-2)}
 \sum_{|\gamma|\leq 2}|\gamma|!(2\varsigma)^{|\gamma| }
 (r-r_1)^{-|\gamma| }
 \right]
\\ \nonumber
&&\qquad\quad\times 
 \left(1+\frac{ r_1}{r-r_1} \right)^{|\zeta|}
 (2\varsigma)^{|\zeta|}
  |\zeta|!|x|^{-|\zeta|-(n-2)}\,,
\end{eqnarray}
 for all $x\in   {\mathbb{R}}^n\setminus
 {\mathbb{B}}_n(0,r)$ and  
 $\zeta\in {\mathbb{N}}^n\setminus\{0\}$. Hence, inequality (\ref{prop:sidohalade1}) holds with $c\iota^{-1}$ equal to the term in brackets in the right hand side of (\ref{prop:sidohalade5}) and $c_1\equiv   2\varsigma\left(1+\frac{ r_1}{r-r_1} \right)$.  (ii) Since
 \[
 w_{\Omega}^-[S_n,\mu](x)  =-\sum_{j=1}^{n}\frac{\partial}{\partial x_{j}}v_{\Omega}^-[S_n,\mu    \nu_{j}] (x)\qquad\forall x\in  \Omega^-\,,
 \]
 and $\mu    \nu_{j}\in L^1(\partial\Omega)$ for all $j\in\{1,\dots,n\}$ and $\mu\in  L^1(\partial\Omega)$, statement (i) and inequality (\ref{prop:sidohalade4}) imply  that
 \begin{eqnarray*} 
\lefteqn{
|x|^{|\zeta|+(n-1)}|D^\zeta_xw_\Omega^-[S_n,\mu](x)|
}
\\ \nonumber
&&\qquad 
\leq |x|^{|\zeta|+(n-1)}\sum_{j=1}^{n}|D^{\zeta+e_j}_xv_{\Omega}^-[S_n,\mu    \nu_{j}] (x)|
\\ \nonumber
&&\qquad 
\leq c c_1^{|\zeta|+1}(|\zeta|+1)!\sum_{j=1}^{n}\|\mu\nu_j\|_{\left(C^{1,\alpha}(\partial\Omega)\right)'}
\\ \nonumber
&&\qquad 
\leq \iota'c c_1 c_1^{|\zeta|}|\zeta|!2^{|\zeta|+1} \sum_{j=1}^{n}\|\mu\nu_j\|_{L^1(\partial\Omega)}
\leq 2n\iota'c c_1 (2c_1)^{|\zeta|}|\zeta|!  \|\mu\|_{L^1(\partial\Omega)}
\end{eqnarray*}
 for all  $\mu\in  L^1(\partial\Omega)$ and $\zeta\in {\mathbb{N}}^n\setminus\{0\}$, where $\iota'$ is the norm of the canonical embedding of $L^1(\partial\Omega)$ into $\left(C^{1,\alpha}(\partial\Omega)\right)'$. Hence, statement (ii) holds true.\hfill  $\Box$ 

\vspace{\baselineskip}

\section{Preliminaries on the volume potential}\label{sec:acvolpot}
 Let $\alpha\in]0,1]$ and $m\in {\mathbb{N}}$.  If $\Omega$ is a  bounded open subset of ${\mathbb{R}}^{n}$, then we can consider the restriction map $r_{|\overline{\Omega}}$ from ${\mathcal{D}}({\mathbb{R}}^n)$ to $C^{m,\alpha}(\overline{\Omega})$. Then the transpose map $r_{|\overline{\Omega}}^t$ is linear and continuous from $(C^{m,\alpha}(\overline{\Omega}))'$ to ${\mathcal{D}}'({\mathbb{R}}^n)$. Moreover, if $\mu\in (C^{m,\alpha}(\overline{\Omega}))'$, then $r_{|\overline{\Omega}}^t\mu$ has compact support. Hence, it makes sense to consider the convolution of 
  $r_{|\overline{\Omega}}^t\mu$ with  the fundamental solution of either the Laplace or the Helmholtz  operator. Thus we are now ready to introduce the following known definition.
 \begin{definition}\label{defn:dvpsl}
 Let $\alpha\in]0,1]$, $m\in {\mathbb{N}}$. 
 Let   $\Omega$ be a bounded open subset of ${\mathbb{R}}^{n}$. Let $\lambda\in {\mathbb{C}}$.  Let $S_{n,\lambda} $ be a fundamental solution 
of the operator $\Delta+\lambda$. If $\mu\in (C^{m,\alpha}(\overline{\Omega}))'$, then the (distributional) volume potential relative to $S_{n,\lambda} $ and $\mu$ is the distribution
\[
{\mathcal{P}}_\Omega[S_{n,\lambda} ,\mu]=(r_{|\overline{\Omega}}^t\mu)\ast S_{n,\lambda}  \in {\mathcal{D}}'({\mathbb{R}}^n)\,.
\]
\end{definition}
Under the assumptions of Definition \ref{defn:dvpsl}, we  set
\begin{eqnarray}\label{prop:dvpsl3}
{\mathcal{P}}_\Omega^+[S_{n,\lambda} ,\mu]&\equiv&\left((r_{|\overline{\Omega}}^t\mu)\ast S_{n,\lambda}  \right)_{|\Omega}
\qquad\text{in}\ \Omega\,,
\\ \nonumber
{\mathcal{P}}_\Omega^-[S_{n,\lambda} ,\mu]  &\equiv&
\left((r_{|\overline{\Omega}}^t\mu)\ast S_{n,\lambda}  \right)_{|\Omega^-}
\qquad\text{in}\ \Omega^-\,.
\end{eqnarray}
 
 \section{The fundamental theorem of vector calculus   for H\"{o}lder continuous  functions}\label{sec:futvean}
   
We first introduce the form of   the Fundamental Theorem of vector calculus  
of \cite[Thm.~7.1]{La26b} that 
  generalizes the corresponding classical identity 
(see Martensen \cite[p.~97]{Ma68}, von Wahl \cite[(0.2), p.~125]{vo92}, 
Kirsch and Hettlich \cite[Thm.~3.25]{KiHe15}). 
\begin{theorem}\label{thm:cudirepl}
Let $\alpha\in]0,1[$. Let $\Omega$ be a bounded open subset of ${\mathbb{R}}^3$ of class $C^{1,\alpha}$. Let $\lambda\in {\mathbb{C}}$.  Let $S_{3,\lambda}$ be a fundamental solution 
of the operator $\Delta+\lambda$. 
Let $E\in C^{0,\alpha}(\overline{\Omega},{\mathbb{C}}^3)$. Then we have
\begin{eqnarray}\nonumber
\lefteqn{
E(x)=-{\mathrm{curl}}_x{\mathcal{P}}_\Omega^+[S_{3,\lambda},E^\sharp_\Omega[{\mathrm{curl}} E]](x)
+D_x{\mathcal{P}}_\Omega^+[S_{3,\lambda},E^\sharp_\Omega[{\mathrm{div}} E]](x)
}
\\ \label{thm:cudirepl1a}
&&\qquad\qquad\qquad\qquad\quad
+\lambda{\mathcal{P}}_\Omega^+[S_{3,\lambda}, E](x)
\\ \nonumber
&&\qquad\qquad\qquad\qquad\quad
+{\mathrm{curl}}_x\int_{\partial\Omega}S_{3,\lambda}(x-y)\nu_\Omega(y)\bar{\wedge}E(y)\,d\sigma_y
\\ \nonumber
&&\qquad\qquad\qquad\qquad\quad
-D_x\int_{\partial\Omega}S_{3,\lambda}(x-y)\nu_\Omega(y)\cdot E(y)\,d\sigma_y
\quad\forall x\in\Omega\,,
\\ \nonumber
\lefteqn{
0=-{\mathrm{curl}}_x{\mathcal{P}}_\Omega^-[S_{3,\lambda},E^\sharp_\Omega[{\mathrm{curl}} E]](x)
+D_x{\mathcal{P}}_\Omega^-[S_{3,\lambda},E^\sharp_\Omega[{\mathrm{div}} E]](x)
}
\\ \label{thm:cudirepl1b}
&&\qquad\qquad\qquad\qquad\quad
+\lambda{\mathcal{P}}_\Omega^-[S_{3,\lambda}, E](x)
\\ \nonumber
&&\qquad\qquad\qquad\qquad\quad
+{\mathrm{curl}}_x\int_{\partial\Omega}S_{3,\lambda}(x-y)\nu_\Omega(y)\bar{\wedge}E(y)\,d\sigma_y
\\ \nonumber
&&\qquad\qquad\qquad\qquad\quad
-D_x\int_{\partial\Omega}S_{3,\lambda}(x-y)\nu_\Omega(y)\cdot E(y)\,d\sigma_y
\quad\forall x\in\Omega^-\,.
\end{eqnarray}
\end{theorem}

Next we turn to the exterior of $\Omega$ and we first introduce the following known definition. 
\begin{definition}\label{defn:havefi}
 Let $\Omega$ be an open subset of ${\mathbb{R}}^3$. A vector field 
 $E\in C^0(\Omega,{\mathbb{C}}^3)$ is said to be harmonic in $\Omega$ provided that
 \[
 {\mathrm{curl}}\,E=0\,,\qquad {\mathrm{div}}\,E=0 \qquad\text{in}\ \Omega\,,
 \]
in the sense of distributions.
\end{definition}
Next we introduce the following   known elementary statement. Solely for the convenience of the reader, we include a proof. 
\begin{lemma}
 Let $\Omega$ be an open subset of ${\mathbb{R}}^3$. If $E\in C^0(\Omega,{\mathbb{C}}^3)$ is harmonic, then the components of  $E$ are harmonic in $\Omega$.
\end{lemma}
{\bf Proof.} It suffices to show that if $U$ is an arbitrary open convex subset of $\Omega$, then the components of $E$ are harmonic in $U$. Since 
 ${\mathrm{curl}}\,E=0$ in the sense of distributions, then there exists $\phi_{U}\in {\mathcal{D}}'(U)$ such that $E=\nabla \phi_{U}$ in $U$ (cf.~\textit{e.g.}, Voigt \cite[Thm.~1.2]{Vo23}). Since 
 \[
 \Delta\phi_U={\mathrm{div}}\, \nabla \phi_{U}={\mathrm{div}}\,E=0\quad\text{in}\ U\,,
 \]
we deduce that $\phi_U$ is harmonic in $U$. Hence, the first order derivatives of $\phi_U$ are also harmonic in $U$, \textit{i.e.}, the components of $E$ are harmonic in $\Omega$.\hfill  $\Box$ 

\vspace{\baselineskip}

 Next, we prove the following form of the Fundamental Theorem of vector calculus for harmonic vector fields in an exterior domain that 
  generalizes the corresponding classical identity 
(see Martensen \cite[p.~97]{Ma68}, von Wahl \cite[(0.3), p.~125]{vo92}, 
Kirsch and Hettlich \cite[Thm.~3.25]{KiHe15}).
\begin{theorem}\label{thm:fuveceh}
Let $\alpha\in]0,1[$. Let $\Omega$ be a bounded open subset of ${\mathbb{R}}^3$ of class $C^{1,\alpha}$. Let $E\in C^{0,\alpha}_{{\mathrm{loc}}}(\overline{\Omega^-},{\mathbb{C}}^3)$ be a harmonic vector field in $\Omega^-$ (cf.~Definition \ref{defn:havefi}). Let  
\begin{equation}\label{thm:fuveceh1}
\lim_{y\to\infty}E(y)=0\,.
\end{equation}
Then we have
\begin{eqnarray}
\label{thm:fuveceh2}
\lefteqn{
{\mathrm{curl}}_x\int_{\partial\Omega}S_3(x-y)\nu_{\Omega^-}(y)\bar{\wedge}E(y)\,d\sigma_y
}
\\ \nonumber
&&\qquad\quad
-D_x\int_{\partial\Omega}S_3(x-y)\nu_{\Omega^-}(y)\cdot E(y)\,d\sigma_y
=
\left\{
\begin{array}{ll}
0 & {\text{if}}\ x\in  \Omega
\,,
\\
 E(x) & {\text{if}}\ x\in\Omega^-\,.
\end{array}\right.
\end{eqnarray}
In particular, 
\begin{equation}\label{thm:fuveceh3}
\sup_{x\in\overline{\Omega^-}}|x|^2 |E(x)|<+\infty\,.
\end{equation}
\end{theorem}
{\bf Proof.} Let $x\in {\mathbb{R}}^3\setminus\partial\Omega$. Let $r\in]0,+\infty[$ be such that
$\overline{\Omega}\cup\{x\}\subseteq {\mathbb{B}}_3(0,r)$. Then the set ${\mathbb{B}}_3(0,r)\setminus\overline{\Omega}$ is of class $C^{1,\alpha}$ and
\begin{eqnarray*} 
&&\partial\left({\mathbb{B}}_3(0,r)\setminus\overline{\Omega}\right)=
(\partial\Omega)\cup \partial {\mathbb{B}}_3(0,r)\,, 
\\ \nonumber
&&\nu_{
 {\mathbb{B}}_3(0,r)\setminus\overline{\Omega} }(y)=
 \left\{
 \begin{array}{ll}
\nu_{\Omega^-}(y) &
 \ \ \forall y\in \partial\Omega\,,
 \\
 \nu_{{\mathbb{B}}_3(0,r)}(y)&
  \ \ \forall y\in \partial {\mathbb{B}}_3(0,r)\,.
  \end{array}\right.
\end{eqnarray*}
By the Fundamental Theorem of vector calculus in the form of Theorem \ref{thm:cudirepl} with $\lambda=0$, we have
\begin{eqnarray}\label{thm:fuveceh4} 
\lefteqn{
{\mathrm{curl}}_x\int_{\partial\Omega}S_3(x-y)\nu_{\Omega^-}(y)\bar{\wedge}E(y)\,d\sigma_y
}
\\ \nonumber
&&\quad
-D_x\int_{\partial\Omega}S_3(x-y)\nu_{\Omega^-}(y)\cdot E(y)\,d\sigma_y
\\ \nonumber
&&\quad
+
{\mathrm{curl}}_x\int_{\partial{\mathbb{B}}_3(0,r)}S_3(x-y)\nu_{{\mathbb{B}}_3(0,r)}(y)\bar{\wedge}E(y)\,d\sigma_y
\\ \nonumber
&&\quad
-D_x\int_{{\mathbb{B}}_3(0,r)}S_3(x-y)\nu_{{\mathbb{B}}_3(0,r)}(y)\cdot E(y)\,d\sigma_y
=
\left\{
\begin{array}{ll}
0 & {\text{if}}\ x\in  \Omega
\,,
\\
 E(x) & {\text{if}}\ x\in\Omega^-\,.
\end{array}\right. 
\end{eqnarray}
Next, we note that
 \begin{eqnarray}\label{thm:fuveceh5} 
\lefteqn{
\left|\nabla_xS_3(x-y)\right|
=\frac{1}{4\pi}\left|\frac{x-y}{|x-y|^3}\right|
}
\\ \nonumber
&&\qquad 
\leq \frac{1}{4\pi}\frac{1}{(|y|-|x|)^2} 
=  \frac{1}{4\pi}\frac{1}{(r-|x|)^2} \qquad\forall y\in \partial{\mathbb{B}}_3(0,r)\,.
\end{eqnarray}
Then formula (\ref{prop:curlsl2})  for the curl of a single layer vector potential   and inequality
(\ref{thm:fuveceh5}) imply that
 \begin{eqnarray}\label{thm:fuveceh6} 
\lefteqn{
\biggl|{\mathrm{curl}}_x\int_{\partial{\mathbb{B}}_3(0,r)}S_3(x-y)\nu_{{\mathbb{B}}_3(0,r)}(y)\bar{\wedge}E(y)\,d\sigma_y
}
\\ \nonumber
&&\qquad\quad
-D_x\int_{\partial{\mathbb{B}}_3(0,r)}S_3(x-y)\nu_{{\mathbb{B}}_3(0,r)}(y)\cdot E(y)\,d\sigma_y\biggr|
\\ \nonumber
&&\qquad=\biggl|\int_{\partial{\mathbb{B}}_3(0,r)}\nabla_x S_3(x-y)\bar{\wedge}(\nu_{{\mathbb{B}}_3(0,r)}(y)\bar{\wedge}E(y))\,d\sigma_y
\\ \nonumber
&&\qquad\quad
- \int_{\partial{\mathbb{B}}_3(0,r)}\nabla_xS_3(x-y)\nu_{{\mathbb{B}}_3(0,r)}(y)\cdot E(y)\,d\sigma_y\biggr|
\\ \nonumber
&&\qquad
\leq\frac{2}{4\pi}\frac{4\pi r^2}{(r-|x|)^2}\sup_{y\in {\mathbb{B}}_3(0,r)}|E(y)|
\,.
\end{eqnarray}
Then the limiting assumption  (\ref{thm:fuveceh1}) of $E$ at infinity and  inequality (\ref{thm:fuveceh6}) imply that we can let $r$ tend to $+\infty$ in formula (\ref{thm:fuveceh4}) and deduce the validity of equality (\ref{thm:fuveceh2}). By formula  (\ref{thm:fuveceh2}) in $\Omega^-$ and  Proposition \ref{prop:sidohalade1} (i),  
  inequality (\ref{thm:fuveceh3}) holds true.\hfill  $\Box$ 

\vspace{\baselineskip}

By applying Theorem \ref{thm:fuveceh} in the complement of a sufficiently large ball, we can easily verify the validity of the following known remark.
\begin{remark}\label{rem:eqdechavefi}{\em
 Let $\Omega$ be an open subset of ${\mathbb{R}}^3$  such that there exists a compact
subset $K$ of  ${\mathbb{R}}^3$ with $\Omega\supseteq {\mathbb{R}}^3\setminus K$. Let $E\in C^0(\Omega,{\mathbb{C}}^3)$ be a  harmonic vector field in the sense of Definition \ref{defn:havefi}.  Then
the following statements are equivalent.
\begin{enumerate}
\item[(i)] $\lim_{y\to\infty}E(y)=0$.
 \item[(ii)] There exists $ r\in]0,+\infty[$ such that $\Omega\supseteq  \left({\mathbb{R}}^3\setminus {\mathbb{B}}_3(0,r)\right)$ and 
 \[
 \sup_{x\in {\mathbb{R}}^3\setminus {\mathbb{B}}_3(0,r) 	}|x|  |E(x)|<+\infty\,.
 \]
 \item[(iii)] There exists $ r\in]0,+\infty[$ such that $\Omega\supseteq  \left({\mathbb{R}}^3\setminus {\mathbb{B}}_3(0,r)\right)$ and 
 \[
 \sup_{x\in {\mathbb{R}}^3\setminus {\mathbb{B}}_3(0,r) 	}|x|^2 |E(x)|<+\infty\,.
 \]
\end{enumerate}
We also note that conditions (i), (ii) are equivalent to the condition that the components of $E$ are harmonic at infinity (cf.~\textit{e.g.}, \cite[Defn.~3.21, Thm.~3.22]{DaLaMu21}). Indeed, the components of $E$ are harmonic in $\Omega$.  If any of the conditions (i)--(iii) above are satisfied, then we say that $E$ is harmonic at infinity.\par  In particular, the decay rate at infinity of a harmonic vector field in the sense of 
  Definition \ref{defn:havefi} that is harmonic at infinity is stronger than the decay rate at infinity  of a vector field whose components are harmonic and harmonic at infinity. 
}\end{remark}

\section{The Biot-Savart  acoustic layer potential}

Let  $\alpha\in]0,1]$. Let  $\Omega$ be a bounded open subset of ${\mathbb{R}}^{3}$ of class $C^{1,\alpha}$. Let $\lambda\in {\mathbb{C}}$. If $S_{3,\lambda} $ is a fundamental solution 
of the operator $\Delta+\lambda$ and $\mu\in (C^{1,\alpha}(\partial\Omega))'$, then we define the Biot-Savart  acoustic layer potential corresponding to $\mu$ by setting
 \begin{equation}\label{eq:dbiotsava}
BS_{\partial\Omega}[S_{3,\lambda} ,\mu]  \equiv
-{\mathrm{curl}}\, v_\Omega[S_{3,\lambda} ,\mu]\in {\mathcal{D}}'({\mathbb{R}}^3,{\mathbb{C}}^3)\,,
\end{equation}
and we  set
\begin{eqnarray}\label{eq:dbiotsavapm}
BS_{\partial\Omega}^+[\mu]&\equiv&\left(
BS_{\partial\Omega}[\mu]
 \right)_{|\Omega}
\qquad\text{in}\ \Omega\,,
\\ \nonumber
BS_{\partial\Omega}^-[\mu] &\equiv&
\left(
BS_{\partial\Omega}[\mu]
 \right)_{|\Omega^-}
\qquad\text{in}\ \Omega^-\,.
\end{eqnarray}
We now analyze the properties of the  Biot-Savart  acoustic layer potential because 
it appears in the Fundamental Theorem of   vector calculus. By applying  regularity results for the distributional  acoustic single layer potential of \cite{La25a} that extend the validity of the corresponding classical properties, we can deduce the validity of the following statement that collects the properties of the Biot-Savart  acoustic layer potential that we need in the sequel. 
\begin{theorem}\label{thm:biosavprop0a}
 Let $\alpha\in]0,1[$. 
 Let $\Omega$ be a bounded open   subset of ${\mathbb{R}}^{3}$ of class $C^{1,\alpha}$.   Let $\lambda\in {\mathbb{C}}$.  Let $S_{3,\lambda} $ be a fundamental solution 
of the operator $\Delta+\lambda$. Then the following statements hold.
\begin{enumerate}
\item[(i)] Let $a\in C^{0,\alpha}(\partial\Omega,{\mathbb{C}}^3)$. 
Then $BS_{\partial\Omega}^+[S_{3,\lambda} ,a]$ belongs to $ C^{0,\alpha}(\overline{\Omega}, {\mathbb{C}}^3)_\Delta$, $BS_{\partial\Omega}^+[S_{3,\lambda} ,a]$ belongs to $ C^{0,\alpha}_{
{\mathrm{loc}} }(\overline{\Omega^-}, {\mathbb{C}}^3)_\Delta$ and
 \begin{eqnarray}\label{thm:biosavprop0a1}
\lefteqn{
BS_{\partial\Omega}^\pm[S_{3,\lambda} ,a](x)
}
\\ \nonumber
&&\qquad 
=\pm\frac{1}{2}\nu_\Omega(x)\bar{\wedge}a(x)-{\mathrm{p.v.}}\int_{\partial\Omega}\nabla_xS_{3,\lambda}(x-y)\bar{\wedge}a(y)\,d\sigma_y\,,
\end{eqnarray}
for all $x\in\partial\Omega$.
\item[(ii)] Let $a\in C^{0,\alpha}(\partial\Omega,{\mathbb{C}}^3)$. Then
 \begin{eqnarray}\label{thm:biosavprop0a2}
\lefteqn{
\nu_\Omega(x)\bar{\wedge}BS_{\partial\Omega}^\pm[S_{3,\lambda} ,a](x)
=
\pm\frac{1}{2}\left(\nu_\Omega(x)\cdot a(x)\right)\nu_\Omega(x)\mp\frac{1}{2} a(x)
}
\\ \nonumber
&&\qquad\qquad\qquad\qquad 
-{\mathrm{p.v.}}\int_{\partial\Omega}\nu_\Omega(x)\bar{\wedge}
\left(\nabla_xS_{3,\lambda}(x-y)\bar{\wedge}a(y)\right)\,d\sigma_y\,,
\end{eqnarray}
for all $x\in\partial\Omega$.
\item[(iii)] Let $a\in C^{0,\alpha}(\partial\Omega,{\mathbb{C}}^3)$. Then
 \begin{eqnarray}\label{thm:biosavprop0a3}
\lefteqn{
\nu_\Omega(x)\cdot BS_{\partial\Omega}^\pm[S_{3,\lambda} ,a](x)
}
\\ \nonumber
&&\qquad\qquad\qquad\quad 
=-{\mathrm{p.v.}}\int_{\partial\Omega}\nu_\Omega(x)\cdot
\left(\nabla_xS_{3,\lambda}(x-y)\bar{\wedge}a(y)\right)\,d\sigma_y\,,
\end{eqnarray}
for all $x\in\partial\Omega$.
\item[(iv)] Let $a\in V^{-1,\alpha}(\partial\Omega,{\mathbb{C}}^3)$. Then $BS_{\partial\Omega}[S_{3,\lambda} ,a]_{|{\mathbb{R}}^3\setminus\partial\Omega}\in 
C^\infty({\mathbb{R}}^3\setminus\partial\Omega,{\mathbb{C}}^3)$ and
\begin{equation}\label{thm:biosavprop0a4}
(\Delta +\lambda)\left[BS_{\partial\Omega}[S_{3,\lambda} ,a]\right]=0\,,\quad
{\mathrm{div}}\,\left[BS_{\partial\Omega}[S_{3,\lambda} ,a]\right]=0\quad\text{in}\ {\mathbb{R}}^3\setminus\partial\Omega\,.
\end{equation}
\end{enumerate}
\end{theorem}
{\bf Proof.} Let $a\equiv (a_1, a_2, a_3)$. By classical regularity properties of the acoustic single layer potential, we have $v^+_\Omega[S_{3,\lambda} ,a_l]
\in C^{1,\alpha}(\overline{\Omega})$, $v^-_\Omega[S_{3,\lambda} ,a_l]\in C^{1,\alpha}_{
{\mathrm{loc}} }(\overline{\Omega^-})$ and
\begin{equation}\label{thm:biosavprop0a6}
\frac{\partial}{\partial x_j}v^\pm_\Omega[S_{3,\lambda} ,a_l](x)
=\mp\frac{1}{2}(\nu_\Omega)_j (x)a_l(x) +{\mathrm{p.v.}}\int_{\partial\Omega}
\frac{\partial}{\partial x_j}S_{3,\lambda}(x-y)a_l(y)\,d\sigma_y\,, 
\end{equation}
for all $x\in\partial\Omega$ and $l,j\in\{1,2,3\}$ (cf.~\textit{e.g.}, \cite[Thm.~7.1]{DoLa17}). Since $v_\Omega[S_{3,\lambda} ,a_l]$ and its first order partial derivatives satisfy the Helmholtz equation in ${\mathbb{R}}^3\setminus\partial\Omega$, we must also have
\[
\frac{\partial}{\partial x_j}v^+_\Omega[S_{3,\lambda} ,a_l]
\in C^{0,\alpha}(\overline{\Omega})_\Delta\,,\quad
v^-_\Omega[S_{3,\lambda} ,a_l]\in C^{0,\alpha}_{
{\mathrm{loc}} }(\overline{\Omega^-})_\Delta\quad\forall l,j\in\{1,2,3\}\,.
\]
Then the memberships of statement (i) hold true and formula (\ref{thm:biosavprop0a6}) 
together with the elementary equality
\[
\nabla_x \left(S_{3,\lambda}(x-y)a(y)\right)
=\nabla_xS_{3,\lambda}(x-y)\bar{\wedge} a(y)
\qquad\forall  (x,y)\in {\mathbb{R}}^3\times\partial\Omega\,,x\neq y\,,
\]
imply the validity of equality (\ref{thm:biosavprop0a1}). Statement (ii) follows by statement (i) and by the elementary equality
\[
\nu_\Omega(x)\bar{\wedge}\left(\nu_\Omega(x)\bar{\wedge}a(x)\right)
=\left(\nu_\Omega(x)\cdot a(x)\right)\nu_\Omega(x)- a(x)
\qquad\forall x\in\partial\Omega\,.
\]
Statement (iii) follows by statement (i). We now  prove  statement (iv).  Since   
\[
(\Delta+\lambda)\left[v_\Omega[S_{3,\lambda} ,a]\right]=0\qquad\text{in}\  {\mathbb{R}}^3\setminus\partial\Omega  
\]
in the sense of distributions  (cf. (\ref{eq:dsila})) and $\Delta+\lambda $ is elliptic, then 
$v_\Omega[S_{3,\lambda} ,a]$ is of class $C^\infty$ in ${\mathbb{R}}^3\setminus\partial\Omega$ and 
\begin{eqnarray*} 
\lefteqn{
\Delta\left[-{\mathrm{curl}}\, v_\Omega[S_{3,\lambda} ,a]\right]
=
-{\mathrm{curl}}\,\Delta v_\Omega[S_{3,\lambda} ,a]
}
\\ \nonumber
&&\qquad 
={\mathrm{curl}}\,\lambda v_\Omega[S_{3,\lambda} ,a]
=-\lambda\left[-{\mathrm{curl}}\, v_\Omega[S_{3,\lambda} ,a]\right]\,,
\\ \nonumber
\lefteqn{
{\mathrm{div}}\,\left[-{\mathrm{curl}}\, v_\Omega[S_{3,\lambda} ,a]\right]=0\,,
}
\end{eqnarray*}
in ${\mathbb{R}}^3\setminus\partial\Omega$.\hfill  $\Box$ 

\vspace{\baselineskip}

 \begin{theorem}\label{thm:bisalco}
 Let $m\in {\mathbb{N}}$. Let $\alpha\in]0,1[$. Let $\Omega$ be a bounded open set of ${\mathbb{R}}^3$ of class $C^{\max\{1,m\},\alpha}$. Then the following statements hold.
\begin{enumerate}
\item[(i)] If $m=0$, then the  map $BS_{\partial\Omega}^+$ is linear and continuous from the space $V^{-1,\alpha}(\partial\Omega,{\mathbb{C}}^3)$ to $C^{-1,\alpha}(\overline{\Omega}, {\mathbb{C}}^3)$.
\item[(ii)] If $m=1$, then the  map $BS_{\partial\Omega}^+$ is linear and continuous from the space $C^{0,\alpha}(\partial\Omega,{\mathbb{C}}^3)$ to $C^{0,\alpha}(\overline{\Omega}, {\mathbb{C}}^3)_\Delta$.
\item[(iii)] If $m\geq 2$, then the map $BS_{\partial\Omega}^+$ is linear and continuous from the space  $C^{m-1,\alpha}(\partial\Omega,{\mathbb{C}}^3)$ to $C^{m-1,\alpha}(\overline{\Omega}, {\mathbb{C}}^3)$.
\item[(iv)] If $m=0$, then the  map $BS_{\partial\Omega}^-$ is linear and continuous from the space $V^{-1,\alpha}(\partial\Omega,{\mathbb{C}}^3)$ to $C^{-1,\alpha}_{
{\mathrm{loc}} }(\overline{\Omega^-}, {\mathbb{C}}^3)$.
\item[(v)] If $m=1$, then the  map $BS_{\partial\Omega}^-$ is linear and continuous from the space  $C^{0,\alpha}(\partial\Omega,{\mathbb{C}}^3)$ to $C^{0,\alpha}_{
{\mathrm{loc}} }(\overline{\Omega^-}, {\mathbb{C}}^3)_\Delta$.
\item[(vi)] If $m\geq 2$, then the map $BS_{\partial\Omega}^-$ is linear and continuous from the space  $C^{m-1,\alpha}(\partial\Omega,{\mathbb{C}}^3)$ to $C^{m-1,\alpha}_{
{\mathrm{loc}} }(\overline{\Omega^-}, {\mathbb{C}}^3)$. 
\end{enumerate}
\end{theorem}
{\bf Proof.} Statements (i), (iv) follow by \cite[Thm.~5.3]{La25a}. Statements (ii), (iii), (v), (vi) follow by classical regularity properties of the acoustic single layer potential and by noting that the single layer potential solves the Helmholtz equation in ${\mathbb{R}}^3\setminus\partial\Omega$ (cf.~\textit{e.g.}, reference \cite[Thm.~7.1]{DoLa17} with Dondi).\hfill  $\Box$ 

\vspace{\baselineskip}

\section{The tangential component of the Biot-Savart  acoustic layer potential}

\begin{definition}\label{defn:tbiosav}
  Let $\alpha\in]0,1]$. 
 Let $\Omega$ be a bounded open   subset of ${\mathbb{R}}^{3}$ of class $C^{1,\alpha}$.   Let $\lambda\in {\mathbb{C}}\setminus\{0\}$. Let $S_{3,\lambda}$ be a fundamental solution of $\Delta+\lambda$. If $a\in C^{0,\alpha}(\partial\Omega,{\mathbb{C}}^3)$, then
   the tangential component of the Biot-Savart  acoustic layer potential associated to $S_{3,\lambda}$ is defined to be the integral 
\begin{equation}\label{defn:tbiosav1}
M_\Omega[S_{3,\lambda},a](x)
\equiv
-{\mathrm{p.v.}}\int_{\partial\Omega}\nu_\Omega(x)\bar{\wedge}
\left(\nabla_xS_{3,\lambda}(x-y)\bar{\wedge}a(y)\right)\,d\sigma_y
\end{equation}
for all $x\in\partial\Omega$.
\end{definition}
As we have already seen,  the integral in  the right hand side of (\ref{defn:tbiosav1}) exists in the sense of the principal value and appears in the jump formula of Theorem \ref{thm:biosavprop0a} (ii).
In order to analyze the regularity properties of the operator $M_\Omega[S_{3,\lambda},\cdot]$ in the limiting case $\alpha=1$, we need to introduce the following function
\begin{equation}
\label{omth}
\omega_{1}(r)\equiv
\left\{
\begin{array}{ll}
0 &r=0\,,
\\
r \vert \ln r \vert  &r\in]0,e^{-1}]\,,
\\
e^{-1}\vert \ln e^{-1} \vert  & r\in ]e^{-1},+\infty[\,,
\end{array}
\right.
\end{equation}
 
Then for the (classical) definition of the generalized Schauder space    $C^{m,\omega_1}(\partial\Omega)$ with $m\in {\mathbb{N}}$ when $\Omega$ is a bounded open subset of ${\mathbb{R}}^n$ of class $C^{m,1}$, we refer for example to reference \cite[\S 2]{DoLa17}  with Dondi. Then if $m\geq 1$, $\Omega$ is of class $C^{m,\alpha}$ for $\alpha\in]0,1]$ and  of class $C^{m,1}$, then
we  set 
\begin{eqnarray*}
C^{m-1,\alpha}_t(\partial\Omega,{\mathbb{C}}^n)\equiv \left\{
 a\in C^{m-1,\alpha}(\partial\Omega,  {\mathbb{C}}^n):\,  a(x)\cdot\nu_\Omega(x)=0\,,\ 
   \forall x\in \partial\Omega\right\},
\\
C^{m-1,\omega_1}_t(\partial\Omega,{\mathbb{C}}^n)\equiv \left\{
 a\in C^{m-1,\omega_1}(\partial\Omega,  {\mathbb{C}}^n):\,  a(x)\cdot\nu_\Omega(x)=0\,,\ 
   \forall x\in \partial\Omega\right\},
\end{eqnarray*}
respectively.
Then by exploiting a classical formula as in Colton and Kress \cite[proof of Thm.~2.26, p.~60]{CoKr92} 
and continuity properties for classical boundary integral operators, we can readily deduce the validity of the following result, that generalizes  a corresponding result of Kirsch  \cite[Thm.~3.3 (d)]{Ki89}
\begin{theorem}\label{thm:defn:tbiosavcosch}
 Let $\alpha\in]0,1]$, $m\in {\mathbb{N}}\setminus\{0\}$. 
 Let $\Omega$ be a bounded open   subset of ${\mathbb{R}}^{3}$.   Let $\lambda\in {\mathbb{C}}$. Let $S_{3,\lambda}$ be a fundamental solution of $\Delta+\lambda$. Then the following statements hold.
 \begin{enumerate}
 \item[(i)] If  $\alpha\in]0,1[$,  $m\geq 1$ and $\Omega$ is of class $C^{m,\alpha}$, then the operator $M_\Omega[S_{3,\lambda},\cdot]$ is linear and continuous from
$C^{m-1,\alpha}(\partial\Omega,{\mathbb{C}}^3)$ to $C^{m-1,\alpha}_t(\partial\Omega,{\mathbb{C}}^3)$.
\item[(ii)] If  $\alpha=1$, $m\geq 1$  and $\Omega$ is of class $C^{m,1}$, then the operator $M_\Omega[S_{3,\lambda},\cdot]$ is linear and continuous from
$C^{m-1,1}(\partial\Omega,{\mathbb{C}}^3)$ to $C^{m-1,\omega_1}_t(\partial\Omega,{\mathbb{C}}^3)$.
\item[(iii)] If  $\alpha\in]0,1[$, $\beta\in]0,\alpha]$, $m=1$   and $\Omega$ is of class $C^{1,\alpha}$, then the operator $M_\Omega[S_{3,\lambda},\cdot]$  is linear and continuous from
$C^{0,\beta}_t(\partial\Omega,{\mathbb{C}}^3)$ to $C^{0,\alpha}_t(\partial\Omega,{\mathbb{C}}^3)$.
\item[(iv)]  If  $\alpha=1$, $\beta\in]0,1]$, $m=1$  and $\Omega$ is of class $C^{1,1}$, then the operator $M_\Omega[S_{3,\lambda},\cdot]$  is linear and continuous from the space 
$C^{0,\beta}_t(\partial\Omega,{\mathbb{C}}^3)$ to $C^{0,\omega_1}_t(\partial\Omega,{\mathbb{C}}^3)$.

\item[(v)] If  $\alpha\in]0,1[$,   $m\geq 2$  and $\Omega$ is of class $C^{m,\alpha}$, then the operator $M_\Omega[S_{3,\lambda},\cdot]$ is linear and continuous from
$C^{m-2,\alpha}_t(\partial\Omega,{\mathbb{C}}^3)$ to $C^{m-1,\alpha}_t(\partial\Omega,{\mathbb{C}}^3)$.
\item[(vi)]  If  $\alpha=1$,   $m\geq 2$  and $\Omega$ is of class $C^{m,1}$, then the operator $M_\Omega[S_{3,\lambda},\cdot]$ is linear and continuous from
$C^{m-2,1}_t(\partial\Omega,{\mathbb{C}}^3)$ to $C^{m-1,\omega_1}_t(\partial\Omega,{\mathbb{C}}^3)$.
\end{enumerate}
\end{theorem}
{\bf Proof.} The tangentiality of the values of $M$ follows by the definition of $M$. By following Colton and Kress \cite[proof of Thm.~2.26, p.~60]{CoKr92}, we 
exploit a known identity for the double vector product (cf. \textit{e.g.}, Kirsch and Hettlich \cite[Thm.~A.2, p.~313]{KiHe15})  and we write the $j$-th component $M_\Omega[S_{3,\lambda},a]_j(x)$ of $M_\Omega[S_{3,\lambda},a](x)$ in the form
 \begin{eqnarray}\label{thm:defn:tbiosavcosch1}
\lefteqn{
M_\Omega[S_{3,\lambda},a]_j(x)
=-{\mathrm{p.v.}}\int_{\partial\Omega}\frac{\partial S_{3,\lambda}}{\partial x_j}(x-y) \left(
\nu_\Omega(x)\cdot a(y) 
\right) 
}
\\ \nonumber
&&\qquad\qquad\qquad 
- a_j(y)\left(
\nabla_xS_{3,\lambda}(x-y)\cdot\nu_\Omega(x)
\right)\,d\sigma_y
\\ \nonumber
&& 
=-\int_{\partial\Omega}\frac{\partial S_{3,\lambda}}{\partial x_j}(x-y) \left(
\left(\nu_\Omega(x)-\nu_\Omega(y)\right)\cdot a(y) 
\right)\,d\sigma_y
\\ \nonumber
&&\qquad
-{\mathrm{p.v.}}\int_{\partial\Omega}\frac{\partial S_{3,\lambda}}{\partial x_j}(x-y) \left(
\nu_\Omega(y)\cdot a(y) 
\right)\,d\sigma_y
+W_\Omega^t[S_{3,\lambda},a_j](x)
\\ \nonumber
&&
=-\sum_{l=1}^3Q\left[\frac{\partial S_{3,\lambda}}{\partial x_j},(\nu_\Omega)_l,a_l\right](x)
\\ \nonumber
&&\qquad
-V\left[\frac{\partial S_{3,\lambda}}{\partial x_j},\nu_\Omega \cdot a\right](x)
+W_\Omega^t[S_{3,\lambda},a_j](x)\,,
\end{eqnarray}
 where $W_\Omega^t[S_{3,\lambda},\cdot]$ is the transposed  operator of $W_\Omega[S_{3,\lambda},\cdot]$ (cf.~(\ref{thm:dlaybdry})) and
\begin{eqnarray*}
\lefteqn{
Q\left[\frac{\partial S_{3,\lambda}}{\partial x_j},(\nu_\Omega)_l,a_l\right](x)
}
\\ \nonumber
&&\qquad
\equiv
\int_{\partial\Omega}\left((\nu_\Omega)_l(x)-(\nu_\Omega)_l(y)\right)\frac{\partial S_{3,\lambda}}{\partial x_j}(x-y)a_l(y)\,d\sigma_y\,,
\\ \nonumber
\lefteqn{
V\left[\frac{\partial S_{3,\lambda}}{\partial x_j},\nu_\Omega \cdot a\right](x)
\equiv \int_{\partial\Omega}\frac{\partial S_{3,\lambda}}{\partial x_j}(x-y)
\nu_\Omega \cdot a(y)\,d\sigma_y\,,
}
\end{eqnarray*}
for all $x\in\partial\Omega$, $j,l\in\{1,2,3\}$. If $m\geq 1$, then
\begin{eqnarray}\nonumber
&&V\left[\frac{\partial S_{3,\lambda}}{\partial x_j},\cdot \right]
\in
{\mathcal{L}}\left(
C^{m-1,\alpha}(\partial\Omega,{\mathbb{C}}),C^{m-1,\alpha}(\partial\Omega,{\mathbb{C}})
\right)\ \ \text{if}\ \alpha\in ]0,1[\,,
\\ \label{thm:defn:tbiosavcosch2}
&&V\left[\frac{\partial S_{3,\lambda}}{\partial x_j},\cdot \right]
\in
{\mathcal{L}}\left(
C^{m-1,1}(\partial\Omega,{\mathbb{C}}),C^{m-1,\omega_1}(\partial\Omega,{\mathbb{C}})
\right)\ \ \text{if}\ \alpha=1\,,
\end{eqnarray}
(cf.~Miranda \cite{Mi65}, Wiegner~\cite{Wi93}, Dalla Riva \cite{Da13}, Dalla Riva, Morais and Musolino \cite{DaMoMu13} and references therein, reference \cite[Thm.~7.1]{DoLa17} with Dondi, \cite[Prop.~15.3 (i), Thm.~15.5 (i)]{La25c}).
If $m=1$, $\beta\in]0,\alpha]$, then the components of $\nu_\Omega$ are of class $C^{0,\alpha}(\partial\Omega)$ and 
\begin{eqnarray} \nonumber
 Q\left[\frac{\partial S_{3,\lambda}}{\partial x_j},(\nu_\Omega)_l,\cdot \right]
&\in&
{\mathcal{L}}\left(
C^{0,\beta}(\partial\Omega,{\mathbb{C}}),C^{0,\alpha}(\partial\Omega,{\mathbb{C}})
\right)\ \ \text{if}\ \alpha\in ]0,1[\,,
\\\label{thm:defn:tbiosavcosch3}
Q\left[\frac{\partial S_{3,\lambda}}{\partial x_j},(\nu_\Omega)_l,\cdot \right]
&\in&
{\mathcal{L}}\left(
C^{0,\beta}(\partial\Omega,{\mathbb{C}}),C^{0,\omega_1}(\partial\Omega,{\mathbb{C}})
\right)\ \ \text{if}\ \alpha=1\,,
\end{eqnarray}
(cf.~reference \cite[Thm.~8.2]{DoLa17} with Dondi). If $m\geq 2$, then the components of $\nu_\Omega$ are of class $C^{m-1,\alpha}(\partial\Omega)$ and 
\begin{eqnarray} \nonumber
 Q\left[\frac{\partial S_{3,\lambda}}{\partial x_j},(\nu_\Omega)_l,\cdot \right]
&\in&
{\mathcal{L}}\left(
C^{m-2,\alpha}(\partial\Omega,{\mathbb{C}}),C^{m-1,\alpha}(\partial\Omega,{\mathbb{C}})
\right)\ \ \text{if}\ \alpha\in ]0,1[\,,
\\\label{thm:defn:tbiosavcosch4}
Q\left[\frac{\partial S_{3,\lambda}}{\partial x_j},(\nu_\Omega)_l,\cdot \right]
&\in&
{\mathcal{L}}\left(
C^{m-2,1}(\partial\Omega,{\mathbb{C}}),C^{m-1,\omega_1}(\partial\Omega,{\mathbb{C}})
\right)\   \text{if}\ \alpha=1\, 
\end{eqnarray}
(cf.~\cite[Thm.~6.1, 6.14]{La23c}). Moreover, if $\beta\in]0,\alpha]$, we 
\begin{eqnarray}\nonumber
&&C^{m-1,\beta}(\partial\Omega,{\mathbb{C}})  
  \subseteq
C^{m-2,\alpha}(\partial\Omega,{\mathbb{C}})\  \text{if}\ \alpha\in ]0,1[\,,
\\	\label{thm:defn:tbiosavcosch5}
&&C^{m-1,\beta}(\partial\Omega,{\mathbb{C}})  
 \subseteq
C^{m-2,1}(\partial\Omega,{\mathbb{C}})\ \ \text{if}\ \alpha=1\,,
\end{eqnarray}
where the inclusions are continuous. If $m=1$, $\beta\in]0,\alpha]$, then 
\begin{eqnarray}\label{thm:defn:tbiosavcosch6}
&&W_\Omega^t[S_{3,\lambda},\cdot  ]
\in
{\mathcal{L}}\left(
C^{0,\beta}(\partial\Omega,{\mathbb{C}}),C^{0,\alpha}(\partial\Omega,{\mathbb{C}})
\right)\quad\text{if}\ \alpha\in ]0,1[\,,
\\ \nonumber
&&W_\Omega^t[S_{3,\lambda},\cdot  ]
\in
{\mathcal{L}}\left(
C^{0,\beta}(\partial\Omega,{\mathbb{C}}),C^{0,\omega_1}(\partial\Omega,{\mathbb{C}})
\right)\quad\text{if}\ \alpha=1\,,
\end{eqnarray}
(cf.~reference \cite[Thm.~10.1 (ii)]{DoLa17} with Dondi, \cite[Thm.~6.6]{La24}). If $m\geq 2$,   then 
\begin{eqnarray} \nonumber 
W_\Omega^t[S_{3,\lambda},\cdot  ]
&\in&
{\mathcal{L}}\left(
C^{m-2,\alpha}(\partial\Omega,{\mathbb{C}}),C^{m-1,\alpha}(\partial\Omega,{\mathbb{C}})
\right)\quad\text{if}\ \alpha\in ]0,1[\,,
\\ \label{thm:defn:tbiosavcosch7}
W_\Omega^t[S_{3,\lambda},\cdot  ]
&\in&
{\mathcal{L}}\left(
C^{m-2,1}(\partial\Omega,{\mathbb{C}}),C^{m-1,\omega_1}(\partial\Omega,{\mathbb{C}})
\right)\quad\text{if}\ \alpha=1\,,
\end{eqnarray}
(cf.~\cite[Thm.~8.1]{La23c}). 
In case of statements (iii), (iv), (v), (vi), we have $\nu\cdot a=0$ on $\partial\Omega$ and thus equality 
 (\ref{thm:defn:tbiosavcosch1}) and the statements in 
 (\ref{thm:defn:tbiosavcosch3})--(\ref{thm:defn:tbiosavcosch7}) imply the validity of statements (iii), (iv), (v), (vi).\par
 
 Statements (i) and (ii) follow by equality 
 (\ref{thm:defn:tbiosavcosch1}) and the statements in 
 (\ref{thm:defn:tbiosavcosch2})--(\ref{thm:defn:tbiosavcosch7}) with $\beta=\alpha$.\hfill  $\Box$ 

\vspace{\baselineskip}

\begin{corollary}\label{corol:defn:tbiosavcompsch}
 Let $\alpha\in]0,1]$, $m\in {\mathbb{N}}\setminus\{0\}$. 
 Let $\Omega$ be a bounded open   subset of ${\mathbb{R}}^{3}$ of class $C^{m,\alpha}$.   Let $\lambda\in {\mathbb{C}}$. Let $S_{3,\lambda}$ be a fundamental solution of $\Delta+\lambda$. Then the following statements hold.
 \begin{enumerate}
\item[(i)]   If  $\alpha\in]0,1[$, then the linear operator $M_\Omega[S_{3,\lambda},\cdot]$  is compact in the space $C^{m-1,\alpha}_t(\partial\Omega,{\mathbb{C}}^3)$.
\item[(ii)] If  $\alpha=1$, then the linear operator $M_\Omega[S_{3,\lambda},\cdot]$  is compact in the space $C^{m-1,\omega_1}_t(\partial\Omega,{\mathbb{C}}^3)$.
\end{enumerate}
\end{corollary}
{\bf Proof.} Let $\beta\in]0,\alpha[$. Since $C^{0,\alpha}_t(\partial\Omega,{\mathbb{C}}^3)$ is compactly  embedded into $C^{0,\beta}_t(\partial\Omega,{\mathbb{C}}^3)$ in case $m=1$  and 
$C^{m-1,\alpha}_t(\partial\Omega,{\mathbb{C}}^3)$ is compactly  embedded into $C^{m-2,\alpha}_t(\partial\Omega,{\mathbb{C}}^3)$ in case $m\geq 2$
(cf.~\textit{e.g.}, reference \cite[Lem.~2.4]{DoLa17} with Dondi, \cite[Prop.~2.25]{DaLaMu21}), statement (i) follows by 
Theorem \ref{thm:defn:tbiosavcosch} (iii), (v).

Since $C^{0,\omega_1}_t(\partial\Omega,{\mathbb{C}}^3)$ is compactly  embedded into $C^{0,\beta}_t(\partial\Omega,{\mathbb{C}}^3)$ with $\beta\in]0,1[$ in case $m=1$  and 
$C^{m-1,\omega_1}_t(\partial\Omega,{\mathbb{C}}^3)$ is compactly  embedded into $C^{m-2,1}_t(\partial\Omega,{\mathbb{C}}^3)$ in case $m\geq 2$ (cf.~\textit{e.g.}, reference \cite[Lem.~2.4]{DoLa17}  with Dondi, \cite[Prop.~2.25]{DaLaMu21}), statement (ii) follows by 
Theorem \ref{thm:defn:tbiosavcosch} (iv), (vi).\hfill  $\Box$ 

\vspace{\baselineskip}

\section{An isomorphism theorem for H\"{o}lder continuous  harmonic vector fields with  vanishing normal component on the boundary}

We first prove the following approximation lemma.
\begin{lemma}\label{lem:aprhmad}
 Let $\alpha\in]0,1]$, $m\in {\mathbb{N}}\setminus\{0\}$, $h\in\{1,\dots,m\}$. 
 Let $\Omega$ be a bounded open subset of ${\mathbb{R}}^n$ of class $C^{m,\alpha}$.  
Let $u\in C^{h,\alpha}(\overline{\Omega})$ be such that
\begin{equation}\label{lem:aprhmad1}
\Delta u(x)=0\qquad\forall x\in\Omega\,.
\end{equation}
Then there exists a sequence $\{u_j\}_{j\in {\mathbb{N}}}$ in 
 $C^{h+1,\alpha}(\overline{\Omega})$ such that
 \begin{eqnarray}\label{lem:aprhmad2}
&&\Delta u_j(x)=0\qquad\forall x\in\Omega\,,\ \forall j\in {\mathbb{N}}\,,
 \\ \nonumber
 &&\sup_{j\in {\mathbb{N}}}\|u_j\|_{
 C^{h,\alpha}(\overline{\Omega}) 
 }<+\infty\,,\qquad
 \lim_{j\to\infty}u_j=u\quad\text{in}\ C^{h,\beta}(\overline{\Omega})\quad \forall\beta\in]0,\alpha[\,.
 \end{eqnarray}
\end{lemma} 
{\bf Proof.} By \cite[Lem.~A.3]{La24c}, there exists a sequence $\{f_j\}_{j\in {\mathbb{N}}}$ in 
 $C^{\infty}(\overline{\Omega})$ such that
\begin{equation}\label{lem:aprhmad3}
 \sup_{j\in {\mathbb{N}}}\|f_j\|_{
 C^{h,\alpha}(\overline{\Omega}) 
 }<+\infty\,,\qquad
 \lim_{j\to\infty}f_j=u\quad\text{in}\ C^{h,\beta}(\overline{\Omega})\quad \forall\beta\in]0,\alpha[\,.
 \end{equation} 
 Then we set
 \begin{equation}\label{lem:aprhmad4}
u_j\equiv f_j-{\mathcal{P}}[S_n,E_\Omega^\sharp[\Delta f_j]]\qquad\forall j\in {\mathbb{N}}\,.
\end{equation}
By condition (\ref{lem:aprhmad3}), we have
\begin{equation}\label{lem:aprhmad5}
 \sup_{j\in {\mathbb{N}}}\|\Delta f_j\|_{
 C^{h-2,\alpha}(\overline{\Omega}) 
 }<+\infty\,,\ \
 \lim_{j\to\infty}\Delta f_j=\Delta u=0\ \ \text{in}\ C^{h-2,\beta}(\overline{\Omega})\  \ \forall \beta\in]0,\alpha[\,.
\end{equation}
Since $\Omega$ is of class $C^{1,\alpha}$  and the volume potential ${\mathcal{P}}[S_n,\cdot]$ is a right inverse of $\Delta$, we have
\[
\Delta u_j(x)=0\qquad\forall x\in\Omega\,,\ \forall j\in {\mathbb{N}}\,,
\]
(cf.~\textit{e.g.}, \cite[Prop.~23 (81)]{La24d} and (\ref{prop:nschext1})). Since $\Omega$ is of class $C^{\max\{(h-2)+1,1\},\alpha}$,  
  the continuity of the volume potential ${\mathcal{P}}[S_n,\cdot]$ from
$C^{h-2,\beta}(\overline{\Omega})$ to $C^{h,\beta}(\overline{\Omega})$ for all $\beta\in]0,\alpha]$ implies that
\begin{eqnarray}\label{lem:aprhmad6}
\lefteqn{
\sup_{j\in {\mathbb{N}}}\|u_j\|_{
 C^{h,\alpha}(\overline{\Omega}) 
 }<+\infty\,,
 }
 \\ \nonumber
 &&\qquad\qquad
 \lim_{j\to\infty}u_j=u-{\mathcal{P}}[S_n,E_\Omega^\sharp[\Delta u]]
 =u\quad\text{in}\ C^{h,\beta}(\overline{\Omega})\quad \forall\beta\in]0,\alpha[\,.
\end{eqnarray}
 (see \cite[Prop.~23]{La24d} if $h=1$ and \cite[Thm.~20]{La24d} if $h>1$).  We also note that
 the membership of $f_j$ in $C^\infty(\overline{\Omega})\subseteq C^{h+1,\alpha}(\overline{\Omega})$, 
  the membership of $\Delta f_j$ in $C^\infty(\overline{\Omega})\subseteq C^{h-1,\alpha}(\overline{\Omega})$,
the membership of $\Omega$ in the class $C^{h,\alpha}$ and the linearity  of the volume potential ${\mathcal{P}}[S_n,E_\Omega^\sharp[\cdot]]$ from
$C^{h-1,\alpha}(\overline{\Omega})$ to $C^{h+1,\alpha}(\overline{\Omega})$
 imply that
$u_j\in C^{h+1,\alpha}(\overline{\Omega})$ for all $j\in {\mathbb{N}}$ (cf.~\cite[Thm.~20 (i)]{La24d}) .

\hfill  $\Box$ 

\vspace{\baselineskip}

Next, we prove the following distributional form of a  classical identity, where the normal derivatives on the boundary have to be interpreted   in the sense of distributions as in 
Propositions \ref{prop:ricodnu}, \ref{prop:recodnu}.
\begin{proposition}\label{prop:nodediv}
 Let $\alpha\in]0,1]$. 
 Let $\Omega$ be a bounded open   subset of ${\mathbb{R}}^{3}$ of class $C^{1,\alpha}$.  Let $a\in C^{0,\alpha}(\partial\Omega,{\mathbb{C}}^3)$, then
 \begin{eqnarray}\label{prop:nodediv1}
\frac{\partial}{\partial\nu_\Omega}{\mathrm{div}}\,v_\Omega^+[S_3,a]&= 
-{\mathrm{div}}_{\partial\Omega}\left(\nu_\Omega\bar{\wedge}{\mathrm{curl}}\,v_\Omega^+[S_3,a]\right)\quad\text{on}\ \partial\Omega\,,
\\ \nonumber
\frac{\partial}{\partial\nu_{\Omega^-}}{\mathrm{div}}\,v_\Omega^-[S_3,a]&=
-{\mathrm{div}}_{\partial\Omega}\left(\nu_{\Omega^-}\bar{\wedge}{\mathrm{curl}}\,v_\Omega^-[S_3,a]\right)\quad\text{on}\ \partial\Omega\,,
\end{eqnarray}
(see Definition \ref{defn:tandiv} of ${\mathrm{div}}_{\partial\Omega}$).
\end{proposition}
{\bf Proof.} By classical properties of the single layer potential, $v_\Omega^+[S_3,a]$ belongs to  $C^{1,\alpha}(\overline{\Omega},{\mathbb{C}}^3)$ and is harmonic in $\Omega$ (cf.\textit{e.g.}, \cite[Thm.~7.1]{DoLa17}).  Then Lemma \ref{lem:aprhmad} implies the existence of a sequence $\{v_j\}_{j\in {\mathbb{N}}}$ in 
 $C^{2,\alpha}(\overline{\Omega})$ such that
\begin{eqnarray}\label{prop:nodediv2}
&&\Delta v_j(x)=0\qquad\forall x\in\Omega\,,\ \forall j\in {\mathbb{N}}\,,
 \\ \nonumber
 &&\sup_{j\in {\mathbb{N}}}\|v_j\|_{
 C^{1,\alpha}(\overline{\Omega}) 
 }<+\infty\,,\quad
 \lim_{j\to\infty}v_j=v_\Omega^+[S_3,a]\quad\text{in}\ C^{1,\beta}(\overline{\Omega})
 \quad\forall\beta\in]0,\alpha[\,.
 \end{eqnarray}
 Since $v_\Omega^+[S_3,a]$ and $v_j$ for $j\in {\mathbb{N}}$ are harmonic in $\Omega$, we also have
 \begin{equation}\label{prop:nodediv3}
\sup_{j\in {\mathbb{N}}}\|v_j\|_{
 C^{1,\alpha}(\overline{\Omega})_\Delta
 }<+\infty\,,\quad
 \lim_{j\to\infty}v_j=v_\Omega^+[S_3,a]\quad\text{in}\ C^{1,\beta}(\overline{\Omega})_\Delta
 \quad\forall\beta\in]0,\alpha[\,.
 \end{equation}
Then the continuity of the divergence from $C^{1,\beta}(\overline{\Omega}, {\mathbb{C}}^3)_\Delta$ to
 $C^{0,\beta}(\overline{\Omega})_\Delta$, the continuity of 
 $\frac{\partial}{\partial\nu_\Omega}$ from $C^{0,\beta}(\overline{\Omega})_\Delta$ to $V^{-1,\beta}(\partial\Omega,{\mathbb{C}}^3)$ of Proposition \ref{prop:ricodnu} for all 
 $\beta\in]0,\alpha]$, the membership of ${\mathrm{curl}}\,v_j $ in $C^{0,\alpha}(\overline{\Omega},{\mathbb{C}}^3)$
 and the classical formula \cite[Lem.~5.28]{La26b} for the tangential divergence of the vector product 
 of $\nu_\Omega$ and of a function 
 of class $C^{0,\alpha}(\partial\Omega,{\mathbb{C}}^3)$ imply that
  \begin{eqnarray}\label{prop:nodediv4}
\lefteqn{
\frac{\partial}{\partial\nu_\Omega}{\mathrm{div}}\,v^+[S_3,a]
=\lim_{j\to\infty}\frac{\partial}{\partial\nu_\Omega}{\mathrm{div}}\,v_j
}
\\ \nonumber
&&\qquad 
=\lim_{j\to\infty} \nu_\Omega\cdot D{\mathrm{div}}\,v_j
=\lim_{j\to\infty} \nu_\Omega\cdot \left\{D{\mathrm{div}}\,v_j-\Delta v_j\right\}
\\ \nonumber
&&\qquad 
=\lim_{j\to\infty} \nu_\Omega\cdot \left\{{\mathrm{curl}}\,{\mathrm{curl}}\,v_j \right\}
=-\lim_{j\to\infty} 
{\mathrm{div}}_{\partial\Omega}\,(\nu_\Omega\bar{\wedge}{\mathrm{curl}}\, v_j
)
\,.
\end{eqnarray}
Then the limiting relation in  (\ref{prop:nodediv3}), the continuity of ${\mathrm{curl}}$ from $C^{1,\beta}(\overline{\Omega}, {\mathbb{C}}^3)_\Delta$ to $C^{0,\beta}(\overline{\Omega}, {\mathbb{C}}^3)_\Delta$, the continuity of the restriction from 
$C^{0,\beta}(\overline{\Omega}, {\mathbb{C}}^3)_\Delta$ to $C^{0,\beta}(\partial \Omega, {\mathbb{C}}^3)$, the membership in $C^{0,\beta}(\partial \Omega)$ of the components of $\nu_\Omega$,  the continuity of the pointwise product in 
$C^{0,\beta}(\partial \Omega)$ and the continuity  of the tangential divergence from  
$C^{0,\beta}_t(\partial \Omega, {\mathbb{C}}^3)$ to $V^{-1,\beta}(\partial\Omega)$ (cf.~(\ref{eq:tanhol}))  imply that
\begin{equation}
\frac{\partial}{\partial\nu_\Omega}{\mathrm{div}}\,v^+[S_3,a]=-\lim_{j\to\infty} 
{\mathrm{div}}_{\partial\Omega}\,(\nu_\Omega\bar{\wedge}{\mathrm{curl}}\, v_j)
={\mathrm{div}}_{\partial\Omega}\,(\nu_\Omega\bar{\wedge}{\mathrm{curl}}\, v_\Omega^+[S_3,a])
\end{equation}
and thus the first of the equalities in (\ref{prop:nodediv1}) holds true. We now consider the second one and we introduce the following notation. Let $r\in ]0,+\infty[$ be such that $\overline{\Omega}\subseteq {\mathbb{B}}_3(0,r)$. Let
\[
\stackrel{o}{E}_{\partial\Omega,r}[v]\equiv\left\{
\begin{array}{ll}
 v(x)&\text{if}\ x\in \partial\Omega\,,
 \\
 0&\text{if}\ x\in \partial  {\mathbb{B}}_3(0,r)\,,
\end{array}\right.
\]
for all $v\in C^{1,\alpha}(\partial\Omega)$. 
By definition \cite[Defn.~3.1]{La25} of  outward normal derivative, by applying the first equality in   (\ref{prop:nodediv1}) to the open set ${\mathbb{B}}_3(0,r)\setminus \overline{\Omega}$, and by Definition \ref{defn:tandiv} of tangential divergence, we have
\begin{eqnarray*} 
\lefteqn{
\langle\frac{\partial}{\partial\nu_{\Omega^-}}{\mathrm{div}}\,v_\Omega^-[S_3,a],v\rangle
}
\\ \nonumber
&&\qquad 
=\langle 
\frac{\partial}{\partial\nu_{	{\mathbb{B}}_n(0,r)\setminus \overline{\Omega	}}}
{\mathrm{div}}\,v_\Omega^-[S_3,a],\stackrel{o}{E}_{\partial\Omega,r}[v]\rangle
\\ \nonumber
&&\qquad 
=\langle-{\mathrm{div}}_{\partial({\mathbb{B}}_n(0,r)\setminus \overline{\Omega})}\left(\nu_{{\mathbb{B}}_n(0,r)\setminus \overline{\Omega}}\bar{\wedge}{\mathrm{curl}}\,v_\Omega^-[S_3,a]\right),\stackrel{o}{E}_{\partial\Omega,r}[v]\rangle
\\ \nonumber
&&\qquad 
=\int_{(\partial\Omega)\cup\partial {\mathbb{B}}_n(0,r)}
\left(\nu_{{\mathbb{B}}_n(0,r)\setminus \overline{\Omega}}\bar{\wedge}{\mathrm{curl}}\,v_\Omega^-[S_3,a]\right)
\\ \nonumber
&&\qquad\quad
\cdot
{\mathrm{grad}}_{(\partial\Omega)\cup\partial {\mathbb{B}}_n(0,r)}\stackrel{o}{E}_{\partial\Omega,r}[v]\,d\sigma
\\ \nonumber
&&\qquad 
=\int_{\partial\Omega}
\left(\nu_{\Omega^-}\bar{\wedge}{\mathrm{curl}}\,v_\Omega^-[S_3,a]\right)
\cdot
{\mathrm{grad}}_{\partial\Omega}v\,d\sigma
\\ \nonumber
&&\qquad 
=\langle
-{\mathrm{div}}_{\partial\Omega}\left(\nu_{\Omega^-}\bar{\wedge}{\mathrm{curl}}\,v_\Omega^-[S_3,a]\right)
,v\rangle\qquad\forall v\in C^{1,\alpha}(\partial\Omega)\,,
\end{eqnarray*}
and thus also the second of the equalities in (\ref{prop:nodediv1}) holds true.\hfill  $\Box$ 

\vspace{\baselineskip}

We now prove the following extension of a result of Werner \cite[Thm.~2]{We66} for multiply connected  domains with a connected exterior, later extended by Kress \cite[Satz 4.4]{Kr69} and 
von Wahl \cite[Defn.~I.1.1, p.~22, Hilfsatz I.3.6,  p.~150]{vo89} for multiply connected domains with an exterior that is not necessarily connected.\par

 Such authors 
  have considered domains of class $C^2$. Instead here we consider domains of class 
  $C^{m+1,\alpha}$ for all  $m\in {\mathbb{N}}$. Thus in case $m=0$ we have domains 
  of class $C^{1,\alpha}$, which are more general than domains of class $C^2$ and case $m=0$ requires methods that are different from those which have been exploited by the above authors in case of domains of class $C^2$. Instead, in case $m>0$, our proof is based on case 
    $m=0$ and on classical Schauder regularity results  for layer potentials.
\begin{theorem}\label{thm:tavefio}
 Let $m\in {\mathbb{N}}$, $\alpha\in]0,1[$. 
 Let $\Omega$ be a bounded open   subset of ${\mathbb{R}}^{3}$ of class $C^{m+1,\alpha}$.
 Let 
 \begin{eqnarray}\label{thm:tavefio1}
\lefteqn{
H_{{\mathrm{tan}}}^{m,\alpha}(\overline{\Omega})\equiv\{
u\in C^{m,\alpha}(\overline{\Omega}, {\mathbb{C}}^3):\,
}
\\ \nonumber
&&\qquad
{\mathrm{curl}}\,u=0\ \text{in}\ \Omega,
{\mathrm{div}}\,u=0\ \text{in}\ \Omega, \nu_\Omega\cdot u=0\ \text{on}\ \partial\Omega
\}
\end{eqnarray}
be the  subspace of  $C^{m,\alpha}(\overline{\Omega}, {\mathbb{C}}^3)$ of the harmonic tangential vector fields in $\Omega$. Then $H_{{\mathrm{tan}}}^{m,\alpha}(\overline{\Omega})$ is closed in the Banach space 
$C^{m,\alpha}(\overline{\Omega}, {\mathbb{C}}^3)$ and the map $\tau_{{\mathrm{tan}}}$ from 
$H_{{\mathrm{tan}}}^{m,\alpha}(\overline{\Omega})$ to the null subspace 
\begin{equation}\label{thm:tavefio1a}
{\mathrm{Ker}}\,\left(\frac{1}{2}I+M_\Omega[S_{3},\cdot]\right)_{|C^{m,\alpha}(\partial\Omega, {\mathbb{C}}^3)}
\end{equation}
of $C^{m,\alpha}(\partial\Omega, {\mathbb{C}}^3)$ 
that is delivered by the formula
\begin{equation}\label{thm:tavefio2}
\tau_{{\mathrm{tan}}}[u]\equiv \nu_\Omega\bar{\wedge} u_{|\partial\Omega}\qquad\forall u\in H_{{\mathrm{tan}}}^{m,\alpha}(\overline{\Omega})
\end{equation}
is a linear homeomorphism. In particular, $\nu_\Omega\cdot a=0$ on $\partial\Omega$ for all elements $a$ of the null space in (\ref{thm:tavefio1a}). Moreover, 
\begin{equation}\label{thm:tavefio2b}
\tau_{{\mathrm{tan}}}^{(-1)}[a]={\mathrm{curl}}\,v_\Omega^+[S_3,a]\qquad\forall
a\in {\mathrm{Ker}}\,\left(\frac{1}{2}I+M_\Omega[S_{3},\cdot]\right)_{|C^{m,\alpha}(\partial\Omega, {\mathbb{C}}^3)}\,.
\end{equation}
\end{theorem}
{\bf Proof.} Since the curl and the  divergence  are continuous from $C^{m,\alpha}(\overline{\Omega}, {\mathbb{C}}^3)$ to  ${\mathcal{D}}'(\Omega, {\mathbb{C}}^3)$ and to ${\mathcal{D}}'(\Omega)$, respectively,  
the restriction map is linear and continuous from $C^{m,\alpha}(\overline{\Omega})$ to $C^{m,\alpha}(\partial\Omega)$, the components of $\nu_\Omega$ are of class  $C^{m,\alpha}(\partial\Omega)$ and  the pointwise product is bilinear and continuous in $C^{m,\alpha}(\partial\Omega)$, then 
the space $H_{{\mathrm{tan}}}^{m,\alpha}(\overline{\Omega})$ is closed in $C^{m,\alpha}(\overline{\Omega}, {\mathbb{C}}^3)$. Next, we note that the definition (\ref{defn:tbiosav1}) of $M_\Omega[S_{3},\cdot]$ implies that  $\nu_\Omega\cdot a=0$ on $\partial\Omega$ for all elements $a$ of the null space in (\ref{thm:tavefio1a}).
Next, we plan to prove the statement for case $m=0$. Since the restriction map is linear and continuous from $C^{0,\alpha}(\overline{\Omega})$ to $C^{0,\alpha}(\partial\Omega)$, the components of $\nu_\Omega$ are of class  $C^{0,\alpha}(\partial\Omega)$ and  the pointwise product is bilinear and continuous in $C^{0,\alpha}(\partial\Omega)$, the map $\tau_{{\mathrm{tan}}}$ is linear and continuous from $H^{0,\alpha}_{{\mathrm{tan}}}(\overline{\Omega})$ to $C^{0,\alpha}(\partial\Omega, {\mathbb{C}}^3)$. 

If $u\in H^{0,\alpha}_{{\mathrm{tan}}}(\overline{\Omega})$, then the Fundamental Theorem \ref{thm:cudirepl} of vector calculus with $\lambda=0$ implies that
\[
u={\mathrm{curl}}\,v_\Omega^+[S_3,\nu_\Omega\bar{\wedge} u_{|\partial\Omega}]\qquad\text{in} \ \Omega\,.
\]
Then a classical regularity result on the single layer potential (cf.~\textit{e.g.}, \cite[Thm.~7.1]{DoLa17}) implies that ${\mathrm{curl}}\,v_\Omega^+[S_3,\nu_\Omega\bar{\wedge} u_{|\partial\Omega}]$ has a continuous extension to $\overline{\Omega}$ and that accordingly  
$u={\mathrm{curl}}\,v_\Omega^+[S_3,\nu_\Omega\bar{\wedge} u_{|\partial\Omega}]$ in the whole of $\overline{\Omega}$. Then the jump formula of Theorem \ref{thm:biosavprop0a} (ii) implies that
\[
\nu_\Omega\bar{\wedge} u_{|\partial\Omega}=\frac{1}{2}\nu_\Omega\bar{\wedge} u_{|\partial\Omega}-M_\Omega[S_{3},\nu_\Omega\bar{\wedge} u_{|\partial\Omega}]
\qquad\text{on}\ \partial\Omega\,,
\]
and accordingly $\tau_{{\mathrm{tan}}}[u]=\nu_\Omega\bar{\wedge} u_{|\partial\Omega}$ belongs to the null space in (\ref{thm:tavefio1a}).

We now prove that $\tau_{{\mathrm{tan}}}$ is injective. If $u\in H_{{\mathrm{tan}}}^{0,\alpha}(\overline{\Omega})$ and $\tau_{{\mathrm{tan}}}[u]=0$, then the Fundamental Theorem  of vector calculus (cf.~(\ref{thm:cudirepl1a}) with $\lambda=0$) implies that $u=0$ and thus $\tau_{{\mathrm{tan}}}$ is injective. 

We now prove that $\tau_{{\mathrm{tan}}}$ is surjective. Thus we assume that 
\[
a\in {\mathrm{Ker}}\,\left(\frac{1}{2}I+M_\Omega[S_{3},\cdot]\right)_{|C^{0,\alpha}(\partial\Omega, {\mathbb{C}}^3)}\]
 and we show that there exists $u\in H_{{\mathrm{tan}}}^{0,\alpha}(\overline{\Omega})$ such that 
$a= \tau_{{\mathrm{tan}}}[u]$. To do so, we note that if $u$ does exist, then the the Fundamental Theorem  of vector calculus (cf.~(\ref{thm:cudirepl1a})  with $\lambda=0$)   implies that
\begin{equation}\label{thm:tavefio3}
u={\mathrm{curl}}\,v_\Omega^+[S_3,a]\,.
\end{equation}
Thus we now turn to show that $u\equiv {\mathrm{curl}}\,v_\Omega^+[S_3,a]$ belongs to $H_{{\mathrm{tan}}}^{0,\alpha}(\overline{\Omega})$ and satisfies the 
equality $a= \tau_{{\mathrm{tan}}}[{\mathrm{curl}}\,v_\Omega^+[S_3,a]]$. 

Since $a\in C^{0,\alpha}(\partial\Omega,{\mathbb{C}}^3)$, then Theorem \ref{thm:biosavprop0a} (i) implies that
\[
{\mathrm{curl}}\,v_\Omega^+[S_3,a]\in C^{0,\alpha}(\overline{\Omega},{\mathbb{C}}^3)\,,
\qquad {\mathrm{curl}}\,v_\Omega^-[S_3,a]\in C^{0,\alpha}_{ {\mathrm{loc}} }(\overline{\Omega^-},{\mathbb{C}}^3)
\,.
\]
Since ${\mathrm{div}}\,{\mathrm{curl}}\,=0$, we have
\[
{\mathrm{div}}\,u=0 \quad\text{in}\ \Omega\,.
\]
Next, we turn to show that ${\mathrm{curl}}\,u=0$ in $\Omega$.
To do so, we first 
prove that
\begin{equation}\label{thm:tavefio4}
 {\mathrm{div}}\,v_\Omega^+[S_3,a]=0 \quad\text{in}\ \Omega \,.
\end{equation}
Since $a\in {\mathrm{Ker}}\,\left(\frac{1}{2}I+M_\Omega[S_{3},\cdot]\right)_{|C^{0,\alpha}(\partial\Omega, {\mathbb{C}}^3)}$, then $a$ is tangential and the jump formula of Theorem \ref{thm:biosavprop0a} (ii) implies that
\begin{equation}\label{thm:tavefio6}
\nu_{\Omega^-}\bar{\wedge} {\mathrm{curl}}\,v_\Omega^-[S_3,a]=0\qquad\text{on}\ \partial\Omega\,.
\end{equation}
Then the second equality in (\ref{prop:nodediv1}) implies that
\[
\frac{\partial}{\partial \nu_{\Omega^-}}{\mathrm{div}}\,v_\Omega^-[S_3,a]=0\qquad\text{on}\ \partial\Omega
=\partial(\Omega^-)\,.
\]
Since ${\mathrm{div}}\,v_\Omega^-[S_3,a]$ belongs to $C^{0,\alpha}_{{\mathrm{loc}} }(\overline{\Omega^-},{\mathbb{C}})$ and
\[
\sup_{x\in {\mathbb{R}}^3\setminus {\mathbb{B}}_3(0,r)}|x|^2|{\mathrm{div}}\,v_\Omega^-[S_3,a](x)|<+\infty\,,
\]
the uniqueness Theorem for  locally H\"{o}lder continuous solutions of the exterior Neumann problem for the Laplace operator in $
\Omega^-$ of \cite[Thm.~8.5]{La24b} implies that ${\mathrm{div}}\,v_\Omega^-[S_3,a]$ is constant on the connected components of $\Omega^-$ and equals $0$ on the unbounded connected component $(\Omega^-)_0$ of $\Omega^-$.

By   formula (\ref{prop:tgdivslh2}) for the divergence of a single layer potential and by the tangentiality of $a$, we have
\begin{equation}\label{thm:tavefio7}
{\mathrm{div}}\,v_\Omega [S_3,a](x)=v_\Omega [S_3,{\mathrm{div}}_{\partial\Omega}a](x)\qquad\forall x\in {\mathbb{R}}^3\setminus\partial\Omega\,.
\end{equation}
and accordingly, $v_\Omega^-[S_3,{\mathrm{div}}_{\partial\Omega}a]$ is constant on the connected components of $\Omega^-$ and equals $0$ on the unbounded connected component $(\Omega^-)_0$ of $\Omega^-$. Since
${\mathrm{div}}_{\partial\Omega}a\in V^{-1,\alpha}(\partial\Omega)$, then \cite[Thms.~5.3, 6.3]{La25a} implies that
\begin{eqnarray*}
v_\Omega[S_3,{\mathrm{div}}_{\partial\Omega}a]\in C^0({\mathbb{R}}^3)\,,
\quad
v^+_\Omega[S_3,{\mathrm{div}}_{\partial\Omega}a]\in C^{0,\alpha}(\overline{\Omega})
\end{eqnarray*}
and that $v^+_\Omega[S_3,{\mathrm{div}}_{\partial\Omega}a]$ is harmonic in $\Omega$. Since
\[
v^+_\Omega[S_3,{\mathrm{div}}_{\partial\Omega}a]_{|\partial\Omega}=v^-_\Omega[S_3,{\mathrm{div}}_{\partial\Omega}a]_{|\partial\Omega}
\]
is constant on $\partial(\Omega^-)_j$ for all $j\in\{0,\dots,\varkappa^-\}$, then $v^+_\Omega[S_3,{\mathrm{div}}_{\partial\Omega}a]_{|\partial\Omega}$ is of class $C^{1,\alpha}(\partial\Omega)$. Then the existence and uniqueness of the  solution in $C^{1,\alpha}(\overline{\Omega})$ of the Dirichlet problem for harmonic functions in $\Omega$ implies that 
$v^+_\Omega[S_3,{\mathrm{div}}_{\partial\Omega}a]$ belongs to $C^{1,\alpha}(\overline{\Omega})$ (cf.~\textit{e.g.}, \cite[Thm.~6.27]{DaLaMu21}). Next we note that
equality (\ref{thm:tavefio6}),  condition $\nu_{\Omega}\cdot a=0$ on $\partial\Omega$ and the jump formula for ${\mathrm{curl}}\,v[S_3,a]$ of Theorem \ref{thm:biosavprop0a} (ii)  imply that
\begin{equation}\label{thm:tavefio8}
a=\nu_{\Omega^-}\bar{\wedge} {\mathrm{curl}}\,v_\Omega^-[S_3,a]+\nu_{\Omega}\bar{\wedge} {\mathrm{curl}}\,v_\Omega^+[S_3,a]
= \nu_{\Omega}\bar{\wedge}{\mathrm{curl}}\,v_\Omega^+[S_3,a]\quad\text{on}\ \partial\Omega\,.
\end{equation}
Then the first equality in (\ref{prop:nodediv1}) and equality (\ref{thm:tavefio7}) imply that
\begin{eqnarray}\label{thm:tavefio9}
\lefteqn{
{\mathrm{div}}_{\partial\Omega} a=
{\mathrm{div}}_{\partial\Omega}\left(\nu_\Omega\bar{\wedge}{\mathrm{curl}}\,v_\Omega^+[S_3,a]\right)
}
\\ \nonumber
&&\qquad=-
\frac{\partial}{\partial\nu_\Omega}{\mathrm{div}}\,v_\Omega^+[S_3,a]
=-\frac{\partial}{\partial\nu_\Omega}v_\Omega^+ [S_3,{\mathrm{div}}_{\partial\Omega}a]
\qquad\text{on}\ \partial\Omega
 \,,
\end{eqnarray}
and accordingly the membership of $v_\Omega^+[S_3,{\mathrm{div}}_{\partial\Omega}a]$ in $C^{1,\alpha}(\overline{\Omega})$ implies that ${\mathrm{div}}_{\partial\Omega} a\in C^{0,\alpha}(\partial\Omega)$. Since 
$v_\Omega^+[S_3,{\mathrm{div}}_{\partial\Omega}a]_{|\partial\Omega}$ is constant on $\partial(\Omega^-)_j$ for all $j\in\{0,\dots,\varkappa^-\}$, then the classical first Green Identity (cf.~\textit{e.g.}, \cite[Thm.~4.2]{DaLaMu21}) and equality (\ref{thm:tavefio9}) imply that
\begin{eqnarray*} 
\lefteqn{
\int_\Omega|Dv^+_\Omega[S_3,{\mathrm{div}}_{\partial\Omega}a]|^2\,dx=
\int_{\partial\Omega}v^+_\Omega[S_3,{\mathrm{div}}_{\partial\Omega}a]_{|\partial\Omega}\frac{\partial}{\partial\nu_\Omega}
v^+_\Omega[S_3,{\mathrm{div}}_{\partial\Omega}a]\,d\sigma
}
\\ \nonumber
&&\qquad\qquad\qquad 
=-\sum_{j=0}^{\varkappa^-}\int_{\partial(\Omega^-)_j}v^+_\Omega[S_3,{\mathrm{div}}_{\partial\Omega}a]_{|\partial(\Omega^-)_j}{\mathrm{div}}_{\partial\Omega}a\,d\sigma
\\ \nonumber
&&\qquad\qquad\qquad 
=-\sum_{j=0}^{\varkappa^-}
v^+_\Omega[S_3,{\mathrm{div}}_{\partial\Omega}a]_{|\partial(\Omega^-)_j}
\int_{\partial(\Omega^-)_j}{\mathrm{div}}_{\partial\Omega}a\,d\sigma
\\ \nonumber
&&\qquad\qquad\qquad
=-\sum_{j=0}^{\varkappa^-}
v^+_\Omega[S_3,{\mathrm{div}}_{\partial\Omega}a]_{|\partial(\Omega^-)_j}
\langle {\mathrm{div}}_{\partial\Omega}a, \chi_{\partial(\Omega^-)_j}\rangle
\\ \nonumber
&&\qquad\qquad\qquad 
=\sum_{j=0}^{\varkappa^-}
v^+_\Omega[S_3,{\mathrm{div}}_{\partial\Omega}a]_{|\partial(\Omega^-)_j}
\langle  a, {\mathrm{grad}}_{\partial\Omega}\chi_{\partial(\Omega^-)_j}\rangle=0\,.
\end{eqnarray*}
For the definition of $\varkappa^-$, see right after (\ref{eq:exto}). 
Hence, equality (\ref{thm:tavefio7}) implies that $v^+_\Omega[S_3,{\mathrm{div}}_{\partial\Omega}a]={\mathrm{div}}\,v_\Omega^+[S_3,a]$ is constant  in the connected compoinents of $\Omega$ and formula (\ref{thm:tavefio9}) implies that
\[
{\mathrm{div}}_{\partial\Omega}a=0\qquad\text{on}\ \partial\Omega.
\]
Hence,  equality (\ref{thm:tavefio4}) holds true. Then   the known identity
\[
{\mathrm{curl}}\,{\mathrm{curl}}=D{\mathrm{div}}-\Delta
\]
  implies that
\[
{\mathrm{curl}}\,{\mathrm{curl}}\,v_\Omega^+[S_3,a]=D{\mathrm{div}}\,v_\Omega^+[S_3,a]-\Delta v_\Omega^+[S_3,a]=
D{\mathrm{div}}\,v_\Omega^+[S_3,a]=0\,,
\]
\textit{i.e.}, $u={\mathrm{curl}}\,v_\Omega^+[S_3,a]$ satisfies also equation ${\mathrm{curl}}\,u=0$. Next, we turn to show that 
\begin{equation}\label{thm:tavefio10}
u\cdot\nu_\Omega=0\qquad\text{on}\ \partial\Omega\,.
\end{equation}
Since both the divergence and the curl of $u$ vanish in $\Omega$, then 
the Fundamental Theorem of vector calculus  and equality (\ref{thm:tavefio8}) imply that
\begin{eqnarray*} 
\lefteqn{
{\mathrm{curl}}\,v_\Omega^+[S_3,a](x)
}
\\ \nonumber
&&\qquad 
={\mathrm{curl}}\,v_\Omega^+[S_3,\nu_{\Omega}\bar{\wedge}{\mathrm{curl}}\,v_\Omega^+[S_3,a]](x)
\\ \nonumber
&&\qquad\quad- 
Dv_\Omega^+[S_3,\nu_\Omega\cdot{\mathrm{curl}}\,v_\Omega^+[S_3,a]](x)
\\ \nonumber
&&\qquad 
={\mathrm{curl}}\,v_\Omega^+[S_3,a](x)-
Dv_\Omega^+[S_3,\nu_\Omega\cdot{\mathrm{curl}}\,v_\Omega^+[S_3,a]](x)
\qquad\forall x\in\Omega\,,
\end{eqnarray*}
(cf.~(\ref{thm:cudirepl1a})  with $\lambda=0$,  $E=u$). Hence, we have
\[
Dv_\Omega^+[S_3,\nu_\Omega\cdot{\mathrm{curl}}\,v_\Omega^+[S_3,a]](x)=0
\qquad\forall x\in\Omega
\]
and $v_\Omega^+[S_3,\nu_\Omega\cdot{\mathrm{curl}}\,v_\Omega^+[S_3,a]]$ is constant on the connected components of $\Omega$. Then we have
\[
\frac{\partial}{\partial\nu_\Omega}v_\Omega^+[S_3,\nu_\Omega\cdot{\mathrm{curl}}\,v_\Omega^+[S_3,a]]=0\quad\text{on}\ \partial\Omega\,,
\]
and accordingly the jump formulas for the  normal derivative of the single layer potential imply that
\begin{equation}\label{thm:tavefio11}
\nu_\Omega\cdot{\mathrm{curl}}\,v_\Omega^+[S_3,a]\in {\mathrm{Ker}}\,\left(
-\frac{1}{2}I+W_\Omega^t[S_3,\cdot]
\right)_{|C^{0,\alpha}(\partial\Omega)}\,,
\end{equation}
where $W_\Omega^t[S_3,\cdot]$  is the transpose of the double layer potential
$W_\Omega[S_3,\cdot]$   with respect to the duality pair of (\ref{thm:dlaybdry1}). 
 On the other hand the Divergence Theorem implies that
\[
\int_{\partial\Omega_j}\nu_\Omega\cdot{\mathrm{curl}}\,v_\Omega^+[S_3,a]\,d\sigma=
\int_{\Omega_j}{\mathrm{div}}\,{\mathrm{curl}}\,v_\Omega^+[S_3,a]\,dx=0
\]
for all $j\in\{1,\dots,\varkappa^+\}$  and thus a classical result  
 implies that (\ref{thm:tavefio10}) holds true (cf. \cite[Thm.~6.25]{DaLaMu21}). For the definition of $\varkappa^+$, see right after (\ref{eq:exto}). Hence, we have proved that $u={\mathrm{curl}}\,v_\Omega^+[S_3,a]$ belongs to $H_{{\mathrm{tan}}}^{0,\alpha}(\overline{\Omega})$. Since $a$ belongs to the null space ${\mathrm{Ker}}\,\left(\frac{1}{2}I+M_\Omega[S_{3},\cdot]\right)_{|C^{0,\alpha}(\partial\Omega, {\mathbb{C}}^3)}$, 
 condition $\nu_{\Omega}\cdot a=0$ on $\partial\Omega$,  
 the jump formula of Proposition \ref{thm:biosavprop0a} (ii) and Definition \ref{defn:tbiosav1} of $M_\Omega[S_{3},\cdot]$ imply that
\begin{eqnarray*} 
\lefteqn{
\tau_{{\mathrm{tan}}}[{\mathrm{curl}}\,v_\Omega^+[S_3,a]]
}
\\ \nonumber
&& 
=
\nu_\Omega\bar{\wedge}{\mathrm{curl}}\,v_\Omega^+[S_3,a]
=\frac{1}{2}a-M_\Omega[S_{3},a]=a-\left(
\frac{1}{2}a+M_\Omega[S_{3},a]
\right)=a\,.
\end{eqnarray*}
Hence, $\tau_{{\mathrm{tan}}}$ is a linear and continuous bijection from the closed subspace $H_{{\mathrm{tan}}}^{0,\alpha}(\overline{\Omega})$ of the Banach space  $C^{0,\alpha}(\overline{\Omega}, {\mathbb{C}}^3)$ onto the closed subspace 
\[
{\mathrm{Ker}}\,\left(\frac{1}{2}I+M_\Omega[S_{3},\cdot]\right)_{|C^{0,\alpha}(\partial\Omega, {\mathbb{C}}^3)}
\]
 of the Banach space $C^{0,\alpha}_t(\partial\Omega, {\mathbb{C}}^3)$ and formula
 (\ref{thm:tavefio2b}) holds true. Then 
  the Open Mapping Theorem implies that $\tau_{{\mathrm{tan}}}$ is a homeomorphism.
 Hence, the proof in case $m=0$ is complete.\par
 
    Now let $m>0$. Since the restriction map is linear and continuous from $C^{m,\alpha}(\overline{\Omega})$ to $C^{m,\alpha}(\partial\Omega)$, the components of $\nu_\Omega$ are of class  $C^{m,\alpha}(\partial\Omega)$  and  the pointwise product is bilinear and continuous in $C^{m,\alpha}(\partial\Omega)$, the map $\tau_{{\mathrm{tan}}}$ maps $H_{{\mathrm{tan}}}^{m,\alpha}(\overline{\Omega})$ to $C^{m,\alpha}(\partial\Omega, {\mathbb{C}}^3)$ and  is linear and continuous.   By case $m=0$, $\tau_{{\mathrm{tan}}}$  maps $H_{{\mathrm{tan}}}^{m,\alpha}(\overline{\Omega})$
      into $ {\mathrm{Ker}}\,\left(\frac{1}{2}I+M_\Omega[S_{3},\cdot]\right)_{|C^{0,\alpha}(\partial\Omega, {\mathbb{C}}^3)}$ and 
     is injective. Hence, $\tau_{{\mathrm{tan}}}$  is linear, continuous and injective from $H_{{\mathrm{tan}}}^{m,\alpha}(\overline{\Omega})$ into $ {\mathrm{Ker}}\,\left(\frac{1}{2}I+M_\Omega[S_{3},\cdot]\right)_{|C^{m,\alpha}(\partial\Omega, {\mathbb{C}}^3)}$.
   On the other hand if 
   \[
   a\in {\mathrm{Ker}}\,\left(\frac{1}{2}I+M_\Omega[S_{3},\cdot]\right)_{|C^{m,\alpha}(\partial\Omega, {\mathbb{C}}^3)}\,,
   \]
    then a classical Schauder regularity result  on the single layer potential 
 implies that ${\mathrm{curl}}\,v_\Omega^+[S_3,a]\in C^{m,\alpha}(\overline{\Omega},{\mathbb{C}}^3)$ (cf.~\textit{e.g.}, \cite[Thm.~7.1]{DoLa17}) and case $m=0$ implies that 
 ${\mathrm{curl}}\,v_\Omega^+[S_3,a]\in H_{{\mathrm{tan}}}^{0,\alpha}(\overline{\Omega})$ and that $\tau_{{\mathrm{tan}}} [{\mathrm{curl}}\,v_\Omega^+[S_3,a]]=a$. Hence, 
 ${\mathrm{curl}}\,v_\Omega^+[S_3,a]\in H_{{\mathrm{tan}}}^{m,\alpha}(\overline{\Omega})$ and  $\tau_{{\mathrm{tan}}}$ is surjective also in case $m>0$. Then as above we conclude that  $\tau_{{\mathrm{tan}}}$ is a linear homeomorphism also in case $m>0$.\hfill  $\Box$ 

\vspace{\baselineskip}

Similarly, we can prove the following statement for the exterior of $\Omega$ that extends the corresponding statements of  Kress \cite[Satz 4.4]{Kr69} and von Wahl \cite[Defn.~I.1.1, p.~22, Hilfsatz I.3.6,  p.~150]{vo89}, who have considered domains of class $C^2$.
\begin{theorem}\label{thm:etavefio}
  Let $m\in {\mathbb{N}}$, $\alpha\in]0,1[$. 
 Let $\Omega$ be a bounded open   subset of ${\mathbb{R}}^{3}$ of class $C^{m+1,\alpha}$.
 Let 
 \begin{eqnarray}\label{thm:etavefio1}
\lefteqn{
H_{{\mathrm{tan}}}^{m,\alpha}(\overline{\Omega^-})\equiv\{
u\in C^{m,\alpha}_b(\overline{\Omega^-}, {\mathbb{C}}^3):\, \sup_{y\in\Omega^-}|y|^2|u(y)|<+\infty\,,
}
\\ \nonumber
&&\qquad
{\mathrm{curl}}\,u=0\ \text{in}\ \Omega^-,
{\mathrm{div}}\,u=0\ \text{in}\ \Omega^-, \nu_{\Omega^-}\cdot u=0\ \text{on}\ \partial\Omega
\}
\end{eqnarray}
be the subspace of  $C^{m,\alpha}_b(\overline{\Omega^-}, {\mathbb{C}}^3)$ of the harmonic  tangential vector fields in $\Omega^-$ that are harmonic at infinity. Then
$H_{{\mathrm{tan}}}^{m,\alpha}(\overline{\Omega^-})$ is closed in the Banach space $C^{m,\alpha}_b(\overline{\Omega^-}, {\mathbb{C}}^3)$ and  the map $\tau_{{\mathrm{tan}}}^-$ from 
$H_{{\mathrm{tan}}}^{m,\alpha}(\overline{\Omega^-})$ to the null subspace 
\begin{equation}\label{thm:etavefio1a}
{\mathrm{Ker}}\,\left(-\frac{1}{2}I+M_\Omega[S_{3},\cdot]\right)_{|C^{m,\alpha}(\partial\Omega, {\mathbb{C}}^3)}
\end{equation}
of $C^{m,\alpha}(\partial\Omega, {\mathbb{C}}^3)$ 
 that is delivered by the formula
\begin{equation}\label{thm:etavefio2}
\tau_{{\mathrm{tan}}}^-[u]\equiv \nu_{\Omega^-}\bar{\wedge} u_{|\partial\Omega}\qquad\forall u\in H_{{\mathrm{tan}}}^{m,\alpha}(\overline{\Omega^-})
\end{equation}
is a linear homeomorphism. In particular, $\nu_\Omega\cdot a=0$ on $\partial\Omega$ for all elements $a$ of the null space in (\ref{thm:etavefio1a}). Moreover, 
\begin{equation}\label{thm:etavefio2b}
(\tau_{{\mathrm{tan}}}^-)^{(-1)}[a]={\mathrm{curl}}\,v_\Omega^-[S_3,a]\quad\forall
a\in {\mathrm{Ker}}\,\left(-\frac{1}{2}I+M_\Omega[S_{3},\cdot]\right)_{|C^{m,\alpha}(\partial\Omega, {\mathbb{C}}^3)}\,.
\end{equation}
\end{theorem}
{\bf Proof.}  We first prove that $H_{{\mathrm{tan}}}^{m,\alpha}(\overline{\Omega^-})$ is closed in $C^{m,\alpha}_b(\overline{\Omega^-}, {\mathbb{C}}^3)$. Let $\{u_j\}_{j\in {\mathbb{N}} }$ be a sequence in $H_{{\mathrm{tan}}}^{m,\alpha}(\overline{\Omega^-})$ that converges to an element $u$ in $C^{m,\alpha}_b(\overline{\Omega^-}, {\mathbb{C}}^3)$. Since the components of $u_j$ are harmonic  in $\Omega^-$ and harmonic at infinity, then also the components of  the limit $u$  are harmonic  in $\Omega^-$ and harmonic at infinity (cf.~\textit{e.g.}, 
\cite[Thm.~4.11]{La24b}).   Since the curl and the  divergence  are continuous from the space $C^{m,\alpha}_b(\overline{\Omega^-}, {\mathbb{C}}^3)$ to  ${\mathcal{D}}'(\Omega^-, {\mathbb{C}}^3)$ and to ${\mathcal{D}}'(\Omega^-)$, respectively,  
the restriction map is linear and continuous from $C^{m,\alpha}_b(\overline{\Omega^-})$ to $C^{m,\alpha}(\partial\Omega)$, the components of $\nu_\Omega$ are of class  $C^{m,\alpha}(\partial\Omega)$ and  the pointwise product is bilinear and continuous in $C^{m,\alpha}(\partial\Omega)$, the limit $u$ is harmonic in $\Omega^-$ in the sense of Definition \ref{defn:havefi}  and has zero normal component on the boundary. By Remark \ref{rem:eqdechavefi}, $u$ satisfies also the decay condition in (\ref{thm:etavefio1}). Thus we have proved that  $u$ belongs to 
$H_{{\mathrm{tan}}}^{m,\alpha}(\overline{\Omega^-})$. Hence, $H_{{\mathrm{tan}}}^{m,\alpha}(\overline{\Omega^-})$  is closed in $C^{m,\alpha}_b(\overline{\Omega^-}, {\mathbb{C}}^3)$. 
Next, we note that the definition (\ref{defn:tbiosav1}) of $M_\Omega[S_{3},\cdot]$ implies that  $\nu_\Omega\cdot a=0$ on $\partial\Omega$ for all elements $a$ of the null space in (\ref{thm:etavefio1a}). Next, we plan to prove the statement for case $m=0$.  Since the restriction map is linear and continuous from $C^{0,\alpha}_b(\overline{\Omega^-})$ to $C^{0,\alpha}(\partial\Omega)$, the components of $\nu_\Omega$ are of class  $C^{0,\alpha}(\partial\Omega)$  and  the pointwise product is bilinear and continuous in $C^{0,\alpha}(\partial\Omega)$, the map $\tau_{{\mathrm{tan}}}^-$ is linear and continuous from $H_{{\mathrm{tan}}}^{0,\alpha}(\overline{\Omega^-})$ to $C^{0,\alpha}(\partial\Omega, {\mathbb{C}}^3)$. 

If $u\in H_{{\mathrm{tan}}}^{0,\alpha}(\overline{\Omega^-})$, then the Fundamental Theorem \ref{thm:fuveceh} of vector calculus in exterior domains   implies that
\[
u={\mathrm{curl}}\,v_\Omega^-[S_3,\nu_{\Omega^-}\bar{\wedge} u_{|\partial\Omega}]\qquad\text{in} \ \Omega^-\,.
\]
Then a classical regularity result on the single layer potential (cf.~\textit{e.g.}, \cite[Thm.~7.1]{DoLa17}) implies that ${\mathrm{curl}}\,v_\Omega^-[S_3,\nu_\Omega\bar{\wedge} u_{|\partial\Omega}]$ has a continuous extension to $\overline{\Omega^-}$ and that accordingly  
$u={\mathrm{curl}}\,v_\Omega^-[S_3,\nu_\Omega\bar{\wedge} u_{|\partial\Omega}]$ in the whole of $\overline{\Omega^-}$. Then the jump formula of Theorem \ref{thm:biosavprop0a} (ii) implies that
\[
\nu_{\Omega^-}\bar{\wedge} u_{|\partial\Omega}=\frac{1}{2}\nu_{\Omega^-}\bar{\wedge} u_{|\partial\Omega}+M_\Omega[S_{3},\nu_{\Omega^-}\bar{\wedge} u_{|\partial\Omega}]
\qquad\text{on}\ \partial\Omega\,,
\]
and accordingly $\tau_{{\mathrm{tan}}}[u]=\nu_{\Omega^-}\bar{\wedge} u_{|\partial\Omega}$ belongs to the null space in (\ref{thm:etavefio1a}).

We now prove that $\tau_{{\mathrm{tan}}}^-$ is injective. If $u^-\in H_{{\mathrm{tan}}}^{0,\alpha}(\overline{\Omega^-})$ and $\tau_{{\mathrm{tan}}}^-[u^-]=0$, then the Fundamental Theorem  of vector calculus in exterior domains
(cf.~(\ref{thm:fuveceh})) implies that $u^-=0$ and thus $\tau_{{\mathrm{tan}}}^-$ is injective. 

We now prove that $\tau_{{\mathrm{tan}}}^-$ is surjective. Thus we assume that 
\[
a\in {\mathrm{Ker}}\,\left(-\frac{1}{2}I+M_\Omega[S_{3},\cdot]\right)_{|C^{0,\alpha}(\partial\Omega, {\mathbb{C}}^3)}
\]
 and we show that there exists $u^-\in H_{{\mathrm{tan}}}^{0,\alpha}(\overline{\Omega^-})$ such that 
$a= \tau_{{\mathrm{tan}}}^-[u^-]$. To do so, we note that if $u^-$ does exist, then the the Fundamental Theorem  \ref{thm:fuveceh} of vector calculus in exterior domains   implies that
\begin{equation}\label{thm:etavefio3}
u^-={\mathrm{curl}}\,v_\Omega^-[S_3,a]\,.
\end{equation}
Thus we now turn to show that $u^-\equiv {\mathrm{curl}}\,v_\Omega^-[S_3,a]$ belongs to $H_{{\mathrm{tan}}}^{0,\alpha}(\overline{\Omega^-})$ and satisfies the 
equality $a= \tau_{{\mathrm{tan}}}^-[{\mathrm{curl}}\,v_\Omega^-[S_3,a]]$.
Since $a\in C^{0,\alpha}(\partial\Omega,{\mathbb{C}}^3)$, then  Theorem \ref{thm:biosavprop0a} (i) 
and \cite[Thm.~3.20 (ii)]{La24b}
imply that
\[
{\mathrm{curl}}\,v_\Omega^+[S_3,a]\in C^{0,\alpha}(\overline{\Omega},{\mathbb{C}}^3)\,,
\qquad {\mathrm{curl}}\,v_\Omega^-[S_3,a]\in C^{0,\alpha}_b(\overline{\Omega^-},{\mathbb{C}}^3)
\,.
\]
Since ${\mathrm{div}}\,{\mathrm{curl}}\,=0$, we have
\[
{\mathrm{div}}\,u^-=0 \quad\text{in}\ \Omega^-\,.
\]
Next, we turn to show that ${\mathrm{curl}}\,u^-=0$ in $\Omega^-$.
To do so, we first 
prove that
\begin{equation}\label{thm:etavefio4}
 {\mathrm{div}}\,v_\Omega^-[S_3,a]=0 \quad\text{in}\ \Omega^-\,.
\end{equation}
Since $a\in {\mathrm{Ker}}\,\left(-\frac{1}{2}I+M_\Omega[S_{3},\cdot]\right)_{|C^{0,\alpha}(\partial\Omega, {\mathbb{C}}^3)}$, then the jump formula of Theorem \ref{thm:biosavprop0a} (ii) implies that
\begin{equation}\label{thm:etavefio6}
\nu_{\Omega}\bar{\wedge} {\mathrm{curl}}\,v_\Omega^+[S_3,a]=0\qquad\text{on}\ \partial\Omega\,.
\end{equation}
Then the first equality in (\ref{prop:nodediv1}) implies that
\[
\frac{\partial}{\partial \nu_{\Omega}}{\mathrm{div}}\,v_\Omega^+[S_3,a]=0\qquad\text{on}\ \partial\Omega
=\partial(\Omega^-)\,.
\]
Since ${\mathrm{div}}\,v_\Omega^+[S_3,a]$ belongs to $C^{0,\alpha}(\overline{\Omega},{\mathbb{C}})$, the uniqueness Theorem for   H\"{o}lder continuous solutions of the interior Neumann problem for the Laplace operator in $
\Omega$ of \cite[Thm.~7.4]{La24b} implies that ${\mathrm{div}}\,v_\Omega^+[S_3,a]$ is constant on the connected components of $\Omega$.

By   formula (\ref{prop:tgdivslh2}) for the divergence of a single layer potential and by the tangentiality of $a$, we have
\begin{equation}\label{thm:etavefio7}
{\mathrm{div}}\,v_\Omega[S_3,a](x)=v_\Omega[S_3,{\mathrm{div}}_{\partial\Omega}a](x)\qquad\forall x\in {\mathbb{R}}^3\setminus\partial\Omega\,.
\end{equation}
and accordingly, $v_\Omega^+[S_3,{\mathrm{div}}_{\partial\Omega}a]$ is constant on the connected components of $\Omega$. Since
${\mathrm{div}}_{\partial\Omega}a\in V^{-1,\alpha}(\partial\Omega)$, then \cite[Thms.~5.3, 6.3]{La25a} implies that
\begin{eqnarray*}
v_\Omega[S_3,{\mathrm{div}}_{\partial\Omega}a]\in C^0({\mathbb{R}}^3)\,,
\quad
v^-_\Omega[S_3,{\mathrm{div}}_{\partial\Omega}a]\in 
C^{0,\alpha}_{{\mathrm{loc}}}(\overline{\Omega^-})
\end{eqnarray*}
and that $v^-_\Omega[S_3,{\mathrm{div}}_{\partial\Omega}a]$ is harmonic in $\Omega^-$ and harmonic at infinity. More precisely, 
\[
\sup_{x\in {\mathbb{R}}^3\setminus {\mathbb{B}}_3(0,r)}|x|^2| v_\Omega^-[S_3,{\mathrm{div}}_{\partial\Omega}a](x)|<+\infty\,,
\]
Since
\[
v^+_\Omega[S_3,{\mathrm{div}}_{\partial\Omega}a]_{|\partial\Omega}=v^-_\Omega[S_3,{\mathrm{div}}_{\partial\Omega}a]_{|\partial\Omega}
\]
is constant on $\partial\Omega_j$ for all $j\in\{1,\dots,\varkappa^+\}$, then $v^-_\Omega[S_3,{\mathrm{div}}_{\partial\Omega}a]_{|\partial\Omega}$ is of class $C^{1,\alpha}(\partial\Omega)$.  Then the existence and uniqueness of the  solution in $C^{1,\alpha}_{{\mathrm{loc}} }(\overline{\Omega^-})$ of the Dirichlet problem for harmonic functions in $\Omega^-$ that are harmonic at infinity implies that 
$v^-_\Omega[S_3,{\mathrm{div}}_{\partial\Omega}a]$ belongs to $C^{1,\alpha}_{{\mathrm{loc}} }(\overline{\Omega^-})$ (cf.~\textit{e.g.}, \cite[Thm.~6.33]{DaLaMu21}).

 Next we note that
equality (\ref{thm:etavefio6}),  condition $\nu_{\Omega}\cdot a=0$ on $\partial\Omega$ and the jump formula for ${\mathrm{curl}}\,v[S_3,a]$ of Theorem \ref{thm:biosavprop0a} (ii) imply that
\begin{equation}\label{thm:etavefio8}
a=\nu_{\Omega^-}\bar{\wedge} {\mathrm{curl}}\,v_\Omega^-[S_3,a]+\nu_{\Omega}\bar{\wedge} {\mathrm{curl}}\,v_\Omega^+[S_3,a]
= \nu_{\Omega^-}\bar{\wedge}{\mathrm{curl}}\,v_\Omega^-[S_3,a]\quad\text{on}\ \partial\Omega\,.
\end{equation}
Then the second equality in (\ref{prop:nodediv1}) and equality (\ref{thm:etavefio7}) imply that
\begin{eqnarray}\label{thm:etavefio9}
\lefteqn{
{\mathrm{div}}_{\partial\Omega} a=
{\mathrm{div}}_{\partial\Omega}\left(\nu_{\Omega^-}\bar{\wedge}{\mathrm{curl}}\,v_\Omega^-[S_3,a]\right)
}
\\ \nonumber
&&\qquad=-
\frac{\partial}{\partial\nu_{\Omega^-}}{\mathrm{div}}\,v_\Omega^-[S_3,a]
=-\frac{\partial}{\partial\nu_{\Omega^-}}v_\Omega^- [S_3,{\mathrm{div}}_{\partial\Omega}a]
\qquad\text{on}\ \partial\Omega
 \,,
\end{eqnarray}
and accordingly the membership of $v_\Omega^-[S_3,{\mathrm{div}}_{\partial\Omega}a]$ in $C^{1,\alpha}_{{\mathrm{loc}} }(\overline{\Omega^-})$ implies that ${\mathrm{div}}_{\partial\Omega} a\in C^{0,\alpha}(\partial\Omega)$.
Since 
$v_\Omega^-[S_3,{\mathrm{div}}_{\partial\Omega}a]_{|\partial\Omega}$ is constant on $\partial\Omega_j$ for all $j\in\{1,\dots,\varkappa^+\}$, then the classical first Green Identity in exterior domains (cf.~\textit{e.g.}, \cite[Cor.~4.7]{DaLaMu21}) and equality (\ref{thm:etavefio9}) imply that
\begin{eqnarray*} 
\lefteqn{
\int_{\Omega^-}|Dv^-_\Omega[S_3,{\mathrm{div}}_{\partial\Omega}a]|^2\,dx
}
\\ \nonumber
&&\qquad 
=
\int_{\partial\Omega}v^-_\Omega[S_3,{\mathrm{div}}_{\partial\Omega}a]_{|\partial\Omega}\frac{\partial}{\partial\nu_{\Omega^-}}
v^-_\Omega[S_3,{\mathrm{div}}_{\partial\Omega}a]\,d\sigma
\\ \nonumber
&&\qquad 
=-\sum_{j=1}^{\varkappa^+}\int_{\partial(\Omega^-)_j}v^-_\Omega[S_3,{\mathrm{div}}_{\partial\Omega}a]_{|\partial(\Omega^-)_j}{\mathrm{div}}_{\partial\Omega}a\,d\sigma
\\ \nonumber
&&\qquad 
=-\sum_{j=1}^{\varkappa^+}
v^-_\Omega[S_3,{\mathrm{div}}_{\partial\Omega}a]_{|\partial\Omega_j}
\int_{\partial \Omega_j}{\mathrm{div}}_{\partial\Omega}a\,d\sigma
\\ \nonumber
&&\qquad 
=-\sum_{j=1}^{\varkappa^+}
v^-_\Omega[S_3,{\mathrm{div}}_{\partial\Omega}a]_{|\partial\Omega_j}
\langle {\mathrm{div}}_{\partial\Omega}a, \chi_{\partial\Omega_j}\rangle
\\ \nonumber
&&\qquad 
=\sum_{j=1}^{\varkappa^+}
v^-_\Omega[S_3,{\mathrm{div}}_{\partial\Omega}a]_{|\partial\Omega_j}
\langle  a, {\mathrm{grad}}_{\partial\Omega}\chi_{\partial\Omega_j}\rangle=0\,.
\end{eqnarray*}
For the definition of $\varkappa^+$, see right after (\ref{eq:exto}). 
Hence, equality (\ref{thm:etavefio7}) implies that $v^-_\Omega[S_3,{\mathrm{div}}_{\partial\Omega}a]={\mathrm{div}}\,v_\Omega^-[S_3,a]$ is constant  in the connected compoinents of $\Omega^-$ and formula (\ref{thm:etavefio9}) implies that 
\[
{\mathrm{div}}_{\partial\Omega}a=0\qquad\text{on}\ \partial\Omega.
\]
Hence,  equality (\ref{thm:etavefio4}) holds true. Then   the known identity
\[
{\mathrm{curl}}\,{\mathrm{curl}}=D{\mathrm{div}}-\Delta
\]
  implies that
\[
{\mathrm{curl}}\,{\mathrm{curl}}\,v_\Omega^-[S_3,a]=D{\mathrm{div}}\,v_\Omega^-[S_3,a]-\Delta v_\Omega^-[S_3,a]=
D{\mathrm{div}}\,v_\Omega^-[S_3,a]=0\,,
\]
\textit{i.e.}, $u^-={\mathrm{curl}}\,v_\Omega^-[S_3,a]$ satisfies also equation ${\mathrm{curl}}\,u^-=0$. Next, we turn to show that 
\begin{equation}\label{thm:etavefio10}
u^-\cdot\nu_\Omega=0\qquad\text{on}\ \partial\Omega\,.
\end{equation}
Since both the divergence and the curl of $u^-$ vanish in $\Omega^-$, then 
the Fundamental Theorem \ref{thm:fuveceh} of vector calculus in exterior domains  and equality (\ref{thm:etavefio8}) imply that
\begin{eqnarray*} 
\lefteqn{
{\mathrm{curl}}\,v_\Omega^-[S_3,a](x)
}
\\ \nonumber
&&\qquad 
={\mathrm{curl}}\,v_\Omega^-[S_3,\nu_{\Omega^-}\bar{\wedge}{\mathrm{curl}}\,v_\Omega^-[S_3,a]](x)
\\ \nonumber
&&\qquad\quad- 
Dv_\Omega^+[S_3,\nu_{\Omega^-}\cdot{\mathrm{curl}}\,v_\Omega^-[S_3,a]](x)
\\ \nonumber
&&\qquad 
={\mathrm{curl}}\,v_{\Omega}^-[S_3,a](x)-
Dv_{\Omega}^-[S_3,\nu_{\Omega^-}\cdot{\mathrm{curl}}\,v_{\Omega^-}^-[S_3,a]](x)
\quad\forall x\in\Omega^-\,,
\end{eqnarray*}
(cf.~(\ref{thm:fuveceh}) with $E=u^-$). Hence, we have
\[
Dv_\Omega^-[S_3,\nu_\Omega\cdot{\mathrm{curl}}\,v_\Omega^-[S_3,a]](x)=0
\qquad\forall x\in\Omega^-
\]
and $v_\Omega^-[S_3,\nu_\Omega\cdot{\mathrm{curl}}\,v_\Omega^-[S_3,a]]$ is constant on the connected components of $\Omega^-$. Then we have
\[
\frac{\partial}{\partial\nu_{\Omega^-}}v_\Omega^-[S_3,\nu_\Omega\cdot{\mathrm{curl}}\,v_\Omega^+[S_3,a]]=0\quad\text{on}\ \partial\Omega\,,
\]
and accordingly the jump formulas for the  normal derivative of the single layer potential imply that
\begin{equation}\label{thm:etavefio11}
\nu_{\Omega^-}\cdot{\mathrm{curl}}\,v_\Omega^-[S_3,a]\in {\mathrm{Ker}}\,\left(
\frac{1}{2}I+W_\Omega^t[S_3,\cdot]
\right)\,,
\end{equation}
where   $W_\Omega^t[S_3,\cdot]$  is the transpose of the double layer potential
$W_\Omega[S_3,\cdot]$   with respect to the duality pair of (\ref{thm:dlaybdry1}).  On the other hand the Divergence Theorem implies that
\[
\int_{\partial(\Omega^-)_j}\nu_{\Omega^-}\cdot{\mathrm{curl}}\,v_\Omega^-[S_3,a]\,d\sigma=
\int_{(\Omega^-)_j}{\mathrm{div}}\,{\mathrm{curl}}\,v_\Omega^-[S_3,a]\,dx=0
\]
for all $j\in\{1,\dots,\varkappa^-\}$  and thus a classical result  
 implies that (\ref{thm:etavefio10}) holds true (cf. \cite[Thm.~6.16]{DaLaMu21}). For the definition of $\varkappa^-$, see right after (\ref{eq:exto}). By Proposition \ref{prop:sidohalade} (i), we have 
 $\sup_{y\in\Omega^-}|y|^2|u^-(y)|<+\infty$. Hence, we have proved that $u^-={\mathrm{curl}}\,v_\Omega^-[S_3,a]$ belongs to $H_{{\mathrm{tan}}}^{0,\alpha}(\overline{\Omega^-})$. Since $a$ belongs to the null space ${\mathrm{Ker}}\,\left(-\frac{1}{2}I+M_\Omega[S_{3},\cdot]\right)_{|C^{0,\alpha}(\partial\Omega, {\mathbb{C}}^3)}
$,  condition $\nu_{\Omega}\cdot a=0$ on $\partial\Omega$, the jump formula of Proposition \ref{thm:biosavprop0a} (ii) and Definition \ref{defn:tbiosav1} of $M_\Omega[S_{3},\cdot]$ imply that
\begin{eqnarray*} 
\lefteqn{
\tau_{{\mathrm{tan}}}^-[{\mathrm{curl}}\,v_\Omega^-[S_3,a]]
}
\\ \nonumber
&& 
=
\nu_{\Omega^-}\bar{\wedge}{\mathrm{curl}}\,v_\Omega^-[S_3,a]
=\frac{1}{2}a+M_\Omega[S_{3},a]=a- 
\frac{1}{2}a+M_\Omega[S_{3},a]=a\,.
\end{eqnarray*}
Hence, $\tau_{{\mathrm{tan}}}^-$ is a linear and continuous bijection from the closed subspace $H_{{\mathrm{tan}}}^{0,\alpha}(\overline{\Omega^-})$ of the Banach space  $C^{0,\alpha}_{{\mathrm{loc}} }(\overline{\Omega^-}, {\mathbb{C}}^3)$ onto the closed subspace 
\[
{\mathrm{Ker}}\,\left(-\frac{1}{2}I+M_\Omega[S_{3},\cdot]\right)_{|C^{0,\alpha}(\partial\Omega, {\mathbb{C}}^3)}
\]
 of the Banach space $C^{0,\alpha}_t(\partial\Omega, {\mathbb{C}}^3)$  and formula
 (\ref{thm:etavefio2b}) holds true. Then the Open Mapping Theorem implies that $\tau_{{\mathrm{tan}}}^-$ is a homeomorphism.
 Hence, the proof in case $m=0$ is complete.\par
 
    Now let $m>0$. Since the restriction map is linear and continuous from $C^{m,\alpha}_{{\mathrm{loc}}}(\overline{\Omega^-})$ to $C^{m,\alpha}(\partial\Omega)$, the components of $\nu_\Omega$ are of class  $C^{m,\alpha}(\partial\Omega)$  and  the pointwise product is bilinear and continuous in $C^{m,\alpha}(\partial\Omega)$, the map $\tau_{{\mathrm{tan}}}^-$ 
    maps $H_{{\mathrm{tan}}}^{m,\alpha}(\overline{\Omega^-})$
    to $C^{m,\alpha}(\partial\Omega)$ and   is linear and continuous.  By case $m=0$, $\tau_{{\mathrm{tan}}}^-$ maps $H_{{\mathrm{tan}}}^{m,\alpha}(\overline{\Omega^-})$ into
    ${\mathrm{Ker}}\,\left(-\frac{1}{2}I+M_\Omega[S_{3},\cdot]\right)_{|C^{0,\alpha}(\partial\Omega, {\mathbb{C}}^3)}$ and is injective. Hence, $\tau_{{\mathrm{tan}}}^-$  is linear, continuous and injective from $H_{{\mathrm{tan}}}^{m,\alpha}(\overline{\Omega^-})$ into ${\mathrm{Ker}}\,\left(-\frac{1}{2}I+M_\Omega[S_{3},\cdot]\right)_{|C^{m,\alpha}(\partial\Omega, {\mathbb{C}}^3)}$. On the other hand if 
 \[
 a\in {\mathrm{Ker}}\,\left(-\frac{1}{2}I+M_\Omega[S_{3},\cdot]\right)_{|C^{m,\alpha}(\partial\Omega, {\mathbb{C}}^3)}\,,
 \]
 then a classical Schauder regularity result  on the single layer potential 
 implies that ${\mathrm{curl}}\,v_\Omega^-[S_3,a]\in C^{m,\alpha}_b(\overline{\Omega^-},{\mathbb{C}}^3)$ (cf.~\textit{e.g.}, \cite[Thm.~3.20 (ii)]{La24b}) and case $m=0$ implies that 
 ${\mathrm{curl}}\,v_\Omega^-[S_3,a]$ belongs to $ H_{{\mathrm{tan}}}^{0,\alpha}(\overline{\Omega^-})$ and that $\tau_{{\mathrm{tan}}}^- [{\mathrm{curl}}\,v_\Omega^-[S_3,a]]=a$. Hence, 
 ${\mathrm{curl}}\,v_\Omega^-[S_3,a]\in H_{{\mathrm{tan}}}^{m,\alpha}(\overline{\Omega^-})$ and  $\tau_{{\mathrm{tan}}}^-$ is surjective also in case $m>0$. Then as above we conclude that  $\tau_{{\mathrm{tan}}}^-$ is a linear homeomorphism also in case $m>0$. \hfill  $\Box$ 

\vspace{\baselineskip}

Next we show that the  spaces $H_{{\mathrm{tan}}}^{m,\alpha}(\overline{\Omega^\pm})$ are independent of $m$ in the sense of the following statement.
\begin{proposition}\label{prop:tveindepm}
 Let $m\in {\mathbb{N}}$, $\alpha\in]0,1[$.  Let $\Omega$ be a bounded open   subset of ${\mathbb{R}}^{3}$ of class $C^{m+1,\alpha}$. Then the following statements hold.
 \begin{enumerate}
\item[(i)] If $j\in \{0,\dots,m\}$, then
\begin{eqnarray}\label{prop:tveindepm1}
\lefteqn{
{\mathrm{Ker}}\,\left(\pm\frac{1}{2}I+M_\Omega[S_{3},\cdot]\right)_{|C^{j,\alpha}(\partial\Omega, {\mathbb{C}}^3)}
}
\\\nonumber	
&&\qquad\qquad\qquad\qquad\qquad
={\mathrm{Ker}}\,\left(\pm\frac{1}{2}I+M_\Omega[S_{3},\cdot]\right)_{|C^{m,\alpha}(\partial\Omega, {\mathbb{C}}^3)}\,.
\end{eqnarray}
 \item[(ii)]  If $j\in \{0,\dots,m\}$, then  
 \begin{eqnarray}\label{prop:tveindepm2}
H_{{\mathrm{tan}}}^{j,\alpha}(\overline{\Omega})
 =H_{{\mathrm{tan}}}^{m,\alpha}(\overline{\Omega})\quad\text{and}\quad H_{{\mathrm{tan}}}^{j,\alpha}(\overline{\Omega^-})
 =H_{{\mathrm{tan}}}^{m,\alpha}(\overline{\Omega^-})\,.
\end{eqnarray}
\end{enumerate}
\end{proposition}
{\bf Proof.} (i) Since the statement is obvious for $m=0$, we can   assume that $m\geq 1$. 
Since $C^{m,\alpha}(\partial\Omega, {\mathbb{C}}^3)\subseteq C^{j,\alpha}(\partial\Omega, {\mathbb{C}}^3)$, it suffices to show that the null space in the left hand side of (\ref{prop:tveindepm1}) with $j=0$ is contained in the space in the right hand side of (\ref{prop:tveindepm1}). To do so, it suffices to show that
\begin{eqnarray}\label{prop:tveindepm3}
\lefteqn{
{\mathrm{Ker}}\,\left(\pm\frac{1}{2}I+M_\Omega[S_{3},\cdot]\right)_{|C^{l,\alpha}(\partial\Omega, {\mathbb{C}}^3)}
}
\\\nonumber	
&&\qquad\qquad\qquad\qquad\qquad
={\mathrm{Ker}}\,\left(\pm\frac{1}{2}I+M_\Omega[S_{3},\cdot]\right)_{|C^{l+1,\alpha}(\partial\Omega, {\mathbb{C}}^3)}\,,
\end{eqnarray}
  for all $l\in\{0,\dots,m-1\}$. Let 
  \[
  l\in\{0,\dots,m-1\}\,,\quad\text{and}\quad a\in {\mathrm{Ker}}\,\left(\pm\frac{1}{2}I+M_\Omega[S_{3},\cdot]\right)_{|C^{l,\alpha}(\partial\Omega, {\mathbb{C}}^3)}\,.
\]
Since $l+2\leq m+1$,  then  $\Omega$ is at least  of class  $C^{l+2}$. Moreover,  $l+2\geq 2$.   
  Then Theorem \ref{thm:defn:tbiosavcosch} (v)
    together with condition $\nu_\Omega\cdot a  =0$ on $\partial\Omega$ imply that 
  \[
  \mp\frac{1}{2}a=M_\Omega[S_{3},a]\in C^{l+1,\alpha}(\partial\Omega, {\mathbb{C}}^3)\,.
  \]
  Hence, $a\in {\mathrm{Ker}}\,\left(\pm\frac{1}{2}I+M_\Omega[S_{3},\cdot]\right)_{|C^{l+1,\alpha}(\partial\Omega, {\mathbb{C}}^3)}$ and the proof of (\ref{prop:tveindepm3}) is complete. Statement (ii) is an immediate consequence of  the isomorphism Theorems \ref{thm:tavefio}, \ref{thm:etavefio} and of statement (i).\hfill  $\Box$ 

\vspace{\baselineskip}

The dimension of the space $H_{{\mathrm{tan}}}^{0,\alpha}(\overline{\Omega})$ is well known to be equal to the first Betti number of $\Omega$ and to the dimension of the first de-Rham co-homology group of $\Omega$. 

The dimension of the space $H_{{\mathrm{tan}}}^{0,\alpha}(\overline{\Omega^-})$ is well known to be equal to the first Betti number of $\Omega^-$ and to the dimension of the first de-Rham co-homology group of $\Omega^-$.

 \section{An isomorphism Theorem for H\"{o}lder continuous  harmonic vector fields with  vanishing tangential component on the boundary}
 Here we prove   the following statement that extends the corresponding statement of Kress \cite[Satz 4.3]{Kr69} and of 
von Wahl \cite[Defn.~I.1.1, p.~22, Hilfsatz I.3.5,  p.~124]{vo89}, who have considered domains of class $C^2$.
 \begin{theorem}\label{thm:novefio}
 Let $m\in {\mathbb{N}}$, $\alpha\in]0,1[$. 
 Let $\Omega$ be a bounded open   subset of ${\mathbb{R}}^{3}$ of class $C^{m+1,\alpha}$.
 Let 
 \begin{eqnarray}\label{thm:novefio1}
\lefteqn{
H_{{\mathrm{\nu}}}^{m,\alpha}(\overline{\Omega})\equiv\{
u\in C^{m,\alpha}(\overline{\Omega}, {\mathbb{C}}^3):\,
}
\\ \nonumber
&&\qquad
{\mathrm{curl}}\,u=0\ \text{in}\ \Omega,
{\mathrm{div}}\,u=0\ \text{in}\ \Omega, \nu_\Omega\bar{\wedge} u=0\ \text{on}\ \partial\Omega
\}
\end{eqnarray}
be the subspace of  $C^{m,\alpha}(\overline{\Omega}, {\mathbb{C}}^3)$ of the  harmonic normal  vector fields in $\Omega$. Then $H_{{\mathrm{\nu}}}^{m,\alpha}(\overline{\Omega})$ is closed in the Banach space $C^{m,\alpha}(\overline{\Omega}, {\mathbb{C}}^3)$ and the map $\tau_{\nu}$ from 
$H_{{\mathrm{\nu}}}^{m,\alpha}(\overline{\Omega})$ to the null subspace 
\[
{\mathrm{Ker}}\,\left(\frac{1}{2}I+W_\Omega^t[S_{3},\cdot]\right)_{|C^{m,\alpha}(\partial\Omega)}
\]
of $C^{m,\alpha}(\partial\Omega)$ 
 that is delivered by the formula
\begin{equation}\label{thm:novefio2}
\tau_{\nu}[u]\equiv \nu_\Omega\cdot u_{|\partial\Omega}\qquad\forall u\in H_{\nu}^{m,\alpha}(\overline{\Omega}) 
\,.
\end{equation}
is a linear homeomorphism (cf. (\ref{thm:dlaybdry})-(\ref{thm:dlaybdry1}) for the definition of the traspose operator $W_\Omega^t[S_{3},\cdot]$). Moreover, 
\begin{equation}\label{thm:novefio2b}
\tau_{\nu}^{(-1)}[a]=-Dv_\Omega^+[S_3,a]\qquad\forall
a\in {\mathrm{Ker}}\,\left(\frac{1}{2}I+W_\Omega^t[S_{3},\cdot]\right)_{|C^{m,\alpha}(\partial\Omega)}\,.
\end{equation}

\end{theorem}
{\bf Proof.} By the same argument at the beginning of the proof of Theorem \ref{thm:tavefio}, $H_{\nu}^{m,\alpha}(\overline{\Omega})$ is closed in $C^{m,\alpha}(\overline{\Omega}, {\mathbb{C}}^3)$. Next, we plan to  prove the statement for case $m=0$.  Let $u\in H_{{\mathrm{\nu}}}^{0,\alpha}(\overline{\Omega})$.  By the Fundamental Theorem of vector calculus (cf.~(\ref{thm:cudirepl1a}) with $\lambda=0$), we have
\[
u(x)=-Dv_\Omega^+[S_3,\nu_\Omega\cdot u_{|\partial\Omega}]\qquad\text{in}\ \Omega\,.
\]
Since the restriction map is linear and continuous from $C^{0,\alpha}(\overline{\Omega})$ to $C^{0,\alpha}(\partial\Omega)$, the components of $\nu_\Omega$ are of class  $C^{0,\alpha}(\partial\Omega)$  and  the pointwise product is bilinear and continuous in $C^{0,\alpha}(\partial\Omega)$, we have $\nu_\Omega\cdot u_{|\partial\Omega}\in  C^{0,\alpha}(\partial\Omega)$. Then classical regularity properties of the single layer potential imply that
$v_\Omega^+[S_3,\nu_\Omega\cdot u_{|\partial\Omega}] \in C^{1,\alpha}(\overline{\Omega})$ (cf.~\textit{e.g.}, \cite[Thm.~7.1]{DoLa17}).
Hence, the jump formulas for the first order partial derivatives of the single layer potential imply that
\begin{eqnarray*} 
\lefteqn{
\nu_\Omega(x)\cdot u(x)=-\sum_{j=1}^n(\nu_\Omega)_j(x)\biggl\{
-\frac{1}{2}(\nu_\Omega)_j(x)\nu_\Omega(x)\cdot u(x)
}
\\ \nonumber
&&\qquad\quad 
+{\mathrm{p.v.}}\,\int_{\partial\Omega}\frac{\partial}{\partial x_j}S_3(x-y)\nu_\Omega(y)\cdot u(y)\,d\sigma_y
\biggr\}
\\ \nonumber
&&\qquad 
=\frac{1}{2}\nu_\Omega(x)\cdot u(x)-{\mathrm{p.v.}}\,\int_{\partial\Omega}\frac{\partial}{\partial\nu_{\Omega,x}}S_3(x-y)\nu_\Omega(y)\cdot u(y)\,d\sigma_y
\\ \nonumber
&&\qquad 
=\nu_\Omega (x)\cdot u(x) -\frac{1}{2}\nu_\Omega (x)\cdot u(x)-W_\Omega^t[S_3,\nu_\Omega\cdot u](x)
\qquad\forall x\in\partial\Omega\,,
\end{eqnarray*}
and accordingly the function $\tau_{\nu}[u]=\nu_\Omega\cdot u_{|\partial\Omega}$ belongs to  the null space ${\mathrm{Ker}}\,\left(\frac{1}{2}I+W_\Omega^t[S_{3},\cdot]\right)_{|C^{0,\alpha}(\partial\Omega)}$. 

Since the restriction map is linear and continuous from $C^{0,\alpha}(\overline{\Omega})$ to $C^{0,\alpha}(\partial\Omega)$, the components of $\nu_\Omega$ are of class  $C^{0,\alpha}(\partial\Omega)$  and  the pointwise product is bilinear and continuous in $C^{0,\alpha}(\partial\Omega)$, the map $\tau_{\nu}$ is linear and continuous. We now prove that $\tau_{\nu}$ is injective. If $u\in H_{\nu}^{0,\alpha}(\overline{\Omega})$ and $\tau_{\nu}[u]=0$, then the Fundamental Theorem  of vector calculus (cf.~(\ref{thm:cudirepl1a}) with $\lambda=0$) implies that $u=0$ and thus $\tau_{\nu}$ is injective. 

We now prove that $\tau_{\nu}$ is surjective. Thus we assume that 
\[
a\in {\mathrm{Ker}}\,\left(\frac{1}{2}I+W_\Omega^t[S_{3},\cdot]\right)_{|C^{0,\alpha}(\partial\Omega)}
\]
 and we show that there exists $u\in H_{\nu}^{0,\alpha}(\overline{\Omega})$ such that 
$a= \tau_{\nu}[u]$. To do so, we note that if $u$ does exist, then the the Fundamental Theorem  of vector calculus (cf.~(\ref{thm:cudirepl1a})  with $\lambda=0$)   implies that
\begin{equation}\label{thm:novefio3}
u(x)=-Dv_\Omega^+[S_3,a](x)\qquad\forall x\in\Omega\,.
\end{equation}
Thus we now turn to show that $u\equiv -Dv_\Omega^+[S_3,a]$ belongs to $H_{\nu}^{0,\alpha}(\overline{\Omega})$ and satisfies the 
equality $a= \tau_{\nu}[-Dv_\Omega^+[S_3,a]]$. Since $a\in C^{0,\alpha}(\partial\Omega)$, then classical results on the H\"{o}lder regularity of the single layer potential (cf.~\textit{e.g.}, \cite[Thm.~7.1]{DoLa17}), the membership of the components of $\nu_\Omega$ in $C^{0,\alpha}(\partial\Omega)$ and the continuity of the pointwise product in $C^{0,\alpha}(\partial\Omega)$ imply that
\begin{eqnarray}\label{thm:novefio4}
&&u=-Dv_\Omega^+[S_3,a]\in C^{0,\alpha}(\overline{\Omega},{\mathbb{C}}^3)\,,
\\ \nonumber
&&{\mathrm{div}}\,\left(-Dv_\Omega^+[S_3,a]\right)=-\Delta v_\Omega^+[S_3,a]=0\quad\text{in}\ \Omega
\,.
\end{eqnarray}
Since $ {\mathrm{curl}}\,D=0$, we also have
\[
{\mathrm{curl}}\,\left(-Dv_\Omega^+[S_3,a]\right)=0 \quad\text{in}\ \Omega\,.
\]
Next, we note that
\begin{eqnarray}\label{thm:novefio5}
\lefteqn{
\nu_\Omega \bar{\wedge}u_{|\partial\Omega} =\nu_\Omega \bar{\wedge}\left(-Dv_\Omega^+[S_3,a]\right)_{|\partial\Omega}
=\nu_\Omega \bar{\wedge} \left(-{\mathrm{grad}}_{\partial\Omega} v_\Omega^+[S_3,a]\right)_{|\partial\Omega}
}
\\ \nonumber
&& 
=-M_{23}[v_\Omega^+[S_3,a]]e_1+M_{13}[v_\Omega^+[S_3,a]]e_2
-M_{12}[v_\Omega^+[S_3,a]]e_3
\qquad\text{on}\ \partial\Omega\,,
\end{eqnarray}
(cf.~\cite[Lem.~5.4]{La26b}). Since $a$ belongs to $ {\mathrm{Ker}}\,\left(\frac{1}{2}I+W_\Omega^t[S_{3},\cdot]\right)_{|C^{0,\alpha}(\partial\Omega)}$, the jump formula for the normal derivative  of a single layer potential implies that
\[
\frac{\partial}{\partial\nu_{\Omega^-}}v_\Omega^-[S_3,a]=0\qquad\text{on}\ \partial\Omega\,.
\]
Since $\sup_{x\in{\mathbb{R}}^3\setminus\overline{\Omega}}|x| |v_\Omega^-[S_3,a](x)|<+\infty$, the uniqueness for the exterior Neumann problem implies that $v_\Omega^-[S_3,a]$ is constant on the connected components of the exterior of $\Omega$. In particular, the function
\[
v_\Omega^+[S_3,a]_{|\partial\Omega}=v_\Omega^-[S_3,a]_{|\partial\Omega}
\]
is constant on $\partial(\Omega^-)_j$ for all $j\in\{0,\dots,\varkappa^-\}$. Hence, 
\[
M_{lr}[v_\Omega^+[S_3,a]]=0\qquad\text{on}\ \partial\Omega 
\]
for all $l,r\in\{1,2,3\}$ and equality (\ref{thm:novefio5}) implies that $\nu_\Omega \bar{\wedge}u_{|\partial\Omega}=0$ on $\partial\Omega$. Hence, we have proved that $u=-Dv^+[S_3,a]$ belongs to $H_{\nu}^{0,\alpha}(\overline{\Omega})$. Next, we note that the jump formula for the normal derivative of the single layer potential and the membership of $a$ in  $ {\mathrm{Ker}}\,\left(\frac{1}{2}I+W_\Omega^t[S_{3},\cdot]\right)_{|C^{0,\alpha}(\partial\Omega)}$ imply that
\begin{eqnarray*} 
\lefteqn{
\nu_\Omega\cdot u_{|\partial\Omega}=\nu_\Omega\cdot \left(-Dv_\Omega^+[S_3,a]\right)_{|\partial\Omega}
=-\frac{\partial}{\partial\nu_\Omega}v_\Omega^+[S_3,a]
}
\\ \nonumber
&&\qquad 
=\frac{1}{2}a-W_\Omega^t[S_{3},a]=a-\frac{1}{2}a-W_\Omega^t[S_{3},a]=a
\qquad\text{on}\ \partial\Omega \,.
\end{eqnarray*}
Hence, $\tau_{\nu}$ is a linear and continuous bijection from the closed subspace $H_{\nu}^{0,\alpha}(\overline{\Omega})$ of    $C^{0,\alpha}(\overline{\Omega}, {\mathbb{C}})$ onto the closed subspace 
$ {\mathrm{Ker}}\,\left(\frac{1}{2}I+W_\Omega^t[S_{3},\cdot]\right)_{|C^{0,\alpha}(\partial\Omega)}$
of the   space $C^{0,\alpha}(\partial\Omega, {\mathbb{C}})$  and formula
 (\ref{thm:novefio2b}) holds true. 
 Then the Open Mapping Theorem implies that $\tau_{\nu}$ is a homeomorphism.
 Hence, the proof in case $m=0$ is complete.\par
 
    Now let $m>0$. Since the restriction map is linear and continuous from $C^{m,\alpha}(\overline{\Omega})$ to $C^{m,\alpha}(\partial\Omega)$, the components of $\nu_\Omega$ are of class  $C^{m,\alpha}(\partial\Omega)$  and  the pointwise product is bilinear and continuous in $C^{m,\alpha}(\partial\Omega)$, the map $\tau_{\nu}$ maps $H_{\nu}^{m,\alpha}(\overline{\Omega})$
    to $C^{m,\alpha}(\partial\Omega)$ and   is linear and continuous. By case $m=0$, $\tau_{\nu}$
    maps $H_{\nu}^{m,\alpha}(\overline{\Omega})$ into ${\mathrm{Ker}}\,\left(-\frac{1}{2}I+M_\Omega[S_{3},\cdot]\right)_{|C^{0,\alpha}(\partial\Omega, {\mathbb{C}}^3)}$ and 
     is injective. Hence, $\tau_{\nu}$ is linear, continuous and injective from $H_{\nu}^{m,\alpha}(\overline{\Omega})$ into ${\mathrm{Ker}}\,\left(-\frac{1}{2}I+M_\Omega[S_{3},\cdot]\right)_{|C^{m,\alpha}(\partial\Omega, {\mathbb{C}}^3)}$. On the other hand if 
     \[
     a\in {\mathrm{Ker}}\,\left(\frac{1}{2}I+W_\Omega^t[S_{3},\cdot]\right)_{|C^{m,\alpha}(\partial\Omega)}\,,
     \]
      then a classical Schauder regularity result  on the single layer potential 
 implies that $Dv_\Omega^+[S_3,a]\in C^{m,\alpha}(\overline{\Omega})$ (cf.~\textit{e.g.}, \cite[Thm.~7.1]{DoLa17}) and case $m=0$ implies that 
 $Dv_\Omega^+[S_3,a]\in H_{\nu}^{0,\alpha}(\overline{\Omega})$ and that $\tau_{\nu} [Dv_\Omega^+[S_3,a]]=a$. Hence, 
 $Dv_\Omega^+[S_3,a]\in H_{\nu}^{m,\alpha}(\overline{\Omega})$ and  $\tau_{\nu}$ is surjective also in case $m>0$. Then as above we conclude that  $\tau_{\nu}$ is a linear homeomorphism also in case $m>0$.\hfill  $\Box$ 

\vspace{\baselineskip}

Similarly, we can prove the following statement for the exterior of $\Omega$ that extends the corresponding statement of Kress \cite[Satz 4.3]{Kr69} and of 
von Wahl \cite[Defn.~I.1.1, p.~22, Hilfsatz I.3.5,  p.~124]{vo89}, who have considered domains of class $C^2$.
\begin{theorem}\label{thm:enovefio}
 Let $m\in {\mathbb{N}}$, $\alpha\in]0,1[$. 
 Let $\Omega$ be a bounded open   subset of ${\mathbb{R}}^{3}$ of class $C^{m+1,\alpha}$.
 Let 
 \begin{eqnarray}\label{thm:enovefio1}
\lefteqn{
H_{{\mathrm{\nu}}}^{m,\alpha}(\overline{\Omega^-})\equiv\{
u\in C^{m,\alpha}_b(\overline{\Omega^-}, {\mathbb{C}}^3):\,
\sup_{y\in\Omega^-}|y|^2|u(y)|<+\infty\,,
}
\\ \nonumber
&&\qquad
{\mathrm{curl}}\,u=0\ \text{in}\ \Omega^-,
{\mathrm{div}}\,u=0\ \text{in}\ \Omega^-, \nu_{\Omega^-}\bar{\wedge} u=0\ \text{on}\ \partial\Omega
\}
\end{eqnarray}
be the subspace of  $C^{m,\alpha}_b(\overline{\Omega^-}, {\mathbb{C}}^3)$ of the  normal harmonic vector fields in $\Omega^-$  that are harmonic at infinity. Then $H_{{\mathrm{\nu}}}^{m,\alpha}(\overline{\Omega^-})$  is closed in the Banach space $C^{m,\alpha}_b(\overline{\Omega^-}, {\mathbb{C}}^3)$  and
 the map $\tau_{\nu}^-$ from 
$H_{{\mathrm{\nu}}}^{m,\alpha}(\overline{\Omega^-})$ to the null subspace 
\[
{\mathrm{Ker}}\,\left(-\frac{1}{2}I+W_\Omega^t[S_{3},\cdot]\right)_{|C^{m,\alpha}(\partial\Omega)}
\]
of $C^{m,\alpha}(\partial\Omega)$ 
 that is delivered by the formula
\begin{equation}\label{thm:enovefio2}
\tau_{\nu}^-[u]\equiv \nu_{\Omega^-}\cdot u_{|\partial\Omega}\qquad\forall u\in H_{\nu}^{m,\alpha}(\overline{\Omega^-})\,.
\end{equation}
is a linear homeomorphism (cf. (\ref{thm:dlaybdry})-(\ref{thm:dlaybdry1}) for the definition of the traspose operator $W_\Omega^t[S_{3},\cdot]$). Moreover, 
\begin{equation}\label{thm:enovefio2b}
(\tau_{\nu}^-)^{(-1)}[a]=-Dv_\Omega^-[S_3, a]\qquad\forall
a\in {\mathrm{Ker}}\,\left(-\frac{1}{2}I+W_\Omega^t[S_{3},\cdot]\right)_{|C^{m,\alpha}(\partial\Omega)}\,.
\end{equation}
\end{theorem}
{\bf Proof.}  By the same argument at the beginning of the proof of Theorem \ref{thm:etavefio}, $H_{\nu}^{m,\alpha}(\overline{\Omega^-})$ is closed in $C^{m,\alpha}_b(\overline{\Omega^-}, {\mathbb{C}}^3)$.
Next, we plan to prove the statement  for case $m=0$. Let $u\in H_{{\mathrm{\nu}}}^{0,\alpha}(\overline{\Omega^-})$.  By the Fundamental Theorem \ref{thm:fuveceh} of vector calculus for an  exterior domain, we have
\[
u(x)=-Dv_\Omega^-[S_3,\nu_{\Omega^-}\cdot u]\qquad\text{in}\ \Omega^-\,.
\]
Since the restriction to $\partial\Omega$ maps  $C^{0,\alpha}_{b}(\overline{\Omega^-})$ to $C^{0,\alpha}(\partial\Omega)$, the components of $\nu_\Omega$ are of class  $C^{0,\alpha}(\partial\Omega)$  and  the pointwise product is bilinear   in $C^{0,\alpha}(\partial\Omega)$, we have $\nu_{\Omega^-}\cdot u_{|\partial\Omega}\in  C^{0,\alpha}(\partial\Omega)$. Then classical regularity properties of the single layer potential imply that
$v_\Omega^-[S_3,\nu_{\Omega^-}\cdot u_{|\partial\Omega}]$ belongs to $C^{1,\alpha}_{{\mathrm{loc}}}(\overline{\Omega^-})$ (cf.~\textit{e.g.}, \cite[Thm.~7.1]{DoLa17}).
Hence, the jump formulas for the first order partial derivatives of the single layer potential imply that
\begin{eqnarray*} 
\lefteqn{
\nu_{\Omega^-}(x)\cdot u(x)=-\sum_{j=1}^n(\nu_{\Omega^-})_j(x)\biggl\{
-\frac{1}{2}(\nu_{\Omega^-})_j(x)\nu_{\Omega^-}(x)\cdot u(x)
}
\\ \nonumber
&&\quad\quad 
+{\mathrm{p.v.}}\,\int_{\partial\Omega}\frac{\partial}{\partial x_j}S_3(x-y)\nu_{\Omega^-}(y)\cdot u(y)\,d\sigma_y
\biggr\}
\\ \nonumber
&&\quad 
=\frac{1}{2}\nu_{\Omega^-}(x)\cdot u(x)-{\mathrm{p.v.}}\,\int_{\partial\Omega}\frac{\partial}{\partial\nu_{\Omega^-,x}}S_3(x-y)\nu_{\Omega^-}(x)\cdot u(y)\,d\sigma_y
\\ \nonumber
&&\quad 
=\nu_{\Omega^-} (x)\cdot u(x)-\frac{1}{2}\nu_{\Omega^-} (x)\cdot u(x)+W_\Omega^t[S_3,\nu_{\Omega^-}\cdot u](x)
\qquad\forall x\in\partial\Omega\,,
\end{eqnarray*}
and accordingly $\tau_{\nu}^-[u]=\nu_{\Omega^-}\cdot u_{|\partial\Omega}\in {\mathrm{Ker}}\,\left(-\frac{1}{2}I+W_\Omega^t[S_{3},\cdot]\right)_{|C^{0,\alpha}(\partial\Omega)}$.

Since the restriction map is linear and continuous from $C^{0,\alpha}_b(\overline{\Omega^-})$ to $C^{0,\alpha}(\partial\Omega)$, the components of $\nu_\Omega$ are of class  $C^{0,\alpha}(\partial\Omega)$  and  the pointwise product is bilinear and continuous in $C^{0,\alpha}(\partial\Omega)$, then the map $\tau_{\nu}^-$ is linear and continuous. We now prove that $\tau_{\nu}^-$ is injective. If $u\in H_{\nu}^{0,\alpha}(\overline{\Omega^-})$ and $\tau_{\nu}^-[u]=0$, then the Fundamental Theorem \ref{thm:fuveceh}   of vector calculus for an exterior domain implies that $u=0$ and thus $\tau_{\nu}^-$ is injective. We now prove that $\tau_{\nu}^-$ is surjective. Thus we assume that 
\[
a\in {\mathrm{Ker}}\,\left(-\frac{1}{2}I+W_\Omega^t[S_{3},\cdot]\right)_{|C^{0,\alpha}(\partial\Omega)}
\]
 and we show that there exists $u^-\in H_{\nu}^{0,\alpha}(\overline{\Omega^-})$ such that 
$a= \tau_{\nu}^-[u^-]$. To do so, we note that if $u^-$ does exist, then the the Fundamental Theorem \ref{thm:fuveceh}   of vector calculus for an exterior domain    implies that
\begin{equation}\label{thm:enovefio3}
u^-(x)=-Dv_\Omega^-[S_3,a](x)\qquad\forall x\in\Omega^-\,.
\end{equation}
Thus we now turn to show that $u^-\equiv -Dv_\Omega^-[S_3,a]$ belongs to $H_{\nu}^{0,\alpha}(\overline{\Omega^-})$ and satisfies the 
equality $a= \tau_{\nu}^-[-Dv_\Omega^-[S_3,a]]$. Since $a\in C^{0,\alpha}(\partial\Omega)$, then classical results on the H\"{o}lder regularity of the single layer potential (cf.~\textit{e.g.}, \cite[Thm.~3.20 (ii)]{La24b}), the membership of the components of $\nu_{\Omega^-}$ in $C^{0,\alpha}(\partial\Omega)$ and the continuity of the pointwise product in $C^{0,\alpha}(\partial\Omega)$ imply that
\begin{eqnarray}\label{thm:enovefio4}
&&u^-=-Dv_\Omega^-[S_3,a]\in C^{0,\alpha}_b(\overline{\Omega^-},{\mathbb{C}}^3)\,,
\\ \nonumber
&&{\mathrm{div}}\,\left(-Dv_\Omega^-[S_3,a]\right)=-\Delta v_\Omega^-[S_3,a]=0\quad\text{in}\ \Omega^-
\,.
\end{eqnarray}
Since $ {\mathrm{curl}}\,D=0$, we also have
\[
{\mathrm{curl}}\,\left(-Dv_\Omega^-[S_3,a]\right)=0 \quad\text{in}\ \Omega^-\,.
\]
Next, we note that
\begin{eqnarray}\label{thm:enovefio5}
\lefteqn{
\nu_{\Omega^-} \bar{\wedge}u_{|\partial\Omega} =\nu_{\Omega^-} \bar{\wedge}\left(-Dv_\Omega^-[S_3,a]\right)_{|\partial\Omega}
=v_{\Omega^-} \bar{\wedge} \left(-{\mathrm{grad}}_{\partial\Omega} v_\Omega^-[S_3,a]\right)_{|\partial\Omega}
}
\\ \nonumber
&&\ 
=-M_{23}[v_\Omega^-[S_3,a]]e_1+M_{13}[v_\Omega^-[S_3,a]]e_2
-M_{12}[v_\Omega^-[S_3,a]]e_3
\quad\text{on}\ \partial\Omega\,,
\end{eqnarray}
(cf.~\cite[Lem.~5.4]{La26b}). Since $a$ belongs to $ {\mathrm{Ker}}\,\left(-\frac{1}{2}I+W_\Omega^t[S_{3},\cdot]\right)_{|C^{0,\alpha}(\partial\Omega)}$, the jump conditions for the single layer potential imply that
\[
\frac{\partial}{\partial\nu_{\Omega }}v_\Omega^+[S_3,a]=0\qquad\text{on}\ \partial\Omega\,.
\]
Then the uniqueness for the interior Neumann problem implies that $v_\Omega^+[S_3,a]$ is constant on the connected components of   $\Omega$. In particular, the function
\[
v_\Omega^-[S_3,a]_{|\partial\Omega}=v_\Omega^+[S_3,a]_{|\partial\Omega}
\]
is constant on $\partial \Omega_j$ for all $j\in\{1,\dots,\varkappa^+\}$. Hence, 

\[
M_{lr}[v_\Omega^-[S_3,a]]=0\qquad\text{on}\ \partial\Omega 
\]
for all $l,r\in\{1,2,3\}$ and equality (\ref{thm:enovefio5}) implies that $\nu_{\Omega^-} \bar{\wedge}u^-_{|\partial\Omega}=0$ on $\partial\Omega$. By Proposition \ref{prop:sidohalade} (i), we have 
 $\sup_{y\in\Omega^-}|y|^2|u^-(y)|<+\infty$. Hence, we have proved that $u=-Dv^-[S_3,a]$ belongs to $H_{\nu}^{0,\alpha}(\overline{\Omega^-})$. Next, we note that the jump formula for the normal derivative of the single layer potential and the membership of $a$ in  $ {\mathrm{Ker}}\,\left(-\frac{1}{2}I+W_\Omega^t[S_{3},\cdot]\right)_{|C^{0,\alpha}(\partial\Omega)}$ imply that
\begin{eqnarray*} 
\lefteqn{
\nu_{\Omega^-}\cdot u^-_{|\partial\Omega}=\nu_{\Omega^-}\cdot \left(-Dv_\Omega^-[S_3,a]\right)
=-\frac{\partial}{\partial\nu_{\Omega^-}}v_\Omega^-[S_3,a]
}
\\ \nonumber
&&\qquad 
=\frac{1}{2}a+W_\Omega^t[S_{3},a]=a
\qquad\text{on}\ \partial\Omega \,.
\end{eqnarray*}
Hence, $\tau_{\nu}^-$ is a linear and continuous bijection from the closed subspace $H_{\nu}^{0,\alpha}(\overline{\Omega})$ of    $C^{0,\alpha}(\overline{\Omega})$ onto the closed subspace 
$ {\mathrm{Ker}}\,\left(-\frac{1}{2}I+W_\Omega^t[S_{3},\cdot]\right)_{|C^{0,\alpha}(\partial\Omega)}$
of the   space $C^{0,\alpha}(\partial\Omega)$   and formula
 (\ref{thm:enovefio2b}) holds true. Then the
 Open Mapping Theorem implies that $\tau_{\nu}^-$ is a homeomorphism. Hence, the proof in case $m=0$ is complete.\par

  Now let $m>0$. Since the restriction map is linear and continuous from $C^{m,\alpha}_b(\overline{\Omega^-})$ to $C^{m,\alpha}(\partial\Omega)$, the components of $\nu_\Omega$ are of class  $C^{m,\alpha}(\partial\Omega)$  and  the pointwise product is bilinear and continuous in $C^{m,\alpha}(\partial\Omega)$, the map $\tau_{\nu}^-$ maps $H_{\nu}^{m,\alpha}(\overline{\Omega^-})$
    to $C^{m,\alpha}(\partial\Omega)$ and   is linear and continuous.  By case $m=0$, $\tau_{\nu}^-$
    maps $H_{\nu}^{m,\alpha}(\overline{\Omega^-})$ into $ {\mathrm{Ker}}\,\left(-\frac{1}{2}I+W_\Omega^t[S_{3},\cdot]\right)_{|C^{0,\alpha}(\partial\Omega)}$ and 
     is injective. Hence, $\tau_{\nu}^-$ is linear, continuous and injective from $H_{\nu}^{m,\alpha}(\overline{\Omega^-})$ into $ {\mathrm{Ker}}\,\left(-\frac{1}{2}I+W_\Omega^t[S_{3},\cdot]\right)_{|C^{m,\alpha}(\partial\Omega)}$. On the other hand if 
  \[
  a\in {\mathrm{Ker}}\,\left(-\frac{1}{2}I+W_\Omega^t[S_{3},\cdot]\right)_{|C^{m,\alpha}(\partial\Omega)}\,,
  \]
   then a classical Schauder regularity result  on the single layer potential 
 implies that $-Dv_\Omega^-[S_3,a]\in C^{m,\alpha}_b(\overline{\Omega^-})$ (cf.~\textit{e.g.}, \cite[Thm.~3.20 (ii)]{La24b}) and case $m=0$ implies that 
 $-Dv_\Omega^-[S_3,a]\in H_{\nu}^{0,\alpha}(\overline{\Omega^-})$ and that $\tau_{\nu}^-[-Dv_\Omega^-[S_3,a]]=a$. Hence, 
 $-Dv_\Omega^-[S_3,a]\in H_{\nu}^{m,\alpha}(\overline{\Omega^-})$ and  $\tau_{\nu}^-$ is surjective also in case $m>0$. Then as above we conclude that  $\tau_{\nu}^-$ is a linear homeomorphism also in case $m>0$.\hfill  $\Box$ 

\vspace{\baselineskip}

Next we show that the  spaces $H_{\nu}^{m,\alpha}(\overline{\Omega^\pm})$ are independent of $m$ in the sense of the following statement.
\begin{proposition}\label{prop:nveindepm}
 Let $\Omega$ be a bounded open   subset of ${\mathbb{R}}^{3}$ of class $C^{m+1,\alpha}$. Then the following statements hold.
 \begin{enumerate}
\item[(i)] If $j\in \{0,\dots,m\}$, then
 \begin{eqnarray}\label{prop:nveindepm1}
\lefteqn{
{\mathrm{Ker}}\,\left(\pm\frac{1}{2}I+W_\Omega^t[S_{3},\cdot]\right)_{|C^{j,\alpha}(\partial\Omega)}
}
\\\nonumber	
&&\qquad\qquad\qquad\qquad\qquad
={\mathrm{Ker}}\,\left(\pm\frac{1}{2}I+W_\Omega^t[S_{3},\cdot]\right)_{|C^{m,\alpha}(\partial\Omega)}\,,
\end{eqnarray}
 \item[(ii)]  If $j\in \{0,\dots,m\}$,  then  
 \begin{eqnarray}\label{prop:nveindepm2}
H_{\nu}^{j,\alpha}(\overline{\Omega})
 =H_{\nu}^{m,\alpha}(\overline{\Omega})\quad\text{and}\quad H_{\nu}^{j,\alpha}(\overline{\Omega^-})
 =H_{\nu}^{m,\alpha}(\overline{\Omega^-})\,.
\end{eqnarray}
\end{enumerate}
\end{proposition}
{\bf Proof.} We first note that
\begin{eqnarray}\label{prop:nveindepm3}
\lefteqn{
{\mathrm{Ker}}\,\left(\pm\frac{1}{2}I+W_\Omega[S_{3},\cdot]\right)_{|C^{l,\alpha}(\partial\Omega)}
}
\\\nonumber	
&&\qquad\qquad\qquad\qquad\qquad
={\mathrm{Ker}}\,\left(\pm\frac{1}{2}I+W_\Omega[S_{3},\cdot]\right)_{|C^{m+1,\alpha}(\partial\Omega)}\,,
\end{eqnarray}
for all $l\in\{0,\dots,m\}$
(cf.~\textit{e.g.}, \cite[Thms.~A.4, A.18]{La24b}). By Dondi and the author \cite[Cors.~9.1, 10.1]{DoLa17}, ${W}_\Omega[S_{3},\cdot]$ is compact in $C^{l+1,\alpha}(\partial\Omega)$ and ${W}_\Omega^t[S_{3},\cdot]$ is compact in $C^{l,\alpha}(\partial\Omega)$ and thus the Fredholm Alternative Theorem in the duality pairing  
\begin{equation}\label{prop:KerI+W21}
\langle C^{l,\alpha}(\partial\Omega), C^{l+1,\alpha}(\partial\Omega)\rangle
\end{equation}
in the form of Wendland \cite{We67}, \cite{We70} (cf. Kress~\cite[Defn.~4.5, Thm.~4.17]{Kr14})  implies that the null spaces 
\[
\mathrm{Ker}(\pm\frac{1}{2}I+W^t_\Omega)_{|C^{l,\alpha}(\partial\Omega)}\quad\text{and}\quad\mathrm{Ker}(\pm\frac{1}{2}I+{W}_\Omega)_{|C^{l+1,\alpha}(\partial\Omega)}
\]
 have the same finite dimension for all $l\in\{0,\dots,m\}$. Then equality (\ref{prop:nveindepm3}) together with the obvious inclusion of the right hand side of (\ref{prop:nveindepm1}) into the left hand side of (\ref{prop:nveindepm1}) imply
 the validity of equality (\ref{prop:nveindepm1}).

Statement (ii) is an immediate consequence of  the isomorphism Theorems \ref{thm:novefio}, \ref{thm:enovefio} and of statement (i).\hfill  $\Box$ 

\vspace{\baselineskip} 

The dimension of the space $H_{\nu}^{0,\alpha}(\overline{\Omega})$ is well known to be equal to the second Betti number of $\Omega$, \textit{i.e.}, to the number $\varkappa^-$ of the bounded connected components of the exterior of $\Omega$. On the other hand, also the
dimension of $ {\mathrm{Ker}}\,\left(\frac{1}{2}I+W_\Omega^t[S_{3},\cdot]\right)$ is well known to be equal to $\varkappa^-$ (cf.~\textit{e.g.}, \cite[Prop.~6.13, Thm.~6.14]{DaLaMu21}).

The dimension of the space $H_{\nu}^{0,\alpha}(\overline{\Omega^-})$ is well known to be equal to the second Betti number of $\Omega^-$, \textit{i.e.}, to the number $\varkappa^+$ of the  connected components of $\Omega$. On the other hand, also the
dimension of the space $ {\mathrm{Ker}}\,\left(-\frac{1}{2}I+W_\Omega^t[S_{3},\cdot]\right)$ is well known to be equal to $\varkappa^+$ (cf.~\textit{e.g.}, \cite[Prop. 6.19, Thm.~6.24]{DaLaMu21}).

\vspace{\baselineskip} 

\noindent
{\bf Acknowledgement}
The author  acknowledges  the support of the Gruppo Nazionale per l'Analisi Matematica, la Probabilit\`a e le loro Applicazioni (GNAMPA) of the Istituto Nazionale di Alta Matematica (INdAM).
The author in indebted to Prof.~Andreas Kirsch for pointing out   references \cite{Kr69}, \cite{We62}--\cite{We66}.

\end{document}